\documentclass{amsart}
\usepackage{amssymb,amsmath,xcolor}
\IfFileExists{bbm.sty}{\usepackage{bbm}}{}
\usepackage{amscd}
\usepackage{eucal} 
\usepackage[utf8]{inputenc}
\usepackage[all]{xy}

\usepackage{hyperref}
\hypersetup{
  colorlinks   = true,          
  urlcolor     = blue,          
  linkcolor    = blue,          
  citecolor   = red             
}

\newif\ifreviewmarks
\reviewmarkstrue

\ifreviewmarks\hypersetup{citecolor=blue}\fi

\theoremstyle{plain}

\newtheorem{theorem}{Theorem}[section]
\newtheorem{lemma}[theorem]{Lemma}
\newtheorem{proposition}[theorem]{Proposition}
\newtheorem{corollary}[theorem]{Corollary}
\newtheorem{claim}[theorem]{Claim}

\theoremstyle{definition}
\newtheorem{definition}[theorem]{Definition}
\newtheorem{remark}[theorem]{Remark}

\newtheorem{notation}[theorem]{Notation}

\newtheorem{theoremx}{Theorem}

\numberwithin{equation}{section}
\newcommand\fantome[1]{}

\newcommand{\on}{\operatorname}

\newcommand{\A}{\mathcal{A}}

\newcommand{\deff}{\text{def}_p}
\newcommand{\D}{\mathcal{D}}
\newcommand{\E}{\mathcal{E}}

\newcommand{\F}{\mathcal{F}}
\newcommand{\Fq}{\mathbb{F}_q}
\newcommand{\Fqb}{\overline{\mathbb{F}}_q}
\newcommand{\Gm}{\mathbb{G}_m}

\newcommand{\iso}{\overset{\sim}{\longrightarrow}}
\newcommand{\lra}{\longrightarrow}

\newcommand{\Lc}{\mathcal{L}}

\newcommand{\Oc}{\mathcal{O}}

\newcommand{\Zb}{\mathbb{Z}}
\newcommand{\wt}{\widetilde}

\DeclareMathOperator{\Bun}{Bun}
\DeclareMathOperator{\Coh}{Coh}
\DeclareMathOperator{\End}{End}

\DeclareMathOperator{\Frob}{Frob}
\DeclareMathOperator{\DegSht}{DegSht}

\DeclareMathOperator{\gl}{gl}
\DeclareMathOperator{\GL}{GL}
\DeclareMathOperator{\Hecke}{Hecke}

\DeclareMathOperator{\inv}{inv}
\DeclareMathOperator{\Mod}{Mod}
\DeclareMathOperator{\ndeg}{ndeg}

\DeclareMathOperator{\PGL}{PGL}
\DeclareMathOperator{\rk}{rk}
\DeclareMathOperator{\Sht}{Sht}

\DeclareMathOperator{\Spec}{Spec}

\DeclareMathOperator{\Isom}{Isom}

\author[T. Ngo Dac]{Tuan Ngo Dac}
\address{
Normandie Université,
Université de Caen Normandie - CNRS,
Laboratoire de Mathématiques Nicolas Oresme (LMNO), UMR 6139,
14000 Caen, France.
}
\email{tuan.ngodac@unicaen.fr}

\author[Y. Varshavsky]{Yakov Varshavsky}
\address{
The Hebrew University of Jerusalem,
Einstein Institute of Mathematics,
Edmond J. Safra Campus,
Givat Ram, Jerusalem, 9190401, Israel.
}
\email{yakov.varshavsky@mail.huji.ac.il}

\title[Compactification]{On compactifications of stacks of shtukas}

\date{\today}

\begin{document}

\begin{abstract}
We construct compactifications of stacks of $\GL_r$-shtukas with arbitrary modifications. This generalizes the compactifications of V. Drinfeld and L. Lafforgue for the stack of Drinfeld shtukas. The proof is by semistable reduction à la Langton and is based on a new ingredient called the defect of a subbundle of a degenerated shtuka. It is more direct and conceptual than those of Drinfeld and Lafforgue.

The same method yields compactifications of stacks of $\D$-shtukas with arbitrary modifications, which completely solves a problem raised by L. Lafforgue, E. Lau and Bao-Châu Ngô.
\end{abstract}



\maketitle

\tableofcontents


\section*{Introduction}

\subsection{Background}
Let $F$ be the function field of a smooth projective geometrically connected curve $X$ over a finite field $\Fq$. In the seventies, Drinfeld \cite{Dri87} introduced the so-called Drinfeld shtukas and studied the moduli space $\Sht^{\on{Drin}}_2$ classifying Drinfeld shtukas of rank $2$ over $X$. It plays the role of Shimura varieties in the context of function fields. Inspired by the works of Shimura, Ihara, Deligne, Langlands, Drinfeld \cite{Dri88, Dri89} used this moduli space to prove the Langlands correspondence for the general linear group $\text{GL}_2$ over $F$.

In the nineties, generalizing the work of Drinfeld, L. Lafforgue \cite{Laf97, Laf98, Laf02} studied the stack $\Sht^{\on{Drin}}_r$ classifying Drinfeld shtukas of higher rank $r$ over $X$ where $r \geq 2$ and showed that the Langlands correspondence for $\text{GL}_r$ over $F$ can be realized in the cohomology of the latter. The main difficulty on the geometric part is that the stack $\Sht^{\on{Drin}}_r$ is not of finite type. In \cite{Laf98}, using the semistable reduction à la Langton, Lafforgue constructed a family of compactifications of certain open subspaces of finite type of $\Sht^{\on{Drin}}_r$ indexed by Harder-Narasimhan polygons. However, his stability conditions are very specific to Drinfeld shtukas and very hard to be generalized if one wishes to work with more general stacks of $\text{GL}_r$-shtukas.

In \cite{ND07}, with a mild condition on the cardinal of the finite field $\Fq$, the first author used the Geometric Invariant Theory (GIT) method to construct a larger family of compactifications of $\Sht^{\on{Drin}}_r$. It contains the family of compactifications of Drinfeld and Lafforgue as well as its dual family. The main advantage is that this method can be generalized straightforward to obtain compactifications of stacks $\Sht_{r,\underline \lambda}$ of $\text{GL}_r$-shtukas with \emph{arbitrary modifications $\underline \lambda$} instead of minuscule modifications employed in the case of Drinfeld shtukas.

More recently, inspired by the work of Laumon-Rapoport-Stuhler \cite{LRS93}, Lafforgue \cite{Laf97}, Lau \cite{Lau04, Lau07} and Bao-Châu Ngô \cite{Ngo06} studied stacks $\Sht_{\D,\underline \lambda}$ of $\D$-shtukas with arbitrary modifications $\underline \lambda$. Here $\D$ is a locally free $\mathcal{O}_X$-algebra whose generic fiber $D$ is a division algebra of dimension $r^2$ over $F$. The situation is simpler because the fixed-degree substacks $\Sht^d_{\D,\underline \lambda}$ are already of finite type. However, they are not always proper, which differs from the number field case where Shimura varieties for anisotropic groups are always compact as observed by Lau \cite{Lau07}.

Several sufficient conditions for the properness of $\Sht_{\D,\underline \lambda}$ were given by Lafforgue \cite{Laf97} and Bao-Châu Ngô \cite{Ngo06}. Shortly after, Lau \cite{Lau07} gave a precise criterion for the space $\Sht_{\D,\underline \lambda}$ to be proper. He explicitly raised the problem of constructing compactifications of $\Sht_{\D,\underline \lambda}$ (see \cite[last paragraph, page 353]{Lau07}). To our knowledge, the GIT approach turns out to be very difficult to implement.

The aim of the present article is to give a complete answer to the above problem studied by Lafforgue, Lau and Bao-Châu Ngô. To this end, we revisit the semistable reduction à la Langton to construct compactifications of stacks $\Sht_{r,\underline \lambda}$ of $\text{GL}_r$-shtukas with modifications. Even for the spaces $\Sht^{\on{Drin}}_r$ of Drinfeld shtukas, our proof is more direct and conceptual than that of Lafforgue \cite{Laf98}. As an application, our approach extends without difficulty to obtain compactifications of stacks of $\D$-shtukas.

\subsection{Main results}
Let us give now precise statements of our results. Let $r \geq 1$ and $n \geq 1$ be integers and $\underline \lambda=(\lambda_i)_{1\leq i \leq n}$ a collection  of dominant coweights of $\GL_r$. We identify each dominant coweight $\lambda_i=(\lambda_i^1,\dots,\lambda_i^r)$ with a decreasing sequence of integers $\lambda_i^1 \geq \dots \geq \lambda_i^r$. Further, we require that
	\[ \deg \underline \lambda:=\sum^n_{i=1} \sum^r_{j=1}\lambda^j_i=0. \]

By definition (see Definition \ref{def: shtukas}), for every scheme $S$ over $\Fq$, a $\GL_r$-shtuka with modifications $\underline \lambda$ over $S$ consists of the data $E=(x_1,\dots,x_n, \E_0, \dots, \E_n,\varphi_1,\dots,\varphi_n, \psi)$ where

\smallskip

i) $x_1,\dots,x_n \in X(S)$,

\smallskip

ii) $\E_0,\dots,\E_n$ are vector bundles of rank $r$ over $X \times S$,

\smallskip

iii) for $1 \leq i \leq n$, a modification $\E_{i-1} \leadsto \E_i$ at $x_i$ bounded by $\lambda_i$, i.e., an isomorphism $\varphi_i:\E_{i-1} \rvert_{X \times S - \Gamma_{x_i}} \iso \E_i \rvert_{X \times S - \Gamma_{x_i}}$ of vector bundles outside the graph $\Gamma_{x_i}$ of ${x_i}$ such that the relative position at the point $x_i$ is bounded by $\lambda_i$,

\smallskip

iv) $\psi:\E^\sigma_0 \iso \E_n$ is an isomorphism of vector bundles of rank $r$ over $X \times S$ where we set $\E^\sigma_0:=(\on{Id}_X \times \Frob_S)^* \E_0$.

The Drinfeld shtukas studied by Drinfeld and Lafforgue correspond to the case when $\underline \lambda=(\lambda_1,\lambda_2)$ for the minuscule dominant coweights $\lambda_1=(0,\dots,0,-1)$ and $\lambda_2=(1,0,\dots,0)$.

There is a Deligne-Mumford stack $\Sht_{r,\underline \lambda}$
classifying $\GL_r$-shtukas with modifications of types bounded by $\underline \lambda$. It is equipped with a natural map $\Sht_{r,\underline \lambda} \lra X^n$. The stack $\Sht_{r,\underline \lambda}$ is the disjoint union of the open and closed substacks $\Sht^d_{r,\underline \lambda}$ ($d \in \mathbb Z$) classifying shtukas with $\deg \E_0=d$. It is well-known that the stacks $\Sht^d_{r,\underline \lambda}$ are locally of finite type.

The first step toward compactifications of stacks of $\GL_r$-shtukas consists of enlarging the notion of $\GL_r$-shtukas (see Section \ref{sec: degenerated shtukas}). Following Drinfeld \cite{Dri89} and Lafforgue \cite{Laf98}, we define the notion of degenerated $\GL_r$-shtukas by replacing the isomorphism $\psi:\E^\sigma_0 \iso \E_n$ by a pseudo-complete homomorphism $\E^\sigma_0 \Rightarrow \E_n$. The stack of degenerated $\GL_r$-shtukas $\DegSht^d_{r,\underline \lambda}$ is equipped with a map $\DegSht^d_{r,\underline \lambda} \lra X^n \times [\mathbb{A}^1/\mathbb{G}_m]^{r-1}$. Then the natural stratification of $[\mathbb{A}^1/\mathbb{G}_m]^{r-1}$ induces a stratification of $\DegSht^d_{r,\underline \lambda}$ indexed by strictly increasing sequences  of integers between $0$ and $r$.

Let $\mathfrak r=(r_1,\dots,r_{k-1})$ be a sequence of integers such that $0 <r_1 < \dots <r_{k-1}<r$. We put $r_0=0$. Let $\kappa$ be an algebraically closed field containing $\Fq$. Then a degenerated shtuka $E$ over $\kappa$ belonging to the stratum $\DegSht^d_{r,\underline \lambda,\mathfrak r}(\kappa)$ indexed by $\mathfrak r$ gives rise to

\smallskip

i) a strictly decreasing filtration $\overline \E_{0,*}=(\overline \E_{0,0}:=\E^{\sigma}_0 \supsetneq \overline \E_{0,1} \supsetneq \dots \supsetneq \overline  \E_{0,k-1} \supsetneq \overline \E_{0,k}=0)$ by subbundles $\overline \E_{0,i}$ of $\E^{\sigma}_0$ of rank $r-r_i$,

\smallskip

ii) a strictly increasing filtration $\E_{0,*}=(0=\E_{0,0} \subsetneq \E_{0,1} \subsetneq \dots \subsetneq \E_{0,k-1} \subsetneq \E_{0,k}=\E_0)$ by subbundles $\E_{0,i}$ of $\E_0$ of rank $r_i$,

\smallskip

iii) for every $1 \leq i \leq k$, an isomorphism over the generic point
	\[ v_i: \overline \E_{0,i-1}/\overline \E_{0,i} \iso \E_{0,i}/\E_{0,i-1}. \]
Further, for every $1 \leq i \leq k$, we require $\overline \E_{0,i} \cap \E^\sigma_{0,i}=0$.

Next, we will fix an integer $d$ and construct suitable open substacks $\DegSht^{d,\leq p}_{r,\underline \lambda}$ of $\DegSht^d_{r,\underline \lambda}$ indexed by Harder-Narasimhan polygons $p:[0,r] \lra \mathbb Q$. Precisely, let $p$ be a Harder-Narasimhan polygon (see Definition \ref{def: HN polygon}), a degenerated shtuka $E$ of type $\mathfrak r$ over $\kappa$ as above lies in $\DegSht^{d,\leq p}_{r,\underline \lambda,\mathfrak r}$ if and only if for every subbundle $\F$ of $\E_0$, we have the inequality
	\[ \ndeg_{\E_0} \F \leq p_E(\F). \]
Here we define the normalized degree of the subbundle $\F$ of $\E_0$ by
	\[ \ndeg_{\E_0} \F:=\deg \F - \frac{\rk \F}{r} \deg \E_0=\deg \F - \frac{\rk \F}{r} d, \]
and
	\[ p_E(\F):=\sum^k_{i=1} \big(\Delta p(r_{i-1}+1)+\dots+\Delta p(r_{i-1} + \rk(\F^\sigma \cap \overline \E_{0,i-1}/\F^\sigma \cap \overline \E_{0,i}))\big). \]

The first theorem of this paper can be stated as follows.

\begin{theoremx}[Theorem \ref{thm: GLr}]
Let $d$ be an integer and $p$ be a Harder-Narasimhan polygon which is $d$-generic and sufficiently convex. Then the morphism
	\[ \DegSht^{d,\leq p}_{r,\underline \lambda} \lra X^n \]
is proper.
\end{theoremx}

We rediscover a slightly stronger statement of \cite[Théorème VII.3.3]{ND07} whose proof is based on the GIT method. The proof given in this paper follows the semistable reduction à la Langton \cite{Lan75} which generalizes the original proofs of Drinfeld \cite{Dri89} and Lafforgue \cite{Laf98} for the stacks of Drinfeld shtukas. Another advantage of our proof lies in the fact that it can be generalized straightforward to the context of $\D$-shtukas.

We sketch the ideas of the proof for degenerations of shtukas (see Theorem \ref{thm: properness shtukas}). For degenerations of other strata, the proof follows the same line (see Section \ref{sec: other strata}). Following Langton \cite{Lan75}, we use the valuative criterion for properness. Let $A$ be a DVR whose quotient field is $K$ and whose residue field is $\kappa$. Let $E$ be a shtuka in $\Sht^{d,\leq p}_r$ over $K$ and we want to extend it and get a degenerated shtuka in $\DegSht^{d,\leq p}_r$ over $A$ (after replacing $K$ by a finite extension). Moreover, this extension is unique.

For the existence part, there is a bijection between the set of extensions of $E$ to a degenerated shtuka over $A$ and the set of iterated lattices in the generic fiber $V$ of $\E_0$ which is the corresponding vector bundle on the generic curve $X \times K$ attached to $E$. By Drinfeld and Lafforgue, iterated lattices exist after some finite extension of $K$ (see Section \ref{sec: iterated lattices}). We begin with any iterated lattice $M$ and look at the degenerated shtuka $E^M$ on the special fiber. If it is bounded by $p$, then we are done. Otherwise, there exists a unique subbundle of maximal $p$-defect (see Section \ref{sec: defect}) which allows us to transform $M$ to another iterated lattice $M'$ (see Proposition \ref{modified lattice2}). To finish the proof of the existence part, we show that this transformation must end after a finite number of steps (see Section \ref{sec: proof existence}). This is the most technical part of the paper.

For the uniqueness part, we suppose that there exist two iterated lattices $M$ and $M'$ such that the degenerated shtukas $E^M$ and $E^{M'}$ on the special fiber are bounded by $p$. Then we show that these lattices can be obtained one from the other by transformations described as in the proof of the existence part. We consider $M''=M+M'$ and prove that $M=M''$ and $M'=M''$ (see Section \ref{sec: uniqueness part}).

Finally, we switch to $\D$-shtukas studied by Lafforgue \cite{Laf97}, Lau \cite{Lau04,Lau07}, Bao-Châu Ngô \cite{Ngo06} and extend our work to this context (see Section \ref{sec: compactifications D}). Let $D$ be  a central division algebra over $F$ of dimension $r^2$ and $\D$ a locally free $\mathcal{O}_X$-algebra with generic fiber $D$ which is maximal for this property. Let $X'$ be the open subscheme of $X$ where $\D$ is an Azumaya algebra. Given the collection $\underline \lambda$ as before, there is a Deligne-Mumford stack  $\Sht_{\D,\underline \lambda}$ equipped with a map $\Sht_{\D,\underline \lambda} \lra (X')^n$. For every scheme $S$ over $\Fq$, it classifies the data $E=(x_1,\dots,x_n, \E_0, \dots, \E_n,\varphi_1,\dots,\varphi_n, \psi)$ where

\smallskip

i) $x_1,\dots,x_n \in X'(S)$,

\smallskip

ii) $\E_0,\dots,\E_n$ are locally free right $\D_S$-modules of rank $1$ over $X \times S$ where $\D_S$ denotes the pull-back of $\D$ by the projection $X \times S \rightarrow X$,

\smallskip

iii) for $1 \leq i \leq n$, $\E_{i-1} \leadsto \E_i$ is a modification of locally free right $\D_S$-modules of rank $1$ outside the point $x_i$ which is bounded  by $\lambda_i$ at $x_i$,

\smallskip

iv) $\psi:\E^\sigma_0 \iso \E_n$ is an isomorphism of right $\D_S$-modules.

The situation is slightly simpler since the fixed-degree substacks $\Sht^d_{\D,\underline \lambda}$ ($d \in \mathbb Z$) are already of finite type. However, they are not always proper (see \cite[Theorem 1.13]{Lau07}).

In Section \ref{sec: degenerated shtukas D}, we construct compactifications of $\Sht^d_{\D,\underline \lambda}$. We first introduce the stacks $\DegSht^d_{\D,\underline \lambda}$ of degenerated $\D$-shtukas which are similar to the stacks $\DegSht^d_{r,\underline \lambda}$. It is equipped with a map $\DegSht^d_{\D,\underline \lambda} \lra (X')^n \times [\mathbb{A}^1/\mathbb{G}_m]^{r-1}$. Then we construct suitable open substacks $\DegSht^{d,\leq p}_{\D,\underline \lambda}$ of $\DegSht^d_{\D,\underline \lambda}$ indexed by Harder-Narasimhan polygons. In a similar fashion, we obtain

\begin{theoremx}[Theorem \ref{thm: compactification D}]
Let $d$ be an integer and $p$ be a $d$-generic, sufficiently convex HN polygon. Then the morphism
	\[ \DegSht^{d,\leq p}_{\D,\underline \lambda} \lra (X')^n \]
is proper.
\end{theoremx}
This theorem solves completely the aforementioned problem raised by L. Lafforgue, E. Lau and Bao-Châu Ngô.

We should mention that the notion of shtukas can be generalized to an arbitrary connected reductive group $G$ over $F$ (see \cite{Var04} in the split case and \cite{VLaf18} in general). We expect to construct compactifications of stacks of $G$-shtukas in a subsequent paper.

\subsection*{Statement of AI usage}

The mathematical content of this paper, i.e., the definitions, the constructions, the statements and the proofs, was obtained entirely without AI assistance. This paper was also written by the authors without AI assistance.

An AI tool (ChatGPT Astra 6.2) was used only for proofreading (spelling, grammar and minor corrections).

\subsection*{Acknowledgments}
The first author  (T. ND.) would like to thank Wansu Kim, Vincent Lafforgue, Benoît Stroh and Cong Xue for helpful discussions on this project. Both authors would also like to thank Pedro Luis del Angel Rodriguez, Frank Neumann, and Alexander Schmitt for the opportunity to present a brief account of this paper in \cite{NDV26}.

T. ND. was partially supported by the ANR grant PPAL ANR-25-CE40-4664 and the Excellence Research Chair ``$L$-functions in positive characteristic and applications'' funded by the Normandy Region. Y. V. was partially supported by the ISF grants 2091/21 and 2889/25.

Part of this work was carried out while the authors were visiting the Hausdorff Research Institute for Mathematics, Bonn. Their visit was funded by the Deutsche Forschungsgemeinschaft (DFG, German Research Foundation) under Germany's Excellence Strategy - EXC-2047/1 - 390685813. We are grateful to the institute for their hospitality and financial support.


\section{Notation} \label{sec: notation}

Let $X$ be a geometrically connected smooth projective curve over a finite field $\Fq$ with $q$ elements. Denote by $F$ its function field. Let $\Fqb$ be an algebraic closure of $\Fq$. Denote by $\overline X$ the fiber product $X \otimes_{\Fq} \Fqb$ and by $\overline F$ the function field of $\overline X$. For a closed point $v$ of $X$ (resp. $\overline X$) which can be considered as a place of $F$ (resp. $\overline F$), denote by $F_v$ (resp. $\overline F_v$) the completion of $F$ (resp. $\overline F$) with respect to $v$, $\mathcal{O}_v$ (resp. $\overline{\mathcal{O}}_v$) the corresponding local ring of integers, $\kappa_v$ the residue field (of degree $\deg(v)$ over $\Fq$ for $v\in X$, and equal to $\Fqb$ for $v\in\overline X$) and $\on{val}_v:F_v \lra \mathbb{Z} \cup \{+\infty\}$ the corresponding valuation.

We always consider schemes and stacks over $\Fq$. Let $Y$ and $Z$ be schemes or stacks over $\Fq$, we denote by $Y \times Z$ the fiber product of $Y$ and $Z$ over $\Fq$ and by $\Frob_Y:Y \lra Y$ the absolute Frobenius morphism of $Y$ over $\Fq$. For any scheme $S$ over $\Fq$, if $\E$ is a vector bundle over $X \times S$, we write
	\[ \E^\sigma:=(\on{id}_X \times \Frob_S)^*\E. \]

Let $r$ be a positive integer and $G=\GL_r$ the general linear group of rank $r$. Let $T \subset G$ be the split maximal torus of diagonal matrices and $B \subset G$ be the Borel subgroup of upper triangular matrices. We identify the set of characters and that of cocharacters with $\Zb^r$ as follows. A character (resp. cocharacter) of $T$ is always of the form
	\[ t=(t_1,\dots,t_r) \mapsto t^{\lambda^1}_1 \dots t^{\lambda^r}_r \]
(resp. $t \mapsto (t^{\lambda^1},\dots,t^{\lambda^r})$) for some $\lambda=(\lambda^1,\dots,\lambda^r) \in \Zb^r$ and we identify it with the element $\lambda=(\lambda^1,\dots,\lambda^r)$ of $\Zb^r$. The natural pairing is therefore identified with the natural product $\Zb^r \times \Zb^r \lra \Zb$. The set of roots $\Phi$ (resp. of positive roots $\Phi^+$) with respect to our choice $(B,T)$ consists of the elements of the forms $e_i - e_j$ with $1 \leq i \neq j \leq r$ (resp. with $1 \leq i < j \leq r$). The set of simple roots $\Delta$ consists of the elements of the forms $e_i - e_{i+1}$ with $1 \leq i \leq r-1$.

Let $\lambda=(\lambda^1,\dots,\lambda^r)  \in \Zb^r$ be a character (resp. a cocharacter). We say that $\lambda$ is dominant if $(\lambda^1,\dots,\lambda^r)$ lies in the subset $(\Zb^r)_+$ of decreasing sequences of integers, i.e., $\lambda^1 \geq \dots \geq \lambda^r$. We set
\begin{align*}
\deg \lambda :=\sum^r_{i=1} \lambda^i,
\end{align*}
and
\begin{align*}
\|\lambda\| :=\sum^r_{i=1} \max(\lambda^i,0).
\end{align*}
Further, let $\mu=(\mu^1,\dots,\mu^r)$ be another character (resp. a cocharacter), we say that $\lambda \leq \mu$ if and only if
\begin{align}
\lambda^1 & \leq \mu^1, \label{order} \\
\lambda^1 + \lambda^2 & \leq \mu^1+\mu^2, \notag \\
\vdots \notag \\
\lambda^1 + \dots + \lambda^{r-1} & \leq \mu^1+\dots+\mu^{r-1}, \notag \\
\lambda^1 + \dots + \lambda^r & = \mu^1+\dots+\mu^r. \notag
\end{align}

In this paper, we will fix an integer $n \geq 1$ and denote by $I$ the finite set $\{1,\dots,n\}$. Further, we fix a collection $\underline \lambda=(\lambda_i)_{i \in I}$ of dominant coweights of $\GL_r$ such that
\begin{equation} \label{eq:deg}
\deg \underline \lambda:=\sum^n_{i=1} \deg \lambda_i=0,
\end{equation}
and
\begin{align}
\|\underline \lambda\| :=\sum_{i \in I} \|\lambda_i\|. \label{eq:max}
\end{align}


\section{Stacks of $\GL_r$-shtukas}

In this section we recall the definition and basic properties of the stacks of $\GL_r$-shtukas, which generalize the moduli spaces of Drinfeld's shtukas studied by Drinfeld \cite{Dri87}, Lafforgue \cite{Laf97,Laf02} (see also Varshavsky \cite{Var04} and V. Lafforgue \cite{VLaf18}).

\subsection{Stacks of shtukas} \label{sec: shtukas}

Let $\Bun_r$ be the stack classifying vector bundles of rank $r$ over $X$. For every scheme $S$, it classifies vector bundles $\E$ of rank $r$ over $X \times S$. We introduce the Hecke stack of modifications $\Hecke_r$ following Beilinson and Drinfeld \cite{BD99}.

\begin{definition}
The Hecke stack $\Hecke_r$ is the stack over the category of schemes which, for every scheme $S$, classifies the data $E=(x,\E,\E',\varphi)$ where

\smallskip

i) $x \in X(S)$,

\smallskip

ii) $\E$ and $\E'$ are vector bundles of rank $r$ over $X \times S$,

\smallskip

iii) $\varphi:\E \rvert_{X \times S - \Gamma_x} \iso \E' \rvert_{X \times S - \Gamma_x}$ is an isomorphism of these vector bundles outside the graph $\Gamma_x$ of $x$.
\end{definition}

Let $\kappa$ be an algebraically closed field and let $E=(x,\E,\E',\varphi)$ be a $\kappa$-point of $\Hecke_r$. We denote by $\mathcal{O}_x$ the completion of $\mathcal{O}_{X \times \kappa}$ at $x$ and by $F_x$ its fraction field. Then $\varphi_x$ allows us to identify $\E \rvert_{\Spec F_x}$ and $\E' \rvert_{\Spec F_x}$ which are both vector spaces of dimension $r$ over $F_x$. Consider two lattices $\E \rvert_{\Spec {\mathcal{O}}_x}$ and $\E' \rvert_{\Spec {\mathcal{O}}_x}$ in this vector space. Let $\varpi_x$ be a uniformizing element of ${\mathcal{O}}_x$. By the theory of elementary divisors, there exist a basis $(e_1,e_2,\dots,e_r)$ of $\E \rvert_{\Spec {\mathcal{O}}_x}$ and a dominant coweight $\lambda=(\lambda^1,\dots,\lambda^r) \in (\Zb^r)_+$ such that $(\varpi_x^{\lambda^1} e_1,\dots,\varpi_x^{\lambda^r} e_r)$ is a basis of $\E' \rvert_{\Spec {\mathcal{O}}_x}$. We denote $\lambda$ by $\inv(E)$. Remark that we always have the equality
\begin{equation}
\deg \E'=\deg \E -\deg \inv(E). \label{degree}
\end{equation}

\begin{definition}
Let $\lambda \in (\Zb^r)_+$ be a dominant coweight of $\GL_r$. It is well-known (see \cite{BD99}) that there is a closed reduced substack $\Hecke_{r,\lambda}$ of $\Hecke_r$ such that for every algebraically closed field $\kappa$, $\Hecke_{r,\lambda}(\kappa)$ consists of $E=(x,\E,\E',\varphi) \in \Hecke_r(\kappa)$ such that $\inv(E) \leq \lambda$.
\end{definition}

Following Lau \cite{Lau07} and Bao-Châu Ngô \cite{Ngo06}, we denote by $\Coh^m$ the stack classifying pairs $(x,\mathcal{Q})$ where $x$ is a point of $X$ and $\mathcal{Q}$ is a coherent $\mathcal{O}_X$-module of length $m$ supported on the point $x$. For any algebraically closed field $\kappa$, we consider $(x,\mathcal{Q}) \in \Coh^m(\kappa)$. If $\varpi_x$ is a uniformizing element of $\mathcal{O}_x$, then we have an isomorphism of $\mathcal{O}_x$-modules
	\[ \mathcal{Q} \simeq \mathcal{O}_x/\varpi_x^{\lambda^1} \oplus \dots \oplus \mathcal{O}_x/\varpi_x^{\lambda^d}  \]
for some decreasing sequence of non-negative integers $\lambda^1 \geq \dots \geq \lambda^d > 0$ and $\sum \lambda^i=m$. We see that $d \leq m$. Thus we will extend $\lambda$ by zero as necessary to obtain a decreasing sequence of non-negative integers $\lambda=(\lambda^1,\dots,\lambda^m) \in (\Zb^m)_+$. We put $\inv(x,\mathcal{Q})=(\lambda^1,\dots,\lambda^m)$. Then $\Coh^m$ admits a stratification indexed by finite decreasing sequences of non-negative integers $\lambda=(\lambda^1,\dots,\lambda^m) \in (\mathbb Z^m)_+$ with $\sum \lambda^i=m$ where the stratum $\lambda$ classifies pairs $(x,\mathcal{Q}) \in \Coh^m$ such that $\inv(\mathcal{Q})=\lambda$. It is known that for any $\lambda \in  (\mathbb Z^m)_+$ with $\sum \lambda^i=m$, the union of strata $\lambda'$ such that $\lambda' \leq \lambda$ is closed. Here we use the order relation as given in \eqref{order} by replacing $(\mathbb Z^r)_+$ by $(\mathbb Z^m)_+$.

In what follows, we only consider sequences $\lambda'=(\lambda'^1,\dots,\lambda'^d)  \in (\mathbb Z^d)_+$ with $\lambda'^1 \geq \dots \geq \lambda'^d > 0$, $d \leq r$ and $\sum \lambda'^i=m$. We note that the union of such strata is open.

\begin{definition}
For any $\lambda=(\lambda^1,\dots,\lambda^d)$ with $\lambda^1 \geq \dots \geq \lambda^d > 0$, $d \leq r$ and $\sum \lambda^i=m$, the union of strata $\lambda'$ satisfying
\begin{itemize}
\item[a)] $\lambda' \leq \lambda$,
\item[b)] $\lambda'=(\lambda'^1,\dots,\lambda'^d)$ with $\lambda'^1 \geq \dots \geq \lambda'^d > 0$, $d \leq r$ and $\sum \lambda'^i=m$
\end{itemize}
is denoted by $\Coh^\lambda$. Note that it is locally closed by the previous discussion.
\end{definition}

Let $\lambda \in (\Zb^r)_+$ be a dominant coweight of $\GL_r$. We choose a positive integer $k$ sufficiently large such that $\mu := \lambda + (k,k,\dots,k)$ is a decreasing sequence of non-negative integers.

Let $S$ be a scheme and $E=(x,\E,\E',\varphi)$ be an $S$-point of  $\Hecke_{r,\lambda}$. Then $\varphi^{-1}(\E') \subset \E(kx)$. From now on, by abuse of language, we will write $\E' \subset \E(kx)$ and we put $\mathcal{Q}=\E(kx)/\E'$. Then we get a map $\Hecke_{r,\lambda} \lra \Bun_r \times \Coh^\mu$ which sends $E=(x,\E,\E',\varphi)$ to the triple $(\E,x,\mathcal{Q})$.

\begin{proposition} \label{Hecke smooth1}
The morphism $\Hecke_{r,\lambda} \lra \Bun_r \times \Coh^\mu$ is smooth of relative dimension $r(rk+\deg\lambda)$.
\end{proposition}

\begin{proof}
For smoothness, see \cite[Prop. 1.6]{Lau07}. Over a geometric point $(\E,x,Q)$ the fiber is the open subset of surjections in $\operatorname{Hom}(\E(kx),Q)$. Its dimension is $r\,\operatorname{length}(Q)=r(rk+\deg\lambda)$.
\end{proof}

Recall that $I=\{1,\dots,n\}$ and $\underline \lambda=(\lambda_i)_{i \in I}$ is a collection  of dominant coweights of $\GL_r$ (see Section \ref{sec: notation}). We define the iterated Hecke stack $\Hecke_{r,\underline \lambda}$ which, to every scheme $S$ classifies the data $((x_i)_{i \in I}, \E_0, \dots, \E_n,(\varphi_i)_{i \in I})$ (or $(x,\E,\varphi)$ for short) where for $i \in I$, we require that $(x_i,\E_{i-1},\E_i,\varphi_i) \in \Hecke_{r,\lambda_i}(S)$.

We choose a positive integer $k$ sufficiently large such that for all $i$, $\mu_i = \lambda_i + (k,k,\dots,k)$ is a decreasing sequence of non-negative integers. Let $E=(x,\E,\varphi)$ be an $S$-point of $\Hecke_{r,\underline \lambda}$. Then we get a morphism
	\[ \Hecke_{r,\underline \lambda} \lra \Bun_r \times \prod_{i \in I} \Coh^{\mu_i} \]
which sends $(x,\E,\varphi)$ to $(\E_0,(x_i,\E_{i-1}(kx_i)/\E_i)_{i \in I})$. This morphism is smooth of relative dimension $r^2nk$ by Proposition \ref{Hecke smooth1}.

\begin{definition} \label{def: shtukas}
a) For every scheme $S$, the stack $\Sht_{r,\underline \lambda}$ of shtukas of rank $r$ with modifications bounded by $\underline \lambda$ classifies the data
	\[E=((x_i)_{i \in I}, \E_0, \dots, \E_n,(\varphi_i)_{i \in I}, \psi) \]
(or $(x,\E,\varphi,\psi)$ for short) such that

\smallskip

i) $(x,\E,\varphi) \in \Hecke_{r,\underline \lambda}(S)$,

\smallskip

ii) $\psi:\E^\sigma_0 \iso \E_n$ is an isomorphism of vector bundles of rank $r$ over $X \times S$.

\smallskip

b) For every integer $d$, we define $\Sht^d_{r,\underline \lambda}$ to be the substack of $\Sht_{r,\underline \lambda}$ classifying the data $(x,\E,\varphi,\psi)$ with $\deg \E_0=d$.
\end{definition}

\begin{remark}
a) Recall that we have assumed (see \eqref{eq:deg})
	\[\deg \underline \lambda:=\sum^n_{i=1} \deg \lambda_i=0. \]
This condition is needed in order to get a non-empty stack $\Sht_{r,\underline \lambda}$. In fact, since $\E_n$ is obtained by a chain of modifications from $\E_0$, it implies that $\deg \E_n = \deg \E_0 - \deg \underline \lambda$ by \eqref{degree}. Since $\E_n$ is isomorphic to $\E^\sigma_0$, we have $\deg \E_n = \deg \E_0$. It implies that $\deg \underline \lambda=0$.

\smallskip

b) Let $\lambda=(\lambda_1,\lambda_2)$ where $\lambda_1=(0,\dots,0,-1)$ and $\lambda_2=(1,0,\dots,0)$. Then the corresponding stack is known as the stack classifying Drinfeld shtukas of rank $r$, studied by Drinfeld \cite{Dri87,Dri88,Dri89} for $r=2$  and by Lafforgue \cite{Laf97,Laf98,Laf02} for general $r$.

\smallskip

c) The stacks $\Sht_{r,\underline \lambda}$, $\Sht^d_{r,\underline \lambda}$ $(d\in \mathbb{Z})$ are Artin stacks locally of finite type.
\end{remark}

As before, we choose a positive integer $k$ sufficiently large such that for all $i \in I$, $\mu_i = \lambda_i + (k,k,\dots,k)$ is a decreasing sequence of non-negative integers. Then by composing the forgetful morphism $\Sht_{r,\underline \lambda} \lra \Hecke_{r,\underline \lambda}$ and the morphism $\Hecke_{r,\underline \lambda} \lra \prod_i \Coh^{\mu_i}$, we get a morphism $\Sht_{r,\underline \lambda} \lra \prod_i \Coh^{\mu_i}$.

\begin{proposition}
The morphism $\Sht_{r,\underline \lambda} \lra \prod_i \Coh^{\mu_i}$ is smooth of relative dimension $r^2nk$.
\end{proposition}

\begin{proof}
Apply the argument of \cite[Prop. 1.7]{Lau07} with $\operatorname{length}(Q_i)=rk+\deg\lambda_i$ at the $i$th leg. The sum of the one-step dimensions is $r\sum_i(rk+\deg\lambda_i)=r^2nk$.
\end{proof}

\subsection{Harder-Narasimhan truncation}

We now introduce some interesting open substacks of $\Sht_{r,\underline \lambda}$ and $\Sht^d_{r,\underline \lambda}$ for fixed $d$ indexed by Harder-Narasimhan polygons.

\begin{definition} \label{def: HN polygon}
a) By a rational Harder-Narasimhan (HN for short) polygon, we mean an element $p=(p(0),p(1),\dots,p(r))$ of $\mathbb{Q}^{r+1}$ such that

\smallskip

i) $p(0)=p(r)=0$,

\smallskip

ii) $p$ is convex, i.e., for every $1 \leq i \leq r$, we put
	\[\Delta p(i):=p(i)-p(i-1) \]
and we require that $\Delta p(i) \geq \Delta p(i+1)$ for $1 \leq i <r$.

\smallskip

b) For every $\mu \in \mathbb{Q}^+$ where $\mathbb{Q}^+$ denotes the set of positive rational numbers, we say that $p$ is $\mu$-convex if for $1 \leq i <r$,
	\[ \Delta p(i) > \Delta p(i+1)+\mu. \]
\end{definition}

\begin{lemma} \label{useful inequality}
Let $\mu \in \mathbb{Q}^+$ and $p$ be a $\mu$-convex HN polygon. Let $A=(A_1,A_2,\dots)$ and $B=(B_1,B_2,\dots)$ be two strictly increasing sequences of integers between $1$ and $r$ such that

\smallskip

i) $A$ and $B$ have the same cardinality $|A|$.

\smallskip

ii) For every $1 \leq i \leq |A|$, we have $A_i \leq B_i$.

Then the following inequality holds
	\[\sum_i \Delta p(A_i) \geq \sum_i \Delta p(B_i). \]
Moreover, if at least one inequality $A_i \leq B_i$ is strict, then
	\[\sum_i \Delta p(A_i) > \sum_i \Delta p(B_i)+\mu. \]
\end{lemma}

\begin{proof}
The lemma follows immediately from the definition of a $\mu$-convex HN polygon as given in Definition \ref{def: HN polygon}. We write down the proof for the convenience of the reader.

Since $A_i\leq B_i$ and $p$ is $\mu$-convex, we get $\Delta p(A_i)\geq  \Delta p(B_i)$, and $\Delta p(A_i)>\Delta p(B_i)+\mu$, if $A_i<B_i$. Since $A$ and $B$ have the same cardinality, taking sum over $i$, we get the assertion.
\end{proof}

\begin{definition} \label{def: HN truncation}
Let $\kappa$ be an algebraically closed field and let $\E$ be a vector bundle of rank $r$ over $X \times \kappa$.

a) For a subbundle $\F$ of $\E$, the normalized degree of $\F$ is defined by
	\[\ndeg_\E \F:=\deg \F - \frac{\rk \F}{\rk \E} \deg \E. \]
We also define the normalized degree of $\E/\F$ by
	\[\ndeg_\E \E/\F:=\deg (\E/\F) - \frac{\rk (\E/\F)}{\rk \E} \deg \E. \]

\smallskip

b) Let $p$ be a HN polygon. We will say that the Harder-Narasimhan polygon of $\E$ is bounded by $p$ if and only if for every subbundle $\F$ of $\E$, we have the inequality
	\[\deg \F \leq \frac{\rk \F}{\rk \E} \deg \E + p(\rk \F), \]
or equivalently,
	\[\ndeg_\E \F \leq p(\rk \F). \]
\end{definition}

In what follows, we sometimes omit the subscript $\E$ and write $\ndeg$ instead of $\ndeg_\E$ when there is no confusion.

\begin{proposition}
Let  $\Sht^{\leq p}_{r,\underline \lambda}$ (resp. $\Sht^{d,\leq p}_{r,\underline \lambda}$) be the substack of $\Sht_{r,\underline \lambda}$ (resp. $\Sht^d_{r,\underline \lambda}$) classifying shtukas of rank $r$ bounded by $p$, i.e., the data $E=(x,\E,\varphi,\psi)$ such that the Harder-Narasimhan polygon of the corresponding vector bundle $\E_0$ is bounded by $p$. Then it is an open substack of $\Sht_{r,\underline \lambda}$, and its fixed-degree substacks $\Sht^{d,\leq p}_{r,\underline \lambda}$ are of finite type.
\end{proposition}

\begin{proof}
The proof follows the same line as that of \cite[Proposition 2.16]{Var04} where a more general result is proved. It is well-known that the connected components $\Bun^{d,\leq p}_{r}$ of the stack $\Bun^{\leq p}_{r}$ are of finite type. The proposition follows from the fact that the forgetful morphism $\Sht_{r,\underline \lambda} \lra \Bun_r$ which sends a data $E=(x,\E,\varphi,\psi)$ to $\E_0$ is representable and of finite type.
\end{proof}


\section{Degenerated $\GL_r$-shtukas} \label{sec: degenerated shtukas}

\subsection{Pseudo-complete homomorphisms}

We recall the scheme of complete homomorphisms given in \cite{Laf98} (see also \cite[Section 4]{Lau07}). We consider the immersion
	\[\GL_r \times \mathbb{G}^{r-1}_m \rightarrow \prod_{i=1}^r \End(\bigwedge^i \mathbb{A}^r) \times \mathbb{A}^{r-1}, \]
which sends $(g,\alpha_1,\dots,\alpha_{r-1}) \in \GL_r \times \mathbb{G}^{r-1}_m$ to $(u_1,\dots,u_r,\alpha_1,\dots,\alpha_{r-1})$ where
\begin{align*}
u_1 &= g, \\
\bigwedge^2 u_1 &= \alpha_1 u_2, \\
\bigwedge^3 u_1 &= \alpha^2_1 \alpha_2 u_3, \\
& \vdots \\
\bigwedge^r u_1 &= \alpha^{r-1}_1 \alpha^{r-2}_2 \dots \alpha_{r-1} u_r.
\end{align*}
We observe that the image of $\GL_r \times \mathbb{G}^{r-1}_m$ lies in $\prod_{i=1}^r \big(\End(\bigwedge^i \mathbb{A}^r) - \{0\} \big) \times \mathbb{A}^{r-1}$.

\begin{definition}
a) We define the scheme $V_{\GL_r}^0$ of complete homomorphisms to be the schematic closure of $\GL_r \times \mathbb{G}^{r-1}_m$ in $\prod_{i=1}^r \big(\End(\bigwedge^i \mathbb{A}^r) - \{0\} \big) \times \mathbb{A}^{r-1}$.

\smallskip

b) We define the scheme $V_{\GL_r}$ of pseudo-complete homomorphisms to be the schematic closure of $\GL_r \times \mathbb{G}^{r-1}_m$ in $\prod_{i=1}^r \End(\bigwedge^i \mathbb{A}^r) \times \mathbb{A}^{r-1}$.
\end{definition}

\begin{remark}
a) The normalization of the scheme $V_{\GL_r}$ is also known as the Vinberg semigroup of $\GL_r$ (see \cite{Vin95}).

\smallskip

b) As explained in \cite[Section 1a, page 1006]{Laf98}, the quotient scheme $V_{\GL_r}^0/\mathbb{G}^r_m$ is the De Concini-Procesi compactification $\overline{\on{PGL}(r)}$ of the adjoint group $\on{PGL}(r)$. Recall that the latter is defined as the closure of the image of the immersion
	\[ \on{PGL}(r) \rightarrow \prod_{i=1}^r \mathbb{P}\left(\End(\bigwedge^i \mathbb{A}^r)\right)  \]
given by the exterior power.
\end{remark}

\begin{proposition}
The natural morphism \[(\alpha_1,\dots,\alpha_{r-1}):V_{\GL_r}^0 \rightarrow \mathbb{A}^{r-1} \] is smooth of relative dimension $r^2$.
\end{proposition}

\begin{proof}
See \cite[Section 1, Corollaire 2]{Laf98}.
\end{proof}

Let $\mathfrak r=(r_1,\dots,r_{k-1})$ be a strictly increasing sequence of integers between $0$ and $r$, i.e., $0 < r_1 <\dots<r_{k-1}<r$. Put $r_0=0$ and $r_k=r$. Denote by $V_{\GL_r,\mathfrak r}^0$ the locally closed subscheme of $V_{\GL_r}^0$ defined by requiring that $\alpha_i=0$ for every $i \in \mathfrak r$ and that $\alpha_i$ is invertible for every $i \notin \mathfrak r$. Then $V_{\GL_r,\mathfrak r}^0$ admits the following modular interpretation (see  \cite[Section 1, Proposition 1]{Laf98}).

\begin{proposition} \label{modular interpretation}
We keep the above notation. Then the scheme $V_{\GL_r,\mathfrak r}^0$ represents the functor which associates to every ring $A$ the set of collections
	\[(u_1,u_2,\dots,u_k;\alpha_1,\dots,\alpha_{r_1-1},\alpha_{r_1+1},\dots,\alpha_{r_2-1},\dots,\alpha_{r_{k-1}+1},\dots, \alpha_{r-1}) \]
where
\begin{itemize}
\item $\alpha_j$ with $1\leq j<r$ and $j\notin\{r_1,\ldots,r_{k-1}\}$ are elements of $A^\times$.

\item $u_1: A^r \lra A^r$ is a homomorphism of $A$-modules such that $\on{coker} u_1$ is a projective $A$-module of rank $r-r_1$. Therefore $\on{Im} u_1$ is projective of rank $r_1$ and $\ker u_1$ is projective of rank $r-r_1$.

\item $u_2: \ker u_1 \lra \on{coker} u_1$ is a homomorphism of $A$-modules such that $\on{coker} u_2$ is a projective $A$-module of rank $r-r_2$. Thus $\on{Im} u_2$ is projective of rank $r_2-r_1$ and $\ker u_2$ is projective of rank $r-r_2$.

\item $\dots$

\item $u_k: \ker u_{k-1} \lra \on{coker} u_{k-1}$ is an isomorphism of $A$-modules.
\end{itemize}
\end{proposition}


\subsection{Degenerated shtukas and stratification} \label{sec: GenSht}

\begin{definition} \label{def: deg shtuka}
We define the stack of degenerated shtukas $\DegSht_{r,\underline \lambda}$ which for every scheme $S$, classifies the data
	\[(x_1,\dots,x_n, \E_0, \dots, \E_n, \varphi_1,\dots,\varphi_n, \Lc_1,\dots,\Lc_{r-1},l_1,\dots,l_{r-1},u_1,\dots,u_r) \]
(or $(x,\E,\varphi,\Lc,l,u)$ for short) where

i) $(x,\E,\varphi)$ is an object of $\Hecke_{r,\underline \lambda}(S)$,

\smallskip

ii) for every $1 \leq i \leq r-1$, $\Lc_i$ is a line bundle over $S$ and $l_i$ is a global section of $\Lc_i$, i.e., $(\Lc_i,l_i) \in [\mathbb{A}^1/\mathbb{G}_m](S)$,

\smallskip

iii) $u$ is a pseudo-complete homomorphism $\E^{\sigma}_0 \Rightarrow \E_n$ over $(\Lc^{\otimes (q-1)},l^{q-1})$, i.e., for every $1 \leq i \leq r$,
	\[u_i: \big( \bigwedge^i \E_0 \otimes \bigotimes_{1 \leq j <i} \mathcal{L}^{i-j}_j \big)^\sigma \lra \bigwedge^i \E_n \otimes \bigotimes_{1 \leq j <i} \mathcal{L}^{i-j}_j, \]
is a homomorphism of vector bundles such that the following conditions hold:

a) For any choice of trivialization of $\E_0$, $\E_n$ and $\mathcal{L}_i$ locally on $X \times S$, the family $(u_1,\dots,u_r,l_1^{q-1},\dots,l_{r-1}^{q-1})$ lies in $V_{\GL_r}$.

\smallskip

b) If we identify $\E_0$ and $\E_n$ outside the union of the graphs of $x_j$ ($j \in I$), then for all $1 \leq i \leq r$, $u_i$ can be iterated and we require that none of $u_i$ are nilpotent at any geometric point of $S$.

For every integer $d$, let $\DegSht^d_{r,\underline \lambda}$ be the substack of $\DegSht_{r,\underline \lambda}$ classifying the data $(x,\E,\varphi,\Lc,l,u)$ with $\deg \E_0=d$.
\end{definition}

\begin{notation} \label{not:stratification}
a) The stratification of $[\mathbb{A}^1/\mathbb{G}_m]^{r-1}$ induces a stratification of $\DegSht_{r,\underline \lambda}$ as follows. Let $\mathfrak r=(r_1,\dots,r_{k-1})$ be an increasing sequence of integers between $0$ and $r$. We put $r_0=0$. Let $\DegSht_{r,\underline \lambda,\mathfrak r}$ be the locally closed substack of $\DegSht_{r,\underline \lambda}$ such that $l_i=0$ for every $i \in \mathfrak r$ and $l_i$ is invertible for every $i \notin \mathfrak r$.

Let $\kappa$ be an algebraically closed field. Let $E=(x,\E,\varphi,\Lc,l,u)$ be a $\kappa$-point of $\DegSht_{r,\underline \lambda,\mathfrak r}$. We choose a trivialization of line bundles $\Lc_{r_i}$ over $\kappa$. Then by Proposition \ref{modular interpretation}, the pseudo-complete homomorphism $u:\E^{\sigma}_0 \Rightarrow \E_n$ over $(\Lc^{\otimes (q-1)},l^{q-1})$ gives rise to the data consisting of

i) a decreasing filtration $\overline \E_{0,*}=(\overline \E_{0,0}=\E^{\sigma}_0 \supsetneq \overline \E_{0,1} \supsetneq \dots \supsetneq \overline  \E_{0,k-1} \supsetneq \overline \E_{0,k}=0)$ by subbundles $\overline \E_{0,i}$ of $\E^{\sigma}_0$ of rank $r-r_i$,

\smallskip

ii) an increasing filtration $\E_{n,*}=(0=\E_{n,0} \subsetneq \E_{n,1} \subsetneq \dots \subsetneq \E_{n,k-1} \subsetneq \E_{n,k}=\E_n)$ by subbundles $\E_{n,i}$ of $\E_n$ of rank $r_i$,

\smallskip

iii) for every $1 \leq i \leq k$, an isomorphism over the generic point
	\[v_i: \overline \E_{0,i-1}/\overline \E_{0,i} \hookrightarrow \E_{n,i}/\E_{n,i-1} \]
of vector bundles of the same rank.

\smallskip

b) We remark that for all $1 \leq i \leq r$, there exists $1 \leq \ell \leq k$ such that $r_{\ell-1}<i \leq r_\ell$. Then the homomorphism of vector bundles $u_i:\bigwedge^i \overline \E_0 \lra \bigwedge^i \E_n$ factors through
\begin{align*}
\bigwedge^i \overline \E_0 & \twoheadrightarrow \bigotimes_{1 \leq j \leq \ell-1} \det \left(\overline \E_{0,j-1}/\overline \E_{0,j}\right) \bigotimes \bigwedge^{i-r_{\ell-1}} \left(\overline \E_{0,\ell-1}/\overline \E_{0,\ell}\right) \\
& \lra  \bigotimes_{1 \leq j \leq \ell-1} \det \left(\E_{n,j}/\E_{n,j-1}\right) \bigotimes \bigwedge^{i-r_{\ell-1}} \left(\E_{n,\ell}/\E_{n,\ell-1}\right) \hookrightarrow \bigwedge^i \E_n.
\end{align*}
Therefore, the second map which is defined generically by
	\[ \bigotimes_{1 \leq j \leq \ell-1} \det v_j \bigotimes \bigwedge^{i-r_{\ell-1}} v_{\ell} \]
extends to an injection of vector bundles of the same rank. In particular, if we take $i=r_\ell$, then we get an injection
\begin{align}
\det \left(\overline \E_0/\overline \E_{0,\ell}\right) \hookrightarrow \det \E_{n,\ell} \label{eq: injection}
\end{align}
for all $1 \leq \ell \leq k$.

\smallskip

c) Since $\E_n$ is obtained from $\E_0$ by a chain of modifications, the increasing filtration $\E_{n,*}$ induces an increasing filtration \[\E_{0,*}=(0=\E_{0,0} \subsetneq \E_{0,1} \subsetneq \dots \subsetneq \E_{0,k-1} \subsetneq \E_{0,k}=\E_0)\]
by subbundles $\E_{0,i}$ of $\E_0$ of rank $r_i$. By \cite[page 382, lines -6 to -3]{Lau07}, the non-nilpotence conditions of $u_i$ are equivalent to the fact that for every $1 \leq i \leq k$, we have
	\[\overline \E_{0,i} \cap \E^\sigma_{0,i}=0. \]
\end{notation}

\begin{lemma} \label{simple estimates}
Let $E$ be a degenerated shtuka of degree $d$ over an algebraically closed field $\kappa$. Let $\mathfrak r=(r_1,\dots,r_{k-1})$ be the type of $E$, and let $\overline \E_{0,*}$ (resp. $\E_{0,*}$, resp. $\E_{n,*}$) be the associated filtration of $\overline \E_0$ (resp. $\E_0$, resp. $\E_n$). Then

a) For every non-trivial subbundle $\F$ of $\E_0$ and the induced subbundle $\F'$ of $\E_n$ we have an inequality
\begin{align*}
\deg \F' \leq \deg \F + \|\underline \lambda\|.
\end{align*}

\smallskip

b) For every integer $1 \leq i \leq k-1$, we have an inequality  $\deg (\overline \E_0/ \overline \E_{0,i}) \leq \deg \E_{n,i}$.

\smallskip

c) For every integer $1 \leq i \leq k-1$, the quotient sheaf $\overline \E_0/ (\overline \E_{0,i} + \E^\sigma_{0,i})$ is a torsion sheaf  of length at most  $\|\underline \lambda\|$.
\end{lemma}

\begin{proof}
Part a) is standard and is left to the reader. For Part b) notice that by \eqref{eq: injection}, we have an injective morphism
\[ \det(\overline \E_0/ \overline \E_{0,i})=\bigotimes_{j=1}^i \det(\overline \E_{0,j-1}/\overline \E_{0,j}) \hookrightarrow \bigotimes_{j=1}^i \det(\E_{n,j}/\E_{n,j-1})=\det(\E_{n,i}),
\]
which implies that
\[
\deg (\overline \E_0/ \overline \E_{0,i})=\deg(\det(\overline \E_0/ \overline \E_{0,i})) \leq \deg(\det \E_{n,i})=\deg \E_{n,i}.
\]

Finally, Part c) follows from inequalities
\[
\deg (\overline \E_0/ \overline \E_{0,i}) \leq \deg \E_{n,i}\leq \deg \E_{0,i} + \|\underline \lambda\|
\]
the first of which follows from Part b) and the second one from Part a).
\end{proof}

\begin{definition} \label{def: polygon shtuka}
In the above notation, for every HN polygon $p$ and every subbundle $\F$ of $\E_0$, we define
	\[p_E(\F):=\sum^k_{i=1} \big(\Delta p(r_{i-1}+1)+\dots+\Delta p(r_{i-1} + \rk(\F^\sigma \cap \overline \E_{0,i-1}/\F^\sigma \cap \overline \E_{0,i}))\big). \]
\end{definition}	

\begin{definition} \label{def: deg shtuka HN} 
Let $p$ be a HN polygon as in Definition \ref{def: HN polygon}.

We define $\DegSht^{\leq p}_{r,\underline \lambda}$ to be the largest substack of $\DegSht_{r,\underline \lambda}$ such that a geometric point $E=(x,\E,\varphi,\Lc,l,u)$ of $\DegSht_{r,\underline \lambda}$ lies in $\DegSht^{\leq p}_{r,\underline \lambda}$ if and only if for every subbundle $\F$ of $\E_0$, we have the inequality
\begin{equation} \label{numerical condition}
\ndeg_{\E_0} \F \leq p_E(\F)
\end{equation}
where we recall that $\ndeg_{\E_0} \F=\deg \F - \frac{\rk \F}{r} \deg \E_0$ (see Definition \ref{def: HN truncation}). By Proposition \ref{open substack} below,  $\DegSht^{\leq p}_{r,\underline \lambda}\subseteq\DegSht_{r,\underline \lambda}$ is an open substack.

In this case, we will say that the degenerated shtuka $(x,\E,\varphi,\Lc,l,u)$ is bounded by $p$. We also denote by $\DegSht^{\leq p}_{r,\underline \lambda, \mathfrak r}$ (resp. $\DegSht^{d,\leq p}_{r,\underline \lambda}$) the intersection
of  $\DegSht^{\leq p}_{r,\underline \lambda}$ with  $\DegSht_{r,\underline \lambda, \mathfrak r}$ (resp. $\DegSht^{d}_{r,\underline \lambda}$).
\end{definition}

\begin{remark} \label{rem: bounds for HN}
Observe that if a subbundle $\F$ of $\E_0$ satisfies the inequality \eqref{numerical condition}, then
\begin{equation} \label{eq: bounds for HN}
\ndeg_{\E_0} \F \leq p(\rk \F).
\end{equation}

In fact, the sum
	\[p_E(\F)=\sum^k_{i=1} \big(\Delta p(r_{i-1}+1)+\dots+\Delta p(r_{i-1} + \rk(\F^\sigma \cap \overline \E_{0,i-1}/\F^\sigma \cap \overline \E_{0,i}))\big) \]
is a sum of $\rk \F$ different terms of the decreasing sequence $(\Delta p(1),\dots,\Delta p(r))$. It follows that
	\[\ndeg_{\E_0} \F \leq p_E(\F) \leq \sum^{\rk \F}_{i=1} \Delta p(i)=p(\rk \F). \]
Then $\ndeg_{\E_0} \F \leq p(\rk \F)$ as desired.
\end{remark}

\begin{proposition} \label{open substack}
The stack $\DegSht^{\leq p}_{r,\underline \lambda}$ is an open substack of $\DegSht_{r,\underline \lambda}$. Moreover, it contains $\Sht^{\leq p}_{r,\underline \lambda}$ as an open substack.
\end{proposition}

\begin{proof}
Denote by $\DegSht^{\leq' p}_{r,\underline \lambda}$ the largest substack of $\DegSht_{r,\underline \lambda}$ such that
a geometric point $E=(x,\E,\varphi,\Lc,l,u)$ of $\DegSht_{r,\underline \lambda}$ lies in $\DegSht^{\leq' p}_{r,\underline \lambda}$ if and only if for every subbundle $\F$ of $\E_0$, we have the inequality (\ref{eq: bounds for HN}). Then $\DegSht^{\leq' p}_{r,\underline \lambda}$ is known to be an open substack of $\DegSht_{r,\underline \lambda}$ and it follows from Remark \ref{rem: bounds for HN} that $\DegSht^{\leq p}_{r,\underline \lambda}$ is a substack of $\DegSht^{\leq' p}_{r,\underline \lambda}$.

Using this observation together with the Chevalley theorem we conclude that the substack $\DegSht^{\leq p}_{r,\underline \lambda}\subseteq\DegSht_{r,\underline \lambda}$ is constructible. So for the first assertion of the proposition
it remains to show that $\DegSht^{\leq p}_{r,\underline \lambda}\subseteq\DegSht_{r,\underline \lambda}$ is closed under generalization.

Let $E=(x,\E,\varphi,\Lc,l,u)$ be a degenerated shtuka of type $\mathfrak r$ over a field and $E'=(x',\E',\varphi',\Lc',l',u')$ be a specialization of $E$ over a residue field. We will show that if $E'$ is bounded by $p$, then $E$ is also bounded by $p$. First we observe that  the type $\mathfrak r'=(r'_1,\ldots,r'_{k'-1})$ of $E'$ is a refinement of $\mathfrak r=(r_1,\ldots,r_{k-1})$. The filtration $\{\overline \E_{0,i}\}_i$, indexed by $i=0,\ldots, k$, specializes to a filtration  $\{\overline {\E_{0,i}}'\}_i$ of ${ \overline \E_0'}$. Moreover, the filtration $\{\overline \E'_{0,i'}\}_{i'}$ of ${ \overline \E_0'}$, indexed by $i'=0,\ldots, k'$, is a refinement of $\{\overline {\E_{0,i}}'\}_i$.

Let $\F$ be a subbundle of $\E_0$. Since $\E_0'$ is a specialization of $\E_0$, the properness of the Quot scheme implies that the subsheaf $\F \subset \E_0$ specializes to a subsheaf $\F'' \subset \E_0'$ such that $\rk \F''=\rk \F$ and $\deg \F''=\deg \F$. We denote by $\F' \subset \E_0'$ the  subbundle generated by $\F''$. Then to show the inequality \eqref{numerical condition} for $\F$ it suffices to show the following inequalities:
\begin{align*}
\deg \F \leq \deg \F' \leq \frac{\rk \F'}{r} \deg \E_0' + p_{E'}(\F') \leq \frac{\rk \F}{r} \deg \E_0 + p_E(\F).
\end{align*}

The first inequality is clear. Since $E'$ is bounded by $p$, the second inequality follows from the inequality \eqref{numerical condition} applied to $\F'$. And the last inequality follows from Claim \ref{inequality} below.

Finally, for the second assertion, we observe that if $\mathfrak r=\emptyset$, the open stratum is just the stack $\Sht^{\leq p}_{r,\underline \lambda}$ classifying shtukas bounded by $p$. Then the assertion follows.
\end{proof}

\begin{claim} \label{inequality}
We have $p_{E'}(\F') \leq p_{E}(\F)$.
\end{claim}

\begin{proof}[Proof of Claim \ref{inequality}]
Recall that $p_{E}(\F)= \sum_{A_j\in A} \Delta p(A_j)$, where

\begin{align*}
A = \bigsqcup^k_{i=1} \{r_{i-1}+1,\dots,r_{i-1} + a_i\},\quad  a_i &:= \rk(\F^\sigma \cap \overline \E_{0,i-1}/\F^\sigma \cap \overline \E_{0,i}),
\end{align*}

and similarly, $p_{E'}(\F')= \sum_{A'_j\in A'} \Delta p(A'_j)$, where

\begin{align*}
A' = \bigsqcup^{k'}_{i'=1} \{r'_{i'-1}+1,\dots,r'_{i'-1} + a'_{i'}\}, \quad a_{i'}' &:= \rk(\F'^\sigma \cap \overline \E'_{0,i'-1}/\F'^\sigma\cap \overline \E'_{0,i'}).
\end{align*}

We arrange the elements of $A$ and $A'$ in the increasing order, i.e., $A = \{A_1,A_2,\dots\}$ with $A_1 < A_2 <\dots$ and similarly,
$A' = \{A'_1,A'_2,\dots\}$ with $A'_1 < A'_2 <\dots$. Since $|A|=\rk \F=\rk \F'=|A'|$, it follows from  Lemma \ref{useful inequality}
that it suffices to show that $A_j\leq A'_j$ for all $j$.

If $j=1$, then $A_1=r_{i-1}+1$, where index $i$ satisfies $ \F^\sigma\subseteq \overline \E_{0,i-1}$. Passing to specializations we thus have an inclusion $ \F'^\sigma\subseteq \overline {\E_{0,i-1}}'$. Since the filtration $\{\overline \E'_{0,i'}\}_{i'}$ is a refinement of
$\{\overline {\E_{0,i}}'\}_i$, this implies an inequality $A_1= r_{i-1}+1\leq A'_1$.

Suppose that for some integer $j \geq 1$, we have $A_j \leq A'_j$. We will show that $A_{j+1} \leq A'_{j+1}$. If $A_{j+1}=A_j+1$, then the inequality $A_j \leq A'_j$ implies that
	\[A_{j+1}=A_j+1 \leq A'_j+1 \leq A'_{j+1}. \]
Otherwise, there exists an integer $1 \leq i < k$ such that $A_{j+1}=r_i +1$. Moreover, an index $j$ satisfies
	\[j=a_1+\dots+a_i=\rk(\F^\sigma/\F^\sigma \cap \overline \E_{0,i})= \rk(\F^\sigma)-\rk(\F^\sigma \cap \overline \E_{0,i}). \]

By a similar argument, we get an inequality $A'_{j'+1} \geq r_i +1$, where
\[
j':=\rk(\F'^\sigma/\F'^\sigma \cap \overline {\E_{0,i}}')= \rk(\F'^\sigma)-\rk(\F'^\sigma \cap \overline {\E_{0,i}}').
\]

Finally, combining an equality $\rk\F=\rk\F'$ with an inequality
\[
\rk(\F'^\sigma \cap \overline {\E_{0,i}}')\geq \rk(\F^\sigma \cap \overline \E_{0,i}),
\]
we thus conclude that $j'\leq j$ which implies an inequality
\[
A_{j+1}=r_i+1 \leq A'_{j'+1}\leq A_{j+1}'.
\]
\end{proof}

\begin{notation} \label{mu1}
From now on, we will choose $\mu \in \mathbb{Q}^+$ which is sufficiently large depending only on $r$ and the genus $g$ of the curve $X$. We recall that $\|\underline \lambda\|$ is defined as in \eqref{eq:max} and set
\begin{equation} \label{definition mu1}
\mu_1:=\mu+2r\|\underline \lambda\|.
\end{equation}
\end{notation}

\begin{proposition} \label{inclusion}
Let $d$ be an integer and $p$ be a $\mu_1$-convex HN polygon (see Definition \ref{def: HN polygon} b)). Let $E=(x,\E,\varphi,\Lc,l,u)$ be a geometric point of $\DegSht^{d,\leq p}_{r,\underline \lambda,\mathfrak r}$. Then for every $1 \leq i \leq k-1$, we have
	\[\mu^-(\E_{n,i})-\mu^+(\E_n/\E_{n,i})>\mu. \]
Here $\mu^-$ (resp. $\mu^+$) denotes the minimal slope of quotients (resp. the maximal slope of subbundles).
\end{proposition}

\begin{proof}
Let $\F'$ be a non-trivial subbundle of $\E_n$. We denote by $\F$ the induced subbundle of $\E_0$. Then it follows that $\rk \F' = \rk \F$ and
\begin{align*}
\deg \F' \leq \deg \F + \|\underline \lambda\|.
\end{align*}
Thus
	\[\ndeg_{\E_n} \F' \leq \ndeg_{\E_0} \F + \|\underline \lambda\|. \]
By Remark \ref{rem: bounds for HN}, the inequality \eqref{eq: bounds for HN} for $\F$ implies that
\begin{equation} \label{eq subbundle En}
\ndeg_{\E_n} \F' \leq \ndeg_{\E_0} \F + \|\underline \lambda\| \leq p(\rk \F) + \|\underline \lambda\|=p(\rk \F') + \|\underline \lambda\|.
\end{equation}
In particular, we get
	\[\ndeg_{\E_n} \E_{n,i} \leq p(r_i)+ \|\underline \lambda\|. \]
Now, consider the subbundle $\F$ of $\E_0$ such that $\F^\sigma=\overline \E_{0,i}$. Inequality \eqref{numerical condition} for $\F$ implies that
	\[\ndeg_{\overline \E_0} \overline \E_{0,i}=\ndeg_{\E_0} \F \leq - p(r_i). \]
By Lemma \ref{simple estimates} b), we get
\begin{equation} \label{eq En}
\ndeg_{\E_n} \E_{n,i} \geq \ndeg_{\overline \E_0} \overline \E_0/\overline \E_{0,i} \geq p(r_i).
\end{equation}

\begin{lemma} \label{bound for mu}
We have the following inequality
	\[\mu^-(\E_{n,i}) \geq \frac{d}{r} + \Delta p(r_i)-\|\underline \lambda\|. \]
\end{lemma}

\begin{proof}[Proof of Lemma \ref{bound for mu}]
Let $\F'$ be a non-trivial subbundle of $\E_{n,i}$. Then it is a non-trivial subbundle of $\E_n$. By inequalities \eqref{eq subbundle En} and \eqref{eq En}, we get
\begin{align*}
\mu(\E_{n,i}/\F') &=\frac{\deg (\E_{n,i}/\F')}{\rk (\E_{n,i}/\F')} \\
&\geq \frac{d}{r}+\frac{1}{r_i-\rk(\F')}(p(r_i)-p(\rk \F') - \|\underline \lambda\|) \\
&\geq \frac{d}{r} + p(r_i)-p(r_i-1)-\|\underline \lambda\| \\
&=\frac{d}{r} + \Delta p(r_i)-\|\underline \lambda\|.
\end{align*}
The last inequality follows from the fact that $p$ is convex. We deduce that
	\[\mu^-(\E_{n,i})=\min_{\F' \subsetneq\E_{n,i}} \{\mu(\E_{n,i}/\F')\} \geq \frac{d}{r} + \Delta p(r_i)-\|\underline \lambda\|. \]
The proof of Lemma \ref{bound for mu} is finished.
\end{proof}

We continue the proof of Proposition \ref{inclusion}. By similar arguments, we get
	\[\mu^+(\E_n/\E_{n,i}) \leq \frac{d}{r} + \Delta p(r_i+1)+\|\underline \lambda\|. \]
Since $p$ is $\mu_1$-convex, we deduce
	\[\mu^-(\E_{n,i})-\mu^+(\E_n/\E_{n,i}) \geq \Delta p(r_i)-\Delta p(r_i+1)-2\|\underline \lambda\| > \mu_1-2\|\underline \lambda\| \geq \mu. \]
The proof of Proposition \ref{inclusion} is finished.
\end{proof}

\begin{lemma} \label{estimation}
Let $E$ be as in Lemma \ref{simple estimates} which is bounded by $p$. Let $\mathfrak r=(r_1,\dots,r_{k-1})$ be the type of $E$, $\overline \E_{0,*}$ (resp. $\E_{0,*}$) be the associated filtration of $\overline \E_0$ (resp. $\E_0$). Then for every $i$, we have the following inequalities
\begin{align*}
-p(r_i) - \|\underline \lambda\| \leq & \ndeg_{\overline \E_0} \overline \E_{0,i} \leq -p(r_i), \\
p(r_i) - \|\underline \lambda\| \leq & \ndeg_{\E_0} \E_{0,i} \leq p(r_i).
\end{align*}
\end{lemma}

\begin{proof}
Inequality \eqref{numerical condition} implies the inequalities
\begin{align*}
\ndeg_{\overline \E_0} \overline \E_{0,i} &\leq -p(r_i), \\
\ndeg_{\E_0} \E_{0,i} &\leq p(r_i).
\end{align*}

Combining these inequalities with the fact that the length of the torsion sheaf $\overline \E_0/ (\overline \E_{0,i} + \E^\sigma_{0,i})$ is bounded by $\|\underline \lambda\|$ (see Lemma \ref{simple estimates}), we get the other inequalities
\begin{align*}
\ndeg_{\overline \E_0} \overline \E_{0,i} &\geq -\ndeg_{\E_0} \E_{0,i}-\|\underline \lambda\| \geq -p(r_i) - \|\underline \lambda\|, \\
\ndeg_{\E_0} \E_{0,i} &\geq -\ndeg_{\overline \E_0} \overline \E_{0,i}-\|\underline \lambda\| \geq p(r_i) - \|\underline \lambda\|.
\end{align*}
The proof is finished.
\end{proof}

\subsection{Compactifications}

\begin{definition} \label{def: generic}
Let $d$ be an integer and let $p$ be a HN polygon. We will say that $p$ is {\it $d$-generic} if for every integer $0< k <r$ and for every sequence of integers $(r_1,\dots,r_k)$ such that $0 < r_1< \dots < r_k \leq r$, the number
	\[\frac{k}{r} d + \Delta p(r_1)+\dots+\Delta p(r_k) \]
is not an integer.
\end{definition}

We are ready to state the first theorem of this paper.

\begin{theorem} \label{thm: GLr}
Let $d$ be an integer and $p$ be a $d$-generic, $\mu_1$-convex HN polygon. Then the morphism
	\[ \DegSht^{d,\leq p}_{r,\underline \lambda} \lra X^n \]
is proper.
\end{theorem}

\begin{remark}
a) In their works, Drinfeld \cite{Dri89} and Lafforgue \cite{Laf98} constructed one family of compactifications and used the semistable reduction \`a la Langton to prove the properness of their compactifications.

\smallskip

b) In \cite{ND07}, the first author introduces the compactifications $\DegSht^{d,\leq p}_{r,\underline \lambda}$ and uses the Geometric Invariant Theory (GIT) to show that they are compactifications of $\Sht^{\leq p}_{r,\underline \lambda}$ under a mild restriction that the cardinality of the finite field $\Fq$ is sufficiently large with respect to $r$ (see \cite[Théorème VII.3.3]{ND07}). It is also shown that the family of compactifications constructed by Lafforgue lies in this bigger family if the polygon $p$ is well chosen (see \cite[Théorème VI.1.1]{ND07}). As remarked in \textit{loc. cit.}, one of the advantages of the GIT method is that the numerical conditions \eqref{numerical condition} arise more naturally.
\end{remark}

We will give a proof of the previous theorem by the semistable reduction à la Langton. For the stacks of Drinfeld shtukas, our proof is more direct and conceptual than that of Lafforgue \cite{Laf98}. Another advantage of the semistable reduction method is that we can extend it immediately to construct compactifications of stacks of $\D$-shtukas.


\section{Defect of subbundles} \label{sec: defect}

In this section we introduce the notion of the defect of a subbundle (see Definition \ref{def: defect}) and prove its basic properties (see Theorem \ref{thm: defect}).

\subsection{Setup}

In what follows, let $\kappa$ be an algebraically closed field containing $\Fq$. Recall that the constant $\mu_1$ is given as in \eqref{definition mu1} (see Notation \ref{mu1}). Let $d$ be an integer and $p$ be a HN polygon which is $d$-generic (see Definition \ref{def: generic}) and $\mu_1$-convex (see Definition \ref{def: HN polygon}).

We will fix a degenerated shtuka $E=(x,\E,\varphi,\Lc,l,u)$ of rank $r$ and of degree $d$ over $\kappa$. Let $\mathfrak r=(r_1,\dots,r_{k-1})$ be its type. Then we get two different filtrations (see Section \ref{sec: GenSht}):

i) $\overline \E_{0,*}$ is a strictly decreasing filtration by subbundles $\overline \E_{0,i}$ of $\overline \E_0=\E^{\sigma}_0$ of rank $r-r_i$,

\smallskip

ii) $\E_{n,*}$ is a strictly increasing filtration by subbundles $\E_{n,i}$ of $\E_n$ of rank $r_i$, which induces a strictly increasing filtration $\E_{0,*}$  by subbundles $\E_{0,i}$ of $\E_0$.

\smallskip

\begin{definition} \label{def: defect}
For every subbundle $\F$ of $\E_0$, the {\it $p$-defect} of $\F$ is given by
	\[\deff \F:=\ndeg_{\E_0} \F-p_E(\F) \]
where we recall (see Definitions \ref{def: HN truncation} and \ref{def: polygon shtuka}) that
\begin{align*}
\ndeg_{\E_0} \F &=\deg \F - \frac{\rk \F}{r} d, \\
p_E(\F) &=\sum^k_{i=1} \big(\Delta p(r_{i-1}+1)+\dots+\Delta p(r_{i-1} + \rk(\F^\sigma \cap \overline \E_{0,i-1}/\F^\sigma \cap \overline \E_{0,i}))\big).
\end{align*}
\end{definition}

\begin{lemma} \label{defect stability}
The following assertions are equivalent:

a) $E=(x,\E,\varphi,\Lc,l,u)$  lies in $\DegSht^{d,\leq p}_{r,\underline \lambda}(\kappa)$.

\smallskip

b) For every subbundle $\F$ of $\E_0$, we have $\deff \F \leq 0$.

\smallskip

c) For every nonzero proper subbundle $\F$ of $\E_0$, we have $\deff \F < 0$.
\end{lemma}

\begin{proof}
By Definition \ref{def: deg shtuka HN}, Parts a) and b) are equivalent. Since $p$ is $d$-generic, Parts b) and c) are equivalent.
\end{proof}

\begin{definition}
Let $\F_1$ and $\F_2$ be two subbundles of $\E_0$. We define $\F_1 \vee \F_2$ to be the subbundle of $\E_0$ generated by the subsheaf $\F_1 + \F_2$.
\end{definition}

\begin{proposition} \label{sum intersection}
Let $\F_1$ and $\F_2$ be two subbundles of $\E_0$. Then

i) $\rk \F_1 + \rk \F_2 = \rk (\F_1 \vee \F_2) + \rk (\F_1 \cap \F_2)$.

\smallskip

ii) $\deg \F_1 + \deg \F_2 \leq \deg (\F_1 \vee \F_2) + \deg (\F_1 \cap \F_2)$.

\smallskip

iii) $p_E(\F_1) + p_E(\F_2) \geq p_E(\F_1 \vee \F_2) + p_E(\F_1 \cap \F_2)$.

\smallskip

iv) $\deff \F_1 + \deff \F_2 \leq \deff (\F_1 \vee \F_2) + \deff (\F_1 \cap \F_2)$.

\smallskip

v) Assume that  $\F_1\neq \F_2$ but $\rk(\F^\sigma_1 \cap \overline \E_{0,i-1}/\F^\sigma_1 \cap \overline \E_{0,i})= \rk(\F^\sigma_2 \cap \overline \E_{0,i-1}/\F^\sigma_2 \cap \overline \E_{0,i})$ for all $i$. Then
	\[\deff \F_1 + \deff \F_2 + \mu_1 < \deff (\F_1 \vee \F_2) + \deff (\F_1 \cap \F_2). \]
\end{proposition}

\begin{proof}
Parts i) and ii) are standard. Part iv) is an immediate consequence of Parts i), ii) and iii).

Now let us prove Part iii). For every $1 \leq i \leq k$, we set
\begin{align*}
a_i &:= \rk(\F^\sigma_1 \cap \overline \E_{0,i-1}/\F^\sigma_1 \cap \overline \E_{0,i}), \\
b_i &:= \rk(\F^\sigma_2 \cap \overline \E_{0,i-1}/\F^\sigma_2 \cap \overline \E_{0,i}), \\
a_i' &:= \rk((\F_1 \cap \F_2)^\sigma \cap \overline \E_{0,i-1}/(\F_1 \cap \F_2)^\sigma \cap \overline \E_{0,i}), \\
b_i' &:= \rk((\F_1 \vee \F_2)^\sigma \cap \overline \E_{0,i-1}/(\F_1 \vee \F_2)^\sigma \cap \overline \E_{0,i}).
\end{align*}

We claim that these integers verify the following properties:

1) For every $1 \leq i \leq k$, we have
	\[ 0 \leq a_i' \leq a_i \leq r_i-r_{i-1}=\rk (\overline \E_{0,i-1}/\overline \E_{0,i}), \]
and
	\[ 0 \leq b_i \leq b_i' \leq r_i-r_{i-1}. \]

1') For every $1 \leq i \leq k$, $a_i' \leq a_i \leq b_i'$ and $a_i' \leq b_i \leq b_i'$.

2) For every $1 \leq i < k$, $(b_1'-b_1)+\dots+(b_i'-b_i) \leq (a_1-a_1')+\dots+(a_i-a_i')$.

3) Finally, $(b_1'-b_1)+\dots+(b_k'-b_k) = (a_1-a_1')+\dots+(a_k-a_k')$.

The assertions 1), 1') are clear. The assertion 3) follows from the fact that the embedding $\F_1/\F_1 \cap \F_2 \hookrightarrow \F_1 \vee \F_2/\F_2$ is an embedding of vector bundles of the same rank. By 3), the inequality 2) is equivalent to the inequality
	\[(a_{i+1}-a_{i+1}')+\dots+(a_k-a_k') \leq (b_{i+1}'-b_{i+1})+\dots+(b_k'-b_k) \]
which follows from the embedding of vector bundles
	\[\F^\sigma_1 \cap \overline \E_{0,i}/(\F_1 \cap \F_2)^\sigma \cap \overline \E_{0,i} \hookrightarrow (\F_1 \vee \F_2)^\sigma \cap \overline \E_{0,i}/\F^\sigma_2 \cap \overline \E_{0,i}. \]

By 1) and 1'), it makes sense to consider the following sets of positive integers:
\begin{align*}
A = \bigsqcup^k_{i=1} \{r_{i-1}+a_i'+1,\dots,r_{i-1} + a_i\}, \\
B= \bigsqcup^k_{i=1} \{r_{i-1}+b_i+1,\dots,r_{i-1} + b_i'\}.
\end{align*}

We arrange the elements of $A$ and $B$ in the strictly increasing order, i.e., $A = \{A_1,A_2,\dots\}$ with $A_1 < A_2 <\dots$ and similarly, $B = \{B_1,B_2,\dots\}$ with $B_1 < B_2 <\dots$. By 3), the sets $A$ and $B$ have the same cardinality. Moreover, for every integer $1 \leq j \leq |A|$, we show that $A_j \leq B_j$ (see Lemma \ref{AB} below). By Lemma \ref{useful inequality}, we get
	\[\sum_j \Delta p(A_j) \geq \sum_j \Delta p(B_j) \]
which can be rewritten as
	\[\sum^k_{i=1} \big(\Delta p(r_{i-1}+a_i'+1)+\dots+\Delta p(r_{i-1} + a_i)\big) \geq \sum^k_{i=1} \big(\Delta p(r_{i-1}+b_i+1)+\dots+\Delta p(r_{i-1} + b_i')\big), \]
or equivalently,
	\[p_E(\F_1) - p_E(\F_1 \cap \F_2) \geq p_E(\F_1 \vee \F_2) -p_E(\F_2). \]
This implies  that
	\[p_E(\F_1) + p_E(\F_2) \geq p_E(\F_1 \vee \F_2) + p_E(\F_1 \cap \F_2) \]
as desired.

\begin{lemma} \label{AB}
a) For every integer $1 \leq j \leq |A|$, we have $A_j \leq B_j$.

\smallskip

b) The following assertions are equivalent:

\smallskip

i) For every integer $1 \leq j \leq |A|$, we have $A_j = B_j$.

\smallskip

ii) For every integer $1 \leq i \leq k$, we have either $a_i'=a_i$ and $b_i=b_i'$ or $a_i'=b_i$ and $a_i=b_i'$.
\end{lemma}

\begin{proof}[Proof of Lemma \ref{AB}]
For Part a), the assertion is vacuous if $A$ is empty. Otherwise, let $i$ be the first nonempty block of $A$. By 2), all blocks of $B$ preceding $i$ are empty. If block $i$ of $B$ is empty, then $A_1<B_1$. Otherwise $A_1=r_{i-1}+a_i'+1\leq r_{i-1}+b_i+1=B_1$ by 1'). Suppose that for some integer $j \geq 1$, $A_j \leq B_j$. We will show that $A_{j+1} \leq B_{j+1}$. In fact, if $A_{j+1}=A_j+1$, the inequality $A_j \leq B_j$ implies that
	\[A_{j+1}=A_j+1 \leq B_j+1 \leq B_{j+1}. \]
Otherwise, there exists an integer $1 \leq i < k$ such that $A_{j+1}=r_i + a_{i+1}'+1$. Moreover, we have the following formula for $j$:
	\[j=(a_1-a_1')+\dots+(a_i-a_i'). \]
By 2),
	\[j \geq (b_1'-b_1)+\dots+(b_i'-b_i). \]
Therefore, $B_{j+1} \geq r_i + b_{i+1}+1$. Hence by 1'), we conclude that
	\[A_{j+1}=r_i + a_{i+1}'+1 \leq r_i + b_{i+1}+1 \leq B_{j+1}. \]

We will now prove Part b). By inequalities 1), the intersection $A\cap (r_{i-1},r_i]$ equals
$\{r_{i-1}+a'_i+1,...,r_{i-1}+a_i\}$ and  $B\cap (r_{i-1},r_i]$ equals
$\{r_{i-1}+b_i+1,...,r_{i-1}+b'_i\}$. Therefore $A_j=B_j$ for all $j$ if and only if we have equality of sets
	\[\{r_{i-1}+a'_i+1,...,r_{i-1}+a_i\}=\{r_{i-1}+b_i+1,...,r_{i-1}+b'_i\} \]
for all $i$, which is equivalent to ii).
\end{proof}

The proof of iii) of Proposition \ref{sum intersection} is complete.

It remains to prove Part v). With the previous notation, we have  $\F_1\neq \F_2$ but $a_i=b_i$ for all $i$. Assume that
	\[\deff \F_1 + \deff \F_2 + \mu_1 \geq \deff (\F_1 \vee \F_2) + \deff (\F_1 \cap \F_2). \] Then arguing as in the proof of Part iii) and using Lemma \ref{useful inequality}, we have $A_j=B_j$ for all $1\leq j \leq |A|$. Then by our assumption and Lemma \ref{AB} b), we have $a_i=a'_i=b_i$ for all $i$. This implies that $\rk \F_1=\rk (\F_1\cap \F_2) =
\rk \F_2$, that is, $\F_1=\F_2$, a contradiction.

The proof of Proposition \ref{sum intersection} is finished.
\end{proof}

\begin{lemma} \label{sum intersection2}
Let $\F_1$ and $\F_2$ be two subbundles of $\E_0$. Suppose that the following conditions hold:

i) $\F_1 \cap \F_2=0$ and $\F_1 \vee \F_2=\E_0$,

\smallskip

ii) $p_E(\F_1) + p_E(\F_2) =0$.

Then for every $j \in \{1,2\}$ and every $1 \leq i \leq k$, we have either $\rk (\F^\sigma_j \cap \overline \E_{0,i-1}/\F^\sigma_j \cap \overline \E_{0,i})=0$ or $\rk (\F^\sigma_j \cap \overline \E_{0,i-1}/\F^\sigma_j \cap \overline \E_{0,i})=r_i-r_{i-1}$.
\end{lemma}

\begin{proof}
We keep the notation of Proposition \ref{sum intersection} and its proof. In particular, for every $1 \leq i \leq k$, we set
\begin{align*}
a_i &= \rk(\F^\sigma_1 \cap \overline \E_{0,i-1}/\F^\sigma_1 \cap \overline \E_{0,i}), \\
b_i &= \rk(\F^\sigma_2 \cap \overline \E_{0,i-1}/\F^\sigma_2 \cap \overline \E_{0,i}), \\
a_i' &= \rk((\F_1 \cap \F_2)^\sigma \cap \overline \E_{0,i-1}/(\F_1 \cap \F_2)^\sigma \cap \overline \E_{0,i})=0, \quad \text{(since $\F_1 \cap \F_2=0$}), \\
b_i' &= \rk((\F_1 \vee \F_2)^\sigma \cap \overline \E_{0,i-1}/(\F_1 \vee \F_2)^\sigma \cap \overline \E_{0,i})=r_i-r_{i-1}, \quad \text{(since $\F_1 \vee \F_2=\E_0$}).
\end{align*}
By Proposition \ref{sum intersection} iii), we obtain
	\[p_E(\F_1) + p_E(\F_2) \geq p_E(\F_1 \cap \F_2)+p_E(\F_1 \vee \F_2)=p_E(0)+p_E(\E_0)=0. \]
By ii), this inequality is in fact an equality. Lemma \ref{AB} b) implies that

i) For every $1 \leq i \leq k$, $a_i-a_i'=b_i'-b_i$, or equivalently
	\[a_i=(r_i-r_{i-1})-b_i. \]

\smallskip

ii) If $a_i-a_i'>0$ or equivalently $a_i>0$, then $a_i=b_i'=r_i-r_{i-1}$.

We deduce that either $a_i=0$ and $b_i=r_i-r_{i-1}$, or $a_i=r_i-r_{i-1}$ and $b_i=0$. The proof is now complete.
\end{proof}

\begin{notation}
We set $\overline \E_0:=\E^\sigma_0$. Let $V$ be the generic fiber of $\E_0$ which is a vector space of dimension $r$ over $F_\kappa:=\operatorname{Frac}(F \otimes_{\Fq} \kappa)$ (the function field of $X \times \kappa$). We put $\overline V=V^\sigma$. Let $\F$ be a subbundle of $\E_0$, then the generic fiber $W$ of $\F$ is an $F_\kappa$-subspace of $V$. This map gives a bijection between the set of subbundles of $\E_0$ and the set of $F_\kappa$-subspaces of $V$. Let $W$ be an $F_\kappa$-subspace of $V$, denote by $\E_{0,W}$ the corresponding subbundle of $\E_0$.

Via this bijection, we get the following data

i) a strictly decreasing filtration $\overline \E_{0,*}$ by subbundles $\overline \E_{0,i}$ of $\overline \E_0=\E^{\sigma}_0$ of rank $r-r_i$ induces a strictly decreasing filtration $\overline V_*$ by subspaces $\overline V_i$ of $\overline V$ of dimension $r-r_i$,

\smallskip

ii) a strictly increasing filtration $\E_{0,*}$  by subbundles $\E_{0,i}$ of $\E_0$ of rank $r_i$ induces a strictly increasing filtration $V^\sigma_*$ by subspaces $V^\sigma_i$ of $\overline V$ of dimension $r_i$,

\smallskip

iii) isomorphisms over the generic point
\begin{equation*}
v_i: \overline \E_{0,i-1}/\overline \E_{0,i} \iso \E_{n,i}/\E_{n,i-1}
\end{equation*}
induce isomorphisms
\begin{equation} \label{eq:vi}
v_i:\overline V_{i-1}/\overline V_i \iso V_i/V_{i-1}.
\end{equation}

Moreover, for every $i$, equalities $\overline \E_{0,i} \cap \E^\sigma_{0,i}=0$ imply $\overline V_i \cap V^\sigma_i=0$, or equivalently $\overline V_i \oplus V^\sigma_i=\overline V$. This implies that we have a decomposition
$\overline{V}_{i-1}= \overline{V}_{i}\oplus
(\overline{V}_{i-1}\cap V^{\sigma}_i) $
for every $i$, hence a decomposition
\begin{equation} \label{decomposition}
\overline V=\bigoplus^k_{i=1} \left(\overline V_{i-1} \cap V^\sigma_i \right).
\end{equation}
\end{notation}

\begin{definition} \label{def: compatible good}
We keep the previous notation.

a) Let $W$ be a $F_\kappa$-subspace of $V$. We say that $W$ is {\it compatible} with the decomposition (\ref{decomposition}) (or {\it compatible} for short) if
	\[W^\sigma=\bigoplus^k_{i=1} \left(W^\sigma \cap \overline V_{i-1} \cap V^\sigma_i \right). \]

\smallskip

b) Let $W$ be a $F_\kappa$-subspace of $V$. We say that $W$ is {\it good} if it is compatible and for every $i$, the isomorphism $v_i:\overline V_{i-1}/\overline V_i \iso V_i/V_{i-1}$ induces an isomorphism
	\[(W^\sigma \cap \overline V_{i-1})/(W^\sigma \cap \overline V_i) \iso (W \cap V_i)/(W \cap V_{i-1}). \]

\smallskip

c) Let $\F$ be a subbundle of $\E_0$. We say that $\F$ is {\it compatible} (resp. {\it good}) if the generic fiber of $\F$ is compatible (resp. good).
\end{definition}

\subsection{Assumption} \label{sec: assumption}

Since the values of $\deff(\F)$ run over rational numbers with bounded denominators and remain bounded from above when $\F$ runs through all subbundles of $\E_0$, we can always choose a subbundle $\F_{\max}$ of $\E_0$ such that the $p$-defect of $\F_{\max}$ takes the maximal value. Suppose that $\deff \F_{\max}>0$. In particular, $\F_{\max}$ will be a proper subbundle of $\E_0$.

We note that by Lemma \ref{defect stability}, the assumption is equivalent to the fact that $E$ does not belong to $\DegSht^{d,\leq p}_{r,\underline \lambda}(\kappa)$.

\begin{proposition} \label{maximal defect}
Suppose that we are in the situation of Section \ref{sec: assumption}. Then there exists a unique subbundle $\F_{\max}$ of $\E_0$ such that $\deff \F_{\max}$ is maximal.
\end{proposition}

\begin{proof}[Proof]
Suppose that there exist two subbundles $\F_1 \neq \F_2$ of $\E_0$ such that $\deff \F_1$ and $\deff \F_2$ are maximal. We consider the subbundles $\F_1 \cap \F_2$ and $\F_1 \vee \F_2$ of $\E_0$. By Proposition \ref{sum intersection} iv),
	\[\deff \F_1+\deff \F_2 \leq \deff (\F_1 \cap \F_2) +\deff (\F_1 \vee \F_2). \]
Therefore, $\deff (\F_1 \cap \F_2)$ and $\deff (\F_1 \vee \F_2)$ are also maximal.

It implies that there exist $\F_1 \subsetneq \F_2$ such that $\deff \F_1$ and $\deff \F_2$ are maximal. Since $\deff \F_1=\deff \F_2$, it implies that the expression
	\[\frac{\rk (\F_2/\F_1)}{r} d+\sum^k_{i=1} (\Delta p(r_{i-1}+\rk(\F^\sigma_1 \cap \overline \E_{0,i-1}/\F^\sigma_1 \cap \overline \E_{0,i})+1)+\dots+\Delta p(r_{i-1}+\rk(\F^\sigma_2 \cap \overline \E_{0,i-1}/\F^\sigma_2 \cap \overline \E_{0,i}))) \]
takes the integral value $\deg \F_2 - \deg \F_1$. We obtain a contradiction to the hypothesis that $p$ is $d$-generic (see Definition \ref{def: generic}). The proof is finished.
\end{proof}

\begin{proposition} \label{compatible}
The subbundle $\F=\F_{\max}$ from Proposition \ref{maximal defect} is compatible with the decomposition (\ref{decomposition}).
\end{proposition}

\begin{proof}[Proof]
Let $W$ be the generic fiber of $\F$. We claim that $W^\sigma$ is compatible with the decomposition
$V^{\sigma}=\bigoplus_{i=1}^k(\overline V_{i-1} \cap V^\sigma_{i})$, i.e.,
\begin{equation} \label{eq: compatible}
W^\sigma=\bigoplus_{i=1}^k\left(W^\sigma\cap\overline V_{i-1} \cap V^\sigma_{i}\right).
\end{equation}
For every $i=1,\ldots,k$, we denote by $\wt{W}_i\subseteq  V_i^{\sigma}\cap\overline{V}_{i-1}$ the subspace, which corresponds to the subspace
\[
W^\sigma\cap V_i^{\sigma}/W^\sigma \cap V^\sigma_{i-1} \subseteq V_i^{\sigma}/V^\sigma_{i-1}
\]
under a natural isomorphism
\[
V_i^{\sigma}\cap\overline{V}_{i-1}\iso V_i^{\sigma}/V^\sigma_{i-1}.
\]
Finally, let $W'\subseteq V$ be the vector subspace such that its $\sigma$-conjugate
$W'^{\sigma}\subseteq V^{\sigma}$ corresponds under the natural isomorphism
$\bigoplus_{i=1}^k(\overline V_{i-1} \cap V^\sigma_{i})\iso V^{\sigma}$ to
\[
\bigoplus_{i=1}^k \wt{W}_i\subseteq\bigoplus_{i=1}^k( \overline V_{i-1} \cap V^\sigma_{i}).
\]

Notice that $W$ is compatible wtih the decomposition (\ref{decomposition}) if and only if $W'=W$. Let $\F'$ be the subbundle of $\E_0$ whose generic fiber corresponds to $W'\subseteq V$. It suffices to prove that $\F'=\F$.

\begin{lemma} \label{compatible lemma1}
The subbundle $\F'$ verifies the following properties:

a) $\rk \F'=\rk \F$.

\smallskip

b) $\deg \F' \geq \deg \F -(k-1)\|\underline \lambda\|$.

\smallskip

c) If $\F'\neq \F$, then $p_E(\F') < p_E(\F) -\mu_1$.
\end{lemma}

\begin{proof}[Proof of Lemma \ref{compatible lemma1}]
For Part a), notice that we have a sequence of equalities
\begin{align*}
\rk\F'&=\dim W'=\sum_{i=1}^k\dim\wt{W}_i \\
&=\sum_{i=1}^k\dim(\overline{V}_{i-1}\cap W^{\sigma}/\overline{V}_i\cap W^{\sigma})=\dim W^{\sigma}=\dim W \\
&=\rk\F.
\end{align*}

For Part b), let $\wt{\F}_i\subseteq\E^{\sigma}_{0,i}\cap\overline{\E}_{i-1}$ be the vector subbundle, whose generic fiber is $\wt{W}_i$.
Then the injective morphism $\bigoplus_{i=1}^k \E_{0,i}^{\sigma}\cap\overline{\E}_{0,i-1}\to \E_0^{\sigma}$ induces an injective morphism
$\oplus_{i=1}^k \wt{\F}_i\to\F^{\sigma}$ with a torsion cokernel. In particular, we have an inequality
\begin{equation} \label{Eq:inequality 1}
\deg\F'=\deg\F'^{\sigma}\geq \sum_{i=1}^k \deg\wt{\F}_i.
\end{equation}
Next, by Lemma \ref{simple estimates} c), for every $i=1,\ldots,k$ we have an injective morphism $\overline \E_{0,i-1}\cap \E^{\sigma}_{0,i} \hookrightarrow \E^\sigma_{0,i}/\E^\sigma_{0,i-1}$ of vector bundles of the same rank, whose cokernel is a torsion sheaf of length bounded by $\|\underline \lambda\|$. Moreover, this morphism is clearly an isomorphism for $i=1$. Therefore the induced morphism
$\wt{\F}_i \hookrightarrow \F^{\sigma}\cap\E^\sigma_{0,i}/\F^{\sigma}\cap \E^\sigma_{0,i-1}$ also has this property. Hence we have an inequality
\begin{equation} \label{Eq:inequality 2}
\sum_{i=1}^k \deg\wt{\F}_i\geq \sum_{i=1}^k\deg(\F^{\sigma}\cap \E^{\sigma}_{0,i}/\F^{\sigma}\cap \E^{\sigma}_{0,i-1})-(k-1)\|\underline \lambda\|.
\end{equation}
Now the assertion of Part b) follows from inequalities (\ref{Eq:inequality 1}), (\ref{Eq:inequality 2}) and the equality
\[
\sum_{i=1}^k\deg(\F^{\sigma}\cap \E^{\sigma}_{0,i}/\F^{\sigma}\cap \E^{\sigma}_{0,i-1})=\deg \F^{\sigma}=\deg\F.
\]

To conclude, we will prove Part c). The arguments are similar to those given in the proofs of Proposition \ref{sum intersection} iii)
and Claim \ref{inequality}. For every $1 \leq i \leq k$, we set
\begin{align*}
a_i &= \rk(\F^\sigma \cap \overline \E_{0,i-1}/\F^\sigma \cap \overline \E_{0,i}), \\
a_i' &= \rk({\F'}^\sigma \cap \overline \E_{0,i-1}/{\F'}^\sigma \cap \overline \E_{0,i}).
\end{align*}

\begin{lemma} \label{compatible lemma2}
These integers verify the following properties:

a) For every $1 \leq i \leq k$, we have: $0 \leq a_i,a_i' \leq r_i-r_{i-1}=\rk (\overline \E_{0,i-1}/\overline \E_{0,i})$.

\smallskip

b) For every $1 \leq i < k$, we have the inequality $a_1' + \dots + a_i' \leq a_1+ \dots+a_i$. Moreover, if $W$ is not compatible with the  decomposition (\ref{decomposition}), the inequality is strict for some $i$.

\smallskip

c) Finally, $a_1'+\dots+a_k' = a_1+\dots+a_k$.
\end{lemma}

\begin{proof}[Proof of Lemma \ref{compatible lemma2}]

Part a) is clear. Part c) follows from the equality $\rk \F'=\rk \F$. To finish, we will prove Part b). For every $1 \leq i \leq k-1$, we have to show that we have an inequality
\[
\rk({\F'}^\sigma \cap \overline \E_{0,i})\geq \rk({\F}^\sigma \cap \overline \E_{0,i})
\]
and that one of the inequalities is strict if $W'\neq W$.

We have an inequality
\begin{align*}
\rk({\F'}^\sigma \cap \overline \E_{0,i}) &= \dim (W'^{\sigma} \cap \overline V_i) = \dim((\bigoplus_{j=1}^k \wt{W}_j)\cap\overline{V}_i) = \sum_{j\geq i+1}\dim \wt{W}_j\\
&=\sum_{j\geq i+1}\dim (W^{\sigma}\cap V^{\sigma}_j/W^{\sigma}\cap V^{\sigma}_{j-1})=\dim(W^{\sigma}/W^{\sigma}\cap V^{\sigma}_i)\\
&\geq \dim (W^\sigma\cap \overline V_i) = \rk(\F^\sigma \cap \overline \E_{0,i}).
\end{align*}

Moreover, the last inequality is an equality if and only if $W$ satisfies
\[
W^{\sigma}=(W^{\sigma}\cap \overline V_i)\oplus (W^{\sigma}\cap V^{\sigma}_i),
\]
thus we have an equality for all $i$ if and only if the equality \eqref{eq: compatible} holds.  The proof of Lemma \ref{compatible lemma2} is finished.
\end{proof}

We continue the proof of Lemma \ref{compatible lemma1}. By Lemma \ref{compatible lemma2} a), it makes sense to consider two following sets of positive integers:
\begin{align*}
A = \bigsqcup^k_{i=1} \{r_{i-1}+1,\dots,r_{i-1} + a_i\}, \\
A'= \bigsqcup^k_{i=1} \{r_{i-1}+1,\dots,r_{i-1} + a_i'\}.
\end{align*}

We arrange the elements of $A$ and $A'$ in the increasing order, i.e., $A = \{A_1,A_2,\dots\}$ with $A_1 < A_2 <\dots$ and similarly, $A' = \{A_1',A_2',\dots\}$ with $A_1' < A_2' <\dots$. By Lemma \ref{compatible lemma2} c), the sets $A$ and $A'$ have the same cardinality. By Lemma \ref{compatible lemma2} b) and the similar arguments as given in Lemma \ref{AB}, we have $A_j \leq A_j'$ for every $1 \leq j \leq |A|$. Moreover, at least one inequality is strict. By Lemma \ref{useful inequality}, we get
	\[\sum_j \Delta p(A_j) - \sum_j \Delta p(A_j') > \mu_1  \]
or equivalently,
	\[p_E(\F) - p_E(\F')  > \mu_1. \]
The proof is finished.
\end{proof}

We continue the proof of Proposition \ref{compatible}. Lemma \ref{compatible lemma1} implies that if $\F'\neq\F$, then 	
\begin{align*}		
\deff \F' & =\deg \F'-p_E(\F')-\frac{\rk \F'}{r} d > (\deg \F - (k-1)\|\underline \lambda\|) - (p_E(\F) - \mu_1)-\frac{\rk \F}{r} d\\
&= \deff \F+\mu_1-(k-1)\|\underline \lambda\|\geq \deff \F,
\end{align*}
which is a contradiction. The proof of Proposition \ref{compatible} is finished.

\end{proof}

\begin{proposition} \label{lattice is good}
The subbundle $\F$ from Proposition \ref{maximal defect} is good in the sense of Definition \ref{def: compatible good} c).
\end{proposition}

\begin{proof}
By Proposition \ref{compatible}, $\F$ is compatible, i.e., $W$ is compatible with the decomposition $\overline V=\oplus^k_{i=1} \overline V_{i-1} \cap V^\sigma_i$. We will prove that for every $i$, the isomorphism $v_i:\overline V_{i-1}/\overline V_i \iso V_i/V_{i-1}$ as in \eqref{eq:vi} induces an isomorphism
	\[ (W^\sigma \cap \overline V_{i-1})/(W^\sigma \cap \overline V_i) \iso (W \cap V_i)/(W \cap V_{i-1}). \]

For every $i$, we define $W_i'$ to be the subspace of $V$ as follows. First, let $\overline W_i' \subset V_i/V_{i-1}$ be the image of $W^\sigma \cap \overline V_{i-1}/W^\sigma \cap \overline V_i \subset \overline V_{i-1}/\overline V_i$ under the isomorphism $v_i$. Then let $W_i' \subset V$ be such that $(W_i')^\sigma \subset V^\sigma_i \cap \overline V_{i-1}$ corresponds to $(\overline W_i')^\sigma \subset V^\sigma_i/V^\sigma_{i-1}$ under the isomorphism $V^\sigma_i \cap \overline V_{i-1} \cong V^\sigma_i/V^\sigma_{i-1}$ induced by the decomposition (\ref{decomposition}).

Let $W'=\sum^k_{i=1} W_i'$ (which is actually a direct sum by construction) and $\F'$ be the subbundle of $\E_0$ such that the generic fiber of $\F'$ is $W'$. We have to show that $\F'=\F$.

By construction, we have

i) $\rk(\F'^{\sigma}\cap \overline{\E}_{0,i-1}/\F'^{\sigma}\cap\overline{\E}_{0,i})=\rk(\F^{\sigma}\cap\overline{\E}_{0,i-1}/\F^{\sigma}\cap\overline{\E}_{0,i})$
for all $i$.

It implies that

ii) $\rk \F'=\rk \F$ and $p_E(\F')=p_E(\F)$.

Since for every $i$, we have an injective morphism $\overline \E_{0,i-1} \cap \E^\sigma_{0,i} \hookrightarrow \E^\sigma_{0,i}/\E^\sigma_{0,i-1}$ of the same ranks and the length is bounded by $\|\underline \lambda\|$. Thus
	\[\deg \E_{0,W_i'} \geq \deg (\F^\sigma \cap \overline \E_{0,i-1}/\F^\sigma \cap \overline \E_{0,i})-\|\underline \lambda\|, \]
so we get
	\[\deg \F' \geq \sum^k_{i=1} \deg \E_{0,W_i'} \geq \sum^k_{i=1} (\deg (\F^\sigma \cap \overline \E_{0,i-1}/\F^\sigma \cap \overline \E_{0,i})-\|\underline \lambda\|)=\deg \F-k\|\underline \lambda\|. \]
By ii), we obtain
	\[\deff \F' \geq \deff \F-k\|\underline \lambda\|\geq \deff \F-\mu_1. \]
Here we recall that $\mu_1$ is given as in \eqref{definition mu1}.	
	
It implies that
	\[\deff \F'+ \deff \F+\mu_1\geq 2\deff \F \geq \deff(\F\cap \F')+\deff (\F \vee \F'), \]
which by equality i) and Proposition \ref{sum intersection} v) implies that $\F'=\F$, that is,
$W$ is good as required.
\end{proof}

By Propositions \ref{maximal defect} and \ref{lattice is good}, we get the following theorem:

\begin{theorem} \label{thm: defect}
Suppose that we are in the situation of Section \ref{sec: assumption}. Then there exists a unique subbundle $\F_{\on{max}}$ of $\E_0$ such that $\deff \F_{\on{max}}$ is maximal. Moreover, $\F_{\on{max}}$ is good.
\end{theorem}


\section{Iterated lattices} \label{sec: iterated lattices}

In this section we briefly review the notion of iterated lattices introduced by Drinfeld \cite{Dri89} and developed further by Lafforgue \cite{Laf98}.

\begin{notation}
Let $A$ be a discrete valuation ring (DVR) whose quotient field is denoted by $K$ and whose residue field is $\kappa$ which is supposed to be algebraically closed. Let $\pi$ be a uniformizer and $v$ the valuation of $A$.

We consider the regular surface $X \otimes A$. Denote by $A_X$ the local ring in $X \otimes A$ of the generic point of the special fiber $X \otimes \kappa$. It is a DVR. The quotient field $K_{A_X}$ of $A_X$ is the function field of the generic fiber $X \otimes K$ and the residue field $\kappa_{A_X}$ of $A_X$ is the function field of the special fiber $X \otimes \kappa$. The element $\pi$ is still a uniformizer of $A_X$. Denote by $\widehat A_X$ (resp. $\widehat K_{A_X}$) the completion of $A_X$ (resp. $K_{A_X}$). The residue field of $\widehat A_X$ is $\kappa_{A_X}$.
\end{notation}

\subsection{Extension of vector bundles}

Since $X \otimes A$ is a regular surface, the following result is well-known (see for example \cite[Section 3, Proposition 6]{Lan75}):
\begin{proposition} \label{extension}
The functor which to every vector bundle on $X \otimes A$ associates its restriction $\E$ on the generic fiber $X \otimes K$ and its fiber $M$ on $\Spec A_X$, is an equivalence of categories between the category of vector bundles of rank $r$ on $X \otimes A$ and that of pairs
$(\E,M)$ where

i) $\E$ is a vector bundle of rank $r$ on the generic curve $X \otimes K$,

\smallskip

ii) $M$ is an $A_X$-lattice in the generic fiber $V$ of $\E$, which is a vector space of dimension $r$ over $K_{A_X}$.
\end{proposition}

The above functor admits a quasi-inverse functor denoted by $(\E, M) \mapsto \E(M)$. We denote by $\E^M$ the induced vector bundle on the special fiber $X \otimes \kappa$ whose generic fiber is $V^M=M/\pi M$.

\subsection{Iterated lattice}

Let $E=(x,\E,\varphi,\psi)$ be a shtuka in $\Sht^{d,\leq p}_r$ over $\Spec K$ and we want to extend it and get a degenerated shtuka in $\DegSht^{d,\leq p}_r$ over $\Spec A$.

Let $V$ be the generic fiber of $\E_0$. It is a vector space of dimension $r$ over the field $K_{A_X}$. Then the morphism $\varphi$ appearing
in $E$ induces an isomorphism $\varphi:V^{\sigma} \iso V$ viewed as a semilinear map $\varphi:V \lra V$. We define $\widehat V:=V \otimes_{K_{A_X}} \widehat K_{A_X}$ and denote by $\widehat \varphi$ the induced semilinear map $\widehat \varphi:\widehat V \lra \widehat V$. Then the map $M \mapsto M \otimes_{A_X} \widehat A_X$ is a bijection between $A_X$-lattices in $V$ and $\widehat A_X$-lattices in $\widehat V$.

\begin{definition} \label{def: iterated lattice}
Let $M$ be an $A_X$-lattice in $V$ which is stable by $\varphi$.

a) We say that $M$ is a {\it non-degenerated lattice} (with respect to $\varphi$) if $A_X \varphi(M)=M$. Otherwise, we say that $M$ is {\it degenerated}.

\smallskip

b) We say that $M$ is an {\it admissible lattice} if the reduction map
	\[ \overline{\varphi}:M/\pi M \lra M/\pi M \]
is not nilpotent.

\smallskip

c) We say that $M$ is an {\it iterated lattice} if there exist non-negative integers $d_1,d_2,\dots,d_{r-1}$ such that, if for every $1 \leq s \leq r$, we set
	\[u_s=\big( \prod_{1 \leq i <s} \pi^{d_i(s-i)} \big)^{-(q-1)} \bigwedge^s \varphi, \]
then each $u_s$ induces a well-defined map
	\[u_s:\bigwedge^s M \lra \bigwedge^s M \]
and the reduction $\overline u_s:\bigwedge^s V^M \lra \bigwedge^s V^M$
satisfies $\overline u_s \neq 0$ and  $\overline u_s$ is not nilpotent.

\smallskip

d) Suppose further that $M$ is an iterated lattice. Let $(d_1,d_2,\dots,d_{r-1})$ be the associated sequence of non-negative integers. We define the type $\mathfrak r$ of $M$ to be the sequence of indices $(r_1,\dots,r_{k-1})$ such that $0<r_1<\dots<r_{k-1}<r$ and that, for every $1 \leq j <r$, $j \in \mathfrak r$ if and only if $d_j > 0$. We put $r_0=0$ and $r_k=r$.
\end{definition}

\begin{remark}
a) Similarly, we can define the notion of non-degenerated lattices and iterated lattices in $\widehat V$.

\smallskip

b) The bijective map $M \mapsto M \otimes_{A_X} \widehat A_X$ gives a bijection between non-degenerated $A_X$-lattices in $V$ (resp. iterated lattices in $V$) and non-degenerated $\widehat A_X$-lattices in $\widehat V$ (resp. iterated lattices in $\widehat V$).
\end{remark}

\subsection{Construction}

Let $M$ be an iterated lattice, $(d_1,d_2,\dots,d_{r-1})$ the associated sequence of non-negative integers and $\mathfrak r=(r_1,\dots,r_{k-1})$ the type of $M$. Then $\widehat M$ is an iterated lattice with respect to $\widehat \varphi$ with the same data $(d_1,d_2,\dots,d_{r-1})$ and the same type $\mathfrak r$.

We define
\begin{align*}
\widehat M_1 & := \bigcap_{n \geq 1} \widehat A_X \widehat \varphi^n(\widehat M), \\
\widehat V_1  & := \widehat M_1 \otimes_{\widehat A_X} \widehat K_{A_X}.
\end{align*}
Then $\widehat V_1\subset \widehat V$ is $\widehat \varphi$-stable and $\widehat \varphi$ induces a semilinear endomorphism of $\widehat V/\widehat V_1$. Moreover,
$\widehat M/\widehat M_1\subset \widehat V/\widehat V_1$ is a lattice and
$\pi^{-d_{r_1}} \widehat M/\widehat M_1\subset \widehat V/\widehat V_1$ is an
iterated lattice of type
$(r_2-r_1,...,r_{k-1}-r_1)$ with the corresponding sequence $(d_{r_1+1},\ldots,d_{r-1})$. Therefore, we can continue the process and define
\begin{align*}
\widehat M_{2} & = \bigcap_{n \geq 1} \widehat A_X \widehat \varphi^n(\pi^{-d_{r_1}} \widehat M/\widehat M_1), \\
\widehat V_{2}/\widehat V_1 & := \widehat M_{2} \otimes_{\widehat A_X} \widehat K_{A_X},\\
& \dots
\end{align*}

\begin{remark}
Our notation is slightly different from that appeared in \cite[page 1017]{Laf98}. By \cite[page 1017]{Laf98} the strictly increasing filtration $0 \subsetneq \widehat V_1 \subsetneq \dots \subsetneq \widehat V_k=\widehat V$ denoted by $\widehat V_*(M)$ is stable by $\widehat \varphi$. Moreover, each quotient $\widehat V_{i}/\widehat V_{{i-1}}$ contains a non-degenerated lattice $\widehat M_{i}$.
\end{remark}

\begin{definition} \label{def: filtration}
The filtration $\widehat V_*(M)$ is called {\it the filtration of $\widehat V$ associated} to $M$.
\end{definition}

Drinfeld and Lafforgue (see \cite[Section 2, Proposition 4]{Laf98}) proved that iterated lattices always exist after some finite extension of $K$.

\begin{proposition}[Drinfeld, Lafforgue] \label{existence lattice}

a) There is a unique maximal $\varphi$-stable lattice in $V$. In particular, if $M$ is non-degenerated, then $M$ is maximal.

\smallskip

b) After replacing $K$ by a finite extension, the maximal $\varphi$-stable lattice $M$ in $V$ is admissible.

\smallskip

c) After replacing $K$ by a finite extension, there exists an iterated lattice $M$ in $V$.
\end{proposition}

\begin{proof}
For Part a), see \cite[Section 2, Proposition 2]{Laf98}. For Part b), see \cite[Section 2, Lemme 3]{Laf98}. For Part c), see \cite[Section 2, Proposition 4]{Laf98}.
\end{proof}

\begin{lemma}
To extend a shtuka $E$ over $K$ to a degenerated shtuka (resp. a shtuka) over $A$ is equivalent to choosing an iterated lattice $M$ (resp. a non-degenerated lattice) of $V$. In particular, the stack $\Sht_{r,\underline \lambda}$ is separated.
\end{lemma}

\begin{proof}
The first assertion follows from Proposition \ref{extension} and
the second one follows from Proposition \ref{existence lattice}, Part a) and the valuative criterion for separateness.
\end{proof}

\begin{definition}
Let $M$ be an iterated lattice of $V$. We will denote the corresponding degenerated shtuka over $A$ by $E(M)$ and its restriction to the special fiber $X \times \kappa$ by $E^M$.
\end{definition}

\begin{notation} \label{not: setup iterated lattices}

Until the end of this section, let $M$ be an iterated lattice and $\mathfrak r=(r_1,\dots,r_{k-1})$ be the type of $M$.

a) We consider the degenerated shtuka $E(M)$ over $A$ and the degenerated shtuka $E^M$ over the residue field $\kappa$. Then $\mathfrak r$ is the type of $E^M$, and we get

i) a strictly decreasing filtration $\overline V^M=\overline V^M_0 \supsetneq \overline V^M_1 \supsetneq \dots \supsetneq \overline V^M_{k-1} \supsetneq \overline V^M_k=0$ by subspaces of $\overline V^M=(V^M)^\sigma$ of codimension $r_1$,...,$r_{k-1}$,

\smallskip

ii) a strictly increasing filtration $0 \subsetneq V^M_1 \subsetneq \dots \subsetneq V^M_{k-1} \subsetneq V^M_k=V^M$ by subspaces of $V^M$ of dimension $r_1$,...,$r_{k-1}$,

\smallskip

iii) these filtrations are equipped with isomorphisms between successive quotients \[v_i:\overline V^M_{i-1}/\overline V^M_i \iso V^M_i/V^M_{i-1}. \]

\smallskip

b) Let $\widehat V_*(M)$ be the filtration of $\widehat V$ associated to $M$ (see Definition \ref{def: filtration}). Then \[V^M_{i}=\widehat M \cap \widehat V_{i}/\pi (\widehat M \cap \widehat V_{i}). \]
\end{notation}

\begin{definition}
a) Let $M$ be an iterated lattice of $V$ and $W$ be a subspace of $V^M$. We will say that $W$ is {\it very good} if there exists $i$ such that $V^M_{{i-1}} \subsetneq W \subset V^M_{i}$ and the isomorphism $v_i:\overline V^M_{i-1}/\overline V^M_i \iso V^M_i/V^M_{i-1}$ induces an isomorphism $W^\sigma \cap \overline V^M_{{i-1}} \iso W/V^M_{{i-1}}$.

\smallskip

b) Let $M$ be an iterated lattice of $V$ and $\widehat W$ be a subspace of $\widehat V$. We will say that $\widehat W$ is {\it very good} (with respect to $M$) if there exists $i$ such that $\widehat V_{{i-1}}(M) \subsetneq \widehat W \subset \widehat V_{i}(M)$ and $\widehat W$ is $\widehat \varphi$-stable.
\end{definition}

\begin{remark}
Our definition of a very good subspace is equivalent to that of a good subspace in \cite[Section 2, Lemme 5]{Laf98}.
\end{remark}

\begin{lemma} \label{very good bijection}
The map
	\[\widehat W \mapsto \widehat M \cap \widehat W/\pi(\widehat M \cap \widehat W) \]
is a bijection between the set of very good subspaces of $\widehat V$ and the set of very good subspaces of $V^M$.
\end{lemma}

\begin{proof}
See \cite[Section 2, Lemme 5]{Laf98}.
\end{proof}

\subsection{Modified lattices}

\begin{definition} \label{def: modified lattice}
We are in the situation of Notation \ref{not: setup iterated lattices}. Let $W$ be a subspace of $V^M$. We define the new lattice $M'$ of $V$ by
	\[M':=\ker (M \twoheadrightarrow V^M \twoheadrightarrow V^M/W) \] and we write $M'=\Mod_W(M)$.
\end{definition}

\begin{lemma} \label{modified lattice}
Let $W$ be a very good subspace of $V^M$ of dimension $w$ and let $\widehat W$ be the corresponding very good subspace of $\widehat V$. We set $M':=\Mod_W(M)$.

\noindent a) Then the lattice $M'$ is an iterated lattice of $V$. Further,

i) The sequence of integers $(d_1',\dots,d_{r-1}')$ associated to $M'$ is determined as follows: $d_w'=d_w+1$ and $d_i'=d_i$ if $i \neq w$.

\smallskip

ii) The type $\mathfrak r'$ of $M'$ is the union of the type $\mathfrak r$ of $M$ and the set $\{w\}$.

\smallskip

iii) The filtration $\widehat V_{*}(M')$ of $\widehat V$ associated to $M'$ is the union of the filtration $\widehat V_*(M)$ of $\widehat V$ associated to $M$ and $\widehat W$.

\smallskip

\noindent  b) Let $j$ be the index such that $\widehat W=\widehat V_j(M')$. Let $W' \subset V^{M'}$ be a subspace such that $(W')^\sigma=\overline V_j^{M'}$. Then $M=\pi^{-1} \Mod_{W'}(M')$.
\end{lemma}

\begin{proof}
See \cite[Section 2, Proposition 6]{Laf98} for Part a). Part b) follows immediately from the fact that $(V^{M'})^{\sigma}=\overline{V}^{M'}_j \oplus (V^{M'}_j)^{\sigma}$.
\end{proof}

\begin{notation} \label{not: Mod}
a) For every very good subspace $\widehat W$ of $\widehat V$ with the corresponding very good subspace $W$ of $V^M$, we denote the iterated lattice $\Mod_W(M)$ by $\Mod_{\widehat W}(M)$.

\smallskip

b) Let $M'$ be an iterated lattice of $V$. Then it follows from Lemma \ref{modified lattice} b) that for every subspace $\widehat W$ in $\widehat V_*(M')$, there exists at most one iterated lattice $M$ such that $\Mod_{\widehat W}(M)=M'$. In this case, we denote $M$ by $\Mod^{-1}_{\widehat W}(M')$.

\smallskip

c) For every finite extension $K'$ of $K$, we denote $V \otimes_K K'$ (resp. $\widehat V \otimes_K K'$) by $V_{K'}$ (resp. $\widehat V_{K'}$).
\end{notation}

\begin{proposition} \label{inverse transformation}
We keep the previous notation. Let $\widehat W_*$ be a filtration of $\widehat V$ by $\widehat \varphi$-stable subspaces, $\widehat W$ a subspace in the filtration $\widehat W_*$ and $\mu$ a positive constant. Then there exists a finite extension $K'$ of $K$ such
that for every finite extension $K''$ of $K'$, the following condition
holds:

For every iterated lattice $M$ of $V_{K''}$ such that

i) the filtration $\widehat V_*(M)$ associated to $M$ is contained in $(\widehat W_*)_{K''}$,

\smallskip

ii) the filtration $\widehat V_*(M)$ contains $\widehat W_{K''}$, say $\widehat V_{w}=\widehat W_{K''}$,

\smallskip

iii) we have the inequality
	\[\mu^-(\overline \E^M_{0,w}) + \mu > \max_{i \leq w} \mu^+(\E^M_{0,i}/\E^M_{0,i-1}), \]
there exists an iterated lattice $\Mod^{-1}_{\widehat W} (M)$.
\end{proposition}

\begin{proof}
The arguments of \cite[Section 2, Proposition 15]{Laf98} apply with only minor changes: the constants appearing in \textit{loc.cit.} (page 1029, line -4 and page 1030, lines 9-11) should be replaced by constants depending only on $\underline \lambda$.
\end{proof}

As an immediate consequence of Proposition \ref{inverse transformation}, we obtain

\begin{corollary} \label{inverse transformation2}
Let $\widehat{W}_*$ and $\mu$ be as in Proposition \ref{inverse transformation}. Then there exists a finite extension $K'$ of $K$ such that the following
condition holds:

For every iterated lattice $M$ of $V_{K'}$  such that

i) $\widehat V_*(M)$ is contained in $\widehat W_*$ and

\smallskip

ii) for every $i$ and $j$, we have an inequality
\begin{equation} \label{eq mod inverse}
\mu^+(\E^M_{0,i}/\E^M_{0,i-1})-\mu^-(\overline{\E}^M_{0,j})<\mu,
\end{equation}
there exists an iterated lattice $\Mod^{-1}_{\widehat{W}}(M)$ for every $\widehat{W}$ in $\widehat{V}_*(M)$.
\end{corollary}

\subsection{Degenerations of shtukas: statement}

We finish this section by formulating the valuative criterion for properness when we have a shtuka over the generic fiber. The proof of this theorem will be given in Sections \ref{sec: existence part} and \ref{sec: uniqueness part}.

\begin{theorem} \label{thm: properness shtukas}
Let $\kappa$ be an algebraically closed field containing $\Fq$. Let $A$ be a discrete valuation ring whose quotient field is $K$ and whose residue field is $\kappa$. Let $d$ be an integer and $p$ be a HN polygon which is supposed to be $\mu_1$-convex and $d$-generic. Let $E=(x,\E,\varphi,\mathcal{L},l,u)$ be a shtuka which belongs to $\Sht^{d,\leq p}_{r,\underline \lambda}(K)$.

a) Then there exist a finite extension $K'$ of $K$ and an iterated lattice $M$ in $V_{K'}$ such that the degenerated shtuka $E^M$ belongs to $\DegSht^{d,\leq p}_{r,\underline \lambda}(\kappa)$.

\smallskip

b) Suppose that there exist two iterated lattices $M$ and $M'$ such that the degenerated shtukas $E^M$ and $E^{M'}$ lie in $\DegSht^{d,\leq p}_{r,\underline \lambda}(\kappa)$. Then $M=M'$.
\end{theorem}


\section{Degenerations of shtukas: proof of the existence part} \label{sec: existence part}

In this section we are going to prove Theorem \ref{thm: properness shtukas} a).

\begin{notation}

We keep the notation of Section \ref{sec: iterated lattices}. By Proposition \ref{existence lattice}, after replacing $K$ by a finite extension $K'$ of $K$, there exists an iterated lattice in $V_{K'}$. For every iterated lattice $M$ in $V_{K'}$, we look at the degenerated shtuka $E^M$ over $\kappa$ and define
	\[\deff M:=\max_\F \{ \deff \F \} \]
where $\F$ runs through the set of subbundles of $\E^M_0$ and $\deff \F$ is the $p$-defect of $\F$ (see Definition \ref{def: defect}). Observe that $\deff M \geq 0$.

We also define
	\[\deff E:=\inf_M \{ \deff M \} \]
where $M$ runs through the set of iterated lattices of $V_{K'}$ and $K'$ runs through the set of finite extensions of $K$.
\end{notation}

\begin{lemma} \label{min value}
The collection of rational numbers $\{\deff M\}$ in the definition of $\deff E$ admits a minimal value.
\end{lemma}

\begin{proof}
Let $K'$ be a finite extension of $K$ and $M$ be an iterated lattice of $V_{K'}$. For every subbundle $\F$ of $\E^M_0$, the $p$-defect of $\F$ is defined as the difference of two terms
	\[\deff \F=\left(\deg \F - \frac{\rk \F}{r} d \right)-p_{E^M}(\F). \]
Since $p_{E^M}(\F)$ takes values in a finite set of rational numbers, there exists a positive integer $N$ such that the terms $\deg \F - \frac{\rk \F}{r} d$ and $p_{E^M}(\F)$ take values in $\frac{1}{N} \mathbb{Z}$. It implies that $\deff \F$ belongs to $\frac{1}{N} \mathbb{Z}$. Thus the non-empty set of rational numbers $\{\deff M\}$ where $M$ runs through the set of all iterated lattices in all $V_{K'}$ is a subset of $\frac{1}{N} \mathbb{Z}$ and is bounded below by $0$. Thus it admits a minimal value. The proof is complete.
\end{proof}

\begin{notation}
By Lemma \ref{min value}, we can replace $K$ by a finite extension
so that there exists an iterated lattice $M$ of $V$ such that $\deff M$ equals $T:=\deff E$.

If $T=0$, we are done by Lemma \ref{defect stability}. From now on we
assume that $T>0$.
\end{notation}

\begin{notation} \label{notation existence}
a) Let $M$ be an iterated lattice in $V$. Let $(d_1,\dots,d_{r-1})$ be the sequence of non-negative integers associated to $M$ (see Definition \ref{def: iterated lattice}) and $\mathfrak r=(r_1,\dots,r_{k-1})$ be the type of $M$. To simplify the notation, we will write $p_M$ instead of $p_{E^M}$.

\smallskip

b) By Proposition \ref{maximal defect}, there exists a unique subbundle $\F$ of $\E^M_0$ of maximal $p$-defect, i.e., $\deff \F=\deff M$. Let $W$ be the generic fiber of $\F$. It is a subspace of $V^M$. By Proposition \ref{compatible}, $\F$ is compatible, i.e.,
	\[W^\sigma=\oplus^k_{i=1} \left(W^\sigma \cap \overline V^M_{i-1} \cap (V^M_i)^\sigma \right). \]

\smallskip

c) For every $1 \leq i \leq k$, we define $W_i:=(W \cap V^M_i) + V^M_{i-1}$. Then $V_{i-1}^M \subset W_i \subset V_i^M$ and $W_i$ is a very good  subspace of $V^M$ by Proposition \ref{lattice is good}. Denote by $\widehat W_i$ the very good subspace of $\widehat V$ that corresponds to $W_i$ in the sense of Lemma \ref{very good bijection} and by $\widehat V^{ext}_*(M)$ the filtration which is the union of the filtration $\widehat V_*(M)$ associated to $M$ with the set of all the very good subspaces $\widehat W_i$.

\smallskip

d) We set
\begin{align*}
\| p\| & :=\sum^{r}_{i=0} p(i), \\
\mu_0 & :=10 \|p\|+6T+4\|\underline{\lambda}\|+1.
\end{align*}
\end{notation}

\subsection{Setup} \label{sec: setup}

Choose an iterated lattice $M^{\star}$ of $V$ such that $\deff M^{\star}=T$, and set
 $\widehat{U}_*:=\widehat{V}_*^{ext}(M^{\star})$. Replacing $K$ by a finite extension, we may suppose that
Corollary \ref{inverse transformation2} holds for $K$, filtration $\widehat{U}_*$ and $\mu_0$, that
is, for every iterated lattice $M$ of $V_K$  such that

i) $\widehat{V}_*(M)$ is contained in $\widehat{U}_*$ and

\smallskip

ii) for every $i$ and $j$, we have an inequality
	\[\mu^+(\E^M_{0,i}/\E^M_{0,i-1})-\mu^-(\overline{\E}^M_{0,j})<\mu_0, \]
there exists an iterated lattice $\Mod^{-1}_{\widehat{W}}(M)$ for every $\widehat{W}$ in $\widehat{V}_*(M)$.

\subsection{Existence of modified lattices}

\begin{proposition} \label{modified lattice2}
Assume that we are in the situation of Section \ref{sec: setup}, and let $M$ be an iterated lattice in
$V$ such that $\deff M= T$ and $\widehat{V}_*^{ext}(M)\subset\widehat{U}_*$. Then the lattice $M':=\Mod_W(M)$ is an iterated lattice and satisfies
	\[M'=\Mod_{\widehat W_k} \circ \Mod^{-1}_{\widehat V_{k-1}} \circ \dots \circ \Mod^{-1}_{\widehat V_1} \circ \Mod_{\widehat W_1}(M). \]
\end{proposition}

\begin{remark} \label{modified lattice3}
a) The last equality of Proposition \ref{modified lattice2} asserts in particular that for every $i=1,\dots,k-1$, the iterated lattice $\Mod^{-1}_{\widehat V_i} \circ \Mod_{\widehat W_i} \circ \dots \circ \Mod^{-1}_{\widehat V_1} \circ \Mod_{\widehat W_1}(M)$ exists (see Notation \ref{not: Mod} b)).

\smallskip

b) For every $i$, let $V_i' \subset V^M$ be the subspace of $V^M$ such that $(V_i')^\sigma=\overline V^M_i$ and $W_i' \subset V^M$ be the subspace of $V^M$ defined by $W_i'=W \cap V^M_i$. Since $(V^M_i)^\sigma \cap \overline V^M_i=0$, it follows that $V_i' \cap W_i'=0$. Assume that the inverse transformations of Part a) are known to exist. By Definition \ref{def: modified lattice} and Lemma \ref{modified lattice} b), one can check directly the following formulas: for every $i$, we have
	\[\Mod_{\widehat W_i} \circ \dots \circ \Mod^{-1}_{\widehat V_1} \circ \Mod_{\widehat W_1}(M)=\Mod_{W_i'}(M) \]
and
	\[\Mod^{-1}_{\widehat V_i} \circ \dots \circ \Mod^{-1}_{\widehat V_1} \circ \Mod_{\widehat W_1}(M) = \Mod_{V_i' \oplus W_i'}(M). \]
\end{remark}

\begin{proof}[Proof of Proposition \ref{modified lattice2}]
Recall that $\| p\|=\sum^{r}_{i=0} p(i)$. Then for every subbundle $\F$ of $\E_0^M$, we have
	\[|p_M(\F)| \leq \|p\|. \]
By Remark \ref{modified lattice3} b), it remains to prove by induction that the iterated lattice
$\Mod_{\widehat{V}_i}^{-1}(M_{i-1})$ exists where
	\[M_{i-1}:=\Mod_{\widehat W_i} \circ \dots \circ \Mod^{-1}_{\widehat V_1} \circ \Mod_{\widehat W_1}(M). \]
By the assumptions of Section \ref{sec: setup}, it suffices to verify the inequality \eqref{eq mod inverse} in Corollary \ref{inverse transformation2}. This follows from Corollary \ref{inequality mu} below.

For every subspace $U$ of $V^M$ (resp. $V^{M'}$), we denote by $\E^M_{0,U}$ (resp. $\E^{M'}_{0,U}$) the subbundle of $\E^M_0$ (resp. $\E^{M'}_0$) whose generic fiber is $U$.

\begin{lemma} \label{estimation HN2}
Let $M$ be a lattice of $V$, $W$ a subspace of $V^M$ and $M':=\Mod_W(M)$. For every subbundle  $\F'$ of $\E^{M'}_0$, there exist subbundles $\E^M_1$ and $\E^M_2$ of $\E^M_0$ with $\E^M_1 \subset \E^M_{0,W} \subset \E^M_2$ such that

i) $\rk \F'=\rk \E^M_1 - \rk \E^M_{0,W} + \rk \E^M_2$,

\smallskip

ii) $\deg \F' \leq \deg \E^M_1 - \deg \E^M_{0,W} + \deg \E^M_2$.
\end{lemma}

\begin{proof}[Proof of Lemma \ref{estimation HN2}]
Denote by $W'$ the subspace of $V^{M'}$ given by $W'=\ker(V^{M'} \lra W)$. Then we have two short exact sequences (see \cite[Section 4]{Lan75}):
\begin{align*}
0 \lra \E^{M'}_{0,W'} \lra \E^{M'}_0 \lra \E^M_{0,W} \lra 0 \\
0 \lra \E^M_{0,W} \lra \E^M_0 \lra \E^{M'}_{0,W'} \lra 0.
\end{align*}
Let $W_0$ be the generic fiber of $\F'$. Then $W_0$ is a subspace of $V^{M'}$. Let $W_1 \subset W$ be the image of $W_0+W' \subset V^{M'}$ under the projection $V^{M'} \lra W$ and $W_2 \subset V^M$ the preimage of $W_0 \cap W'$ by $V^M \lra W'$. Obviously, $W_1 \subset W \subset W_2$. We set
	\[\E^M_1:=\E^M_{0,W_1}, \quad \E^M_2:=\E^M_{0,W_2}. \]

The previous exact sequences imply that
\begin{align*}
& \E^{M'}_{0,W_0+W'}/\E^{M'}_{0,W'}  \iso \E^M_{0,W_1}  \\
& \E^{M'}_{0,W_0 \cap W'}  \iso \E^M_{0,W_2}/\E^M_{0,W}.
\end{align*}
By Proposition \ref{sum intersection} ii), we deduce that
\begin{align*}
\deg \F'=\deg \E^{M'}_{0,W_0} & \leq \deg \E^{M'}_{0,W_0 \cap W'}+ \deg (\E^{M'}_{0,W_0+W'}/\E^{M'}_{0,W'}) \\
&= \deg (\E^M_{0,W_2}/\E^M_{0,W}) + \deg \E^M_{0,W_1} \notag \\
&= \deg \E^M_{0,W_1} + \deg \E^M_{0,W_2} - \deg \E^M_{0,W}
\end{align*}
Thus Part ii) is done. Similarly, Part i) follows from Proposition \ref{sum intersection}, Part i).
\end{proof}

\begin{corollary} \label{bound HN}
For every subbundle $\F'$ of $\E^{M_{i-1}}_0$, we have an inequality
	\[\ndeg_{\E^{M_{i-1}}_0} \F'=\deg \F' - \frac{\rk \F'}{r} d \leq 5 \|p\| + 3T + \|\underline \lambda\|. \]
In particular, the Harder-Narasimhan polygon of $\E^{M_{i-1}}_0$ is bounded with respect to $p$, $T$ and $\underline \lambda$.
\end{corollary}

\begin{proof}[Proof of Corollary \ref{bound HN}]

Recall that we have defined $W_i'=W \cap V_i$ and we set $M_{i-1}=\Mod_{W_i'}(M)$ (see Remark \ref{modified lattice3}). Let $\F'$ be a subbundle of $\E^{M_{i-1}}_0$. By Lemma \ref{estimation HN2} applied to the subspace $W_i'$ of $V^M$ and $\F'$, there exist subbundles $\E^M_1$ and $\E^M_2$ of $\E^M_0$ with $\E^M_1 \subset \E^M_{0,W_i'} \subset \E^M_2$ such that

i) $\rk \F'=\rk \E^M_1 - \rk \E^M_{0,W_i'} + \rk \E^M_2$,

\smallskip

ii) $\deg \F' \leq \deg \E^M_1 - \deg \E^M_{0,W_i'} + \deg \E^M_2$.

From i), ii) and Proposition \ref{sum intersection}, we get
\begin{align*}
\ndeg_{\E^{M_{i-1}}_0} \F' \leq & \ndeg_{\E^M_0} \E^M_1 + \ndeg_{\E^M_0} \E^M_{0,W+V_i} + \ndeg_{\E^M_0} \E^M_2 \\
& -\ndeg_{\E^M_0} \E^M_{0,W}-\ndeg_{\E^M_0} \E^M_{0,V_i}.
\end{align*}
Remark that $\E^M_{0,V_i}=\E^M_{0,i}$ appears in the strictly increasing filtration $\E^M_{0,*}$ of  $\E^M_{0}$.

Since $T= \deff \E^M_{0,W}$ is the maximal $p$-defect of $\E^M_0$, we obtain
\begin{align}
\ndeg_{\E^M_0} \E^M_1 & \leq p_M(\E^M_1) + T \leq \|p\| + T, \notag \\
\ndeg_{\E^M_0} \E^M_2 & \leq p_M(\E^M_2) + T \leq \|p\| + T, \notag \\
\ndeg_{\E^M_0} \E^M_{0,W+V_i} & \leq p_M(\E^M_{0,W+V_i}) + T \leq \|p\| + T, \notag \\
\ndeg_{\E^M_0} \E^M_{0,W} & = p_M(\E^M_{0,W}) + T \geq - \|p\| + T, \notag \\
\ndeg_{\E^M_0} \E^M_{0,V_i} & \geq \ndeg_{\overline \E^M_0} \overline \E^M_0/\overline \E^M_{0,i} - \|\underline \lambda\| \geq - \|p\| - T - \|\underline \lambda\|. \notag
\end{align}

Putting all the inequalities together, we get the final estimate
	\[\ndeg_{\E^{M_{i-1}}_0} \F' \leq 5 \|p\| + 3T + \|\underline \lambda\|. \]
The proof is finished.
\end{proof}

\begin{corollary} \label{inequality mu}
For every $j$, $j'$, we have the inequality
	\[\mu^+(\E^{M_{i-1}}_{0,j}/\E^{M_{i-1}}_{0,j-1})-\mu^-(\overline{\E}^{M_{i-1}}_{0,j'})\leq
10||p||+6T+4||\underline \lambda||. \]
\end{corollary}

\begin{proof}[Proof of Corollary \ref{inequality mu}]
By Corollary \ref{bound HN}, we have inequalities
\begin{align*}
\mu^+(\E^{M_{i-1}}_0) &\leq d/r+(5||p||+3T+||\underline \lambda||), \\
\mu^-(\E^{M_{i-1}}_0) &\geq d/r-(5||p||+3T+||\underline \lambda||).
\end{align*}

On the other hand, since $\overline{\E}^{M_{i-1}}_0/((\E^{M_{i-1}}_{0,j-1})^\sigma+\overline{\E}^{M_{i-1}}_{0,j-1})$ and $\overline{\E}^{M_{i-1}}_0/((\E^{M_{i-1}}_{0,j'})^\sigma+\overline{\E}^{M_{i-1}}_{0,j'})$ are torsion sheaves of length bounded by $\|\underline\lambda\|$, we get
\begin{equation*}
\mu^+(\E^{M_{i-1}}_{0,j}/\E^{M_{i-1}}_{0,j-1}) \leq \mu^+(\E^{M_{i-1}}_0/\E^{M_{i-1}}_{0,j-1})\leq
\mu^+(\overline{\E}^{M_{i-1}}_{0,j-1})+||\underline \lambda||\leq
\mu^+(\E^{M_{i-1}}_0)+||\underline \lambda||
\end{equation*}
and
\begin{equation*}
\mu^-(\overline{\E}^{M_{i-1}}_{0,j'})\geq \mu^-(\E^{M_{i-1}}_0/\E^{M_{i-1}}_{0,j'}) -||\underline \lambda|| \geq \mu^-(\E^{M_{i-1}}_0) -||\underline \lambda||.
\end{equation*}
The Corollary follows immediately from the above inequalities.
\end{proof}

The proof of Proposition \ref{modified lattice2} is now complete.
\end{proof}

The following corollary is a direct consequence of Lemma \ref{modified lattice} and Proposition \ref{modified lattice2}.

\begin{corollary} \label{modified lattice integers}
a) The sequence of non-negative integers $(d_1',\dots,d_{r-1}')$ associated to $M'$ is determined as follows: for every $1 \leq i \leq r-1$, we have
	\[d_i'=d_i + \delta_{\widehat W}(i) - \delta_{\widehat V}(i) \]
where
\begin{itemize}
\item $\delta_{\widehat W}(i)$ is the number of $j$'s such that $\dim \widehat W_j=i$,

\item $\delta_{\widehat V}(i)$ is the number of $j$'s such that  $\dim \widehat V_j=i$.
\end{itemize}

b) The filtration $\widehat V_*(M')$ associated to $M'$ contains the set of all the subspaces $\widehat W_i$ and is contained in $\widehat{V}^{ext}_*(M)$. Here we recall that $\widehat{V}^{ext}_*(M)$ is the union of the filtration $\widehat V_*(M)$ and the set of all the subspaces $\widehat W_i$ (see Notation \ref{notation existence}).
\end{corollary}

\begin{remark}
We observe that since $\widehat{V}_i \neq \widehat{V}_{i+1}$, the function $\delta_{\widehat V}$ takes values in the set $\{0,1\}$. Since $\widehat{V}_{i-1}\subset\widehat{W}_i\subset\widehat{V}_i$, the function $\delta_{\widehat W}$ takes values in the set $\{0,1,2\}$.
\end{remark}

\subsection{Defect and modified lattices}

\begin{proposition} \label{transform}
a) Denote by $M'$ the new iterated lattice $\Mod_W(M)$. Then we always have an inequality
	\[ \deff M' \leq \deff M. \]

\smallskip

b) Suppose that $\deff M' = \deff M$. Let $\F'$ be the unique subbundle of $\E^{M'}_0$ of maximal $p$-defect, then the morphism $\E^{M'}_0 \lra \E^M_0$ induces an isomorphism $\F' \iso \F$ and the filtration $\widehat V_*(M')$ contains the filtration $\widehat V_*(M)$. Further, we have (see Notation \ref{notation existence})
	\[\widehat{V}_*(M')=\widehat{V}^{ext}_*(M')= \widehat{V}^{ext}_*(M). \]
\end{proposition}

\begin{proof}[Proof of Proposition \ref{transform}]
a) We use the notation of Lemma \ref{estimation HN2} and its proof. In particular,
\begin{align} \label{transform isomorphism}
& \E^{M'}_{0,W_0+W'}/\E^{M'}_{0,W'}  \iso \E^M_{0,W_1} \\
& \E^{M'}_{0,W_0 \cap W'}  \iso \E^M_{0,W_2}/\E^M_{0,W} \notag.
\end{align}

Combining isomorphisms \eqref{transform isomorphism} and Proposition \ref{sum intersection} iii), we obtain
\begin{align}
p_{M'}(\F') &= p_{M'}(\E^{M'}_{0,W_0}) \label{estimation p} \\
& \geq p_{M'}(\E^{M'}_{0,W_0 \cap W'})  + (p_{M'}(\E^{M'}_{0,W_0+W'}) -p_{M'}(\E^{M'}_{0,W'})) \notag \\
&=  (p_M(\E^M_{0,W_2}) -p_M(\E^M_{0,W}))+ p_M(\E^M_{0,W_1}). \notag
\end{align}

Moreover, by Proposition \ref{sum intersection} ii),
\begin{align}
\deg \E^{M'}_{0,W_0} & \leq \deg \E^{M'}_{0,W_0 \cap W'}+ \deg (\E^{M'}_{0,W_0+W'}/\E^{M'}_{0,W'}) \label{estimation HN} \\
&= \deg (\E^M_{0,W_2}/\E^M_{0,W}) + \deg \E^M_{0,W_1} \notag \\
&= \deg \E^M_{0,W_1} + \deg \E^M_{0,W_2} - \deg \E^M_{0,W}. \notag
\end{align}

Inequalities \eqref{estimation p} and \eqref{estimation HN} imply that
	\[\deff \F'=\deff \E^{M'}_{0,W_0} \leq \deff \E^M_{0,W_1} + \deff \E^M_{0,W_2}- \deff \E^M_{0,W}. \]
Since $\F=\E_{0,W}^M$ is the unique subbundle of $\E^M_0$ of maximal $p$-defect, we deduce that
	\[\deff \F' \leq \deff \E^M_{0,W_1} + \deff \E^M_{0,W_2}- \deff \E^M_{0,W} \leq \deff \E^M_{0,W}=\deff \F. \]
Thus we obtain the desired inequality
	\[\deff \Mod_W(M) \leq \deff M. \]

\smallskip

b) Suppose that $\deff \Mod_W(M) = \deff M$. Let $\F'$ be the unique subbundle of $\E^{M'}_0$  of maximal $p$-defect. Then all inequalities in the proof of Part a) become equalities. In particular, it follows that

i) $\deg \E^{M'}_{0,W_0} = \deg (\E^{M'}_{0,W_0 + W'}/\E^{M'}_{0,W'}) + \deg \E^{M'}_{0,W_0 \cap W'}$.

\smallskip

ii) $p_{M'}(\E^{M'}_{0,W_0}) = p_{M'}(\E^{M'}_{0,W_0 \cap W'})  + p_{M'}(\E^{M'}_{0,W_0+W'}) -p_{M'}(\E^{M'}_{0,W'})$.

\smallskip

iii) $\deff \E^M_{0,W_1} = \deff \E^M_{0,W_2}= \deff \E^M_{0,W}$.

By Proposition \ref{maximal defect}, equality iii) implies that $W_1=W_2=W$. Thus, $W_0 \cap W'=0$ and $W_0 + W'=V^{M'}$. Hence the natural morphism $V^{M'} \to V^M$ induces an isomorphism $W_0 \iso W$. Thus the natural morphism $\E^{M'}_0 \to \E^M_0$ induces an embedding $\F' \hookrightarrow \F$. It follows from the equality i) and isomorphisms (\ref{transform isomorphism}) that
	\[\deg \E^{M'}_{0,W_0} =\deg (\E^{M'}_0/\E^{M'}_{0,W'}) = \deg \E^{M}_{0,W}, \]
thus $\deg \F'=\deg \F$. Therefore, the injection $\F' \hookrightarrow \F$ is an isomorphism.

Finally, equality ii) implies that $p_{M'}(\E_{0,W_0}^{M'})=- p_{M'}(\E_{0,W'}^{M'})$, therefore the conclusion of Lemma \ref{sum intersection2} for $\E_{0,W'}^{M'}$ implies that the filtration $\widehat V_*(M')$ contains the filtration $\widehat V_*(M)$. It follows that the subspaces $\widehat W'_*$ corresponding for $M'$ are contained in the set $\widehat V_*(M')$. Combining with Corollary \ref{modified lattice integers}, we get
	\[\widehat{V}_*(M')=\widehat{V}^{ext}_*(M')= \widehat{V}^{ext}_*(M). \]
The proof of Proposition \ref{transform} is finished.
\end{proof}

\subsection{Valuative criterion for properness: the existence part} \label{sec: proof existence}

Now we are ready to prove Theorem \ref{thm: properness shtukas} a). Let $M:=M^{\star}$ be the iterated lattice as in Section \ref{sec: setup}. Let $\F$ be the unique subbundle of maximal $p$-defect of $\E^M_0$ and $W$ be the generic fiber of $\F$. Recall that
	\[\widehat{U}_*=\widehat{V}^{ext}_*(M)=\widehat{V}_*(M) \cup \{\widehat W_i\} \]

By Proposition \ref{modified lattice2}, the lattice $M':=\Mod_W(M)$ is in fact an iterated lattice. By Proposition \ref{transform} a), we must have the equality
	\[\deff M' = \deff M. \]
Let $\F'$ be the unique subbundle of $\E^{M'}_0$ of maximal $p$-defect, then Proposition \ref{transform} b) states that the morphism $\E^{M'}_0 \lra \E^M_0$ induces an isomorphism $\F' \iso \F$ and that we have
	\[\widehat{V}_*(M')=\widehat{V}^{ext}_*(M')=\widehat{V}^{ext}_*(M)=\widehat{U}_*. \]
It follows that $M'$ also satisfies the assumptions of Proposition \ref{modified lattice2}. Thus the transformation $\Mod_W$ can be repeated (without enlarging $K$).

For every integer $n \geq 0$, we define $M^{(n)}:=\Mod^n_W(M)$. Denote by $\F^{(n)}$ the unique subbundle of $\E^{M^{(n)}}_0$ of maximal $p$-defect and by $W^{(n)} \subset V^{M^{(n)}}$ its generic fiber. In particular, we have
	\[\deff \F^{(n)}=T. \]
Let $\widehat W^{(n)}_*$ be the set of corresponding very good subspaces of $\widehat V$ for $M^{(n)}$.

\begin{lemma} \label{existence lemma1}
a) For every $n \geq 1$, the morphism $\E^{M^{(n)}}_0 \lra \E^{M^{(n-1)}}_0$ induces an isomorphism $\F^{(n)} \iso \F^{(n-1)}$.

\smallskip

b) For every $n \geq 1$, we have
\[\widehat{V}_*(M^{(n)})=\widehat{V}^{ext}_*(M^{(n)})=\widehat{U}_*. \]
In particular, the subspaces $\widehat W^{(n)}_*$ are already contained in the set $\widehat V_*(M^{(n)})$ and the filtrations $\widehat V_*(M^{(n)})$ and $\widehat W^{(n)}_*$ do not depend on $n$.
\end{lemma}

\begin{proof}
By the previous discussion, this lemma follows immediately from Proposition \ref{transform} b).
\end{proof}

\begin{lemma} \label{existence lemma2}
Let $n \geq 1$ be an integer. Then for every subspace $\widehat V_j$ in $\widehat{U}_*=\widehat V_*(M^{(n)})$, there exists at least one subspace $\widehat W_t$ in $\widehat W^{(n)}_*$ such that $\widehat W_t=\widehat V_j$.
\end{lemma}

\begin{proof}
We put $i=\dim \widehat V_j$. Denote by $(d^{(n)}_1,\dots,d^{(n)}_{r-1})$ the sequence of non-negative integers associated to the iterated lattice $M^{(n)}$. By Corollary \ref{modified lattice integers} a) and Lemma \ref{existence lemma1} b), for every $n \geq 2$ we have
	\[d^{(n)}_i=d^{(n-1)}_i+\delta(i)-1 \]
where $\delta(i):=\delta_{\widehat W^{(m)}}(i)$ does not depend on $m \geq 1$. It follows that
	\[d^{(n)}_i=d^{(1)}_i+(n-1)(\delta(i)-1). \]
Since $d^{(n)}_i$ is non-negative, it implies that $\delta(i) \geq 1$, or equivalently, there exists at least one subspace $\widehat W_t$ in $\widehat W^{(n)}_*$ such that $\widehat W_t=\widehat V_j$.
\end{proof}

It follows from Lemmas \ref{existence lemma1} b) and \ref{existence lemma2} that $W$ is a very good subspace of $V^M$. Further, we have $\widehat W=\widehat V_j$ for some $\widehat V_j$ in the filtration $\widehat{U}_*$. It follows that for all $n \geq 1$, we have
	\[T=\deff \F^{(n)}=\ndeg_{\E^{M^{(n)}}_0} \F^{(n)}-p_{M^{(n)}}(\F^{(n)})=\ndeg_{\E^{M^{(n)}}_0} \F^{(n)}-p(\rk \F^{(n)}). \]

By Lemma \ref{existence lemma1}, we know that for the successive transformations $M^{(n)}$, the morphism $\E^{M^{(n)}}_0 \lra \E^{M^{(n-1)}}_0$ induces an isomorphism $\F^{(n)} \iso \F^{(n-1)}$ for all $n \geq 1$. Repeating the argument of \cite[Section 2, Proposition 14]{Laf98} (see also \cite[Lemma 2]{Lan75}), we see that there exists a subbundle $\F_K$ of $\E_0$ over the generic fiber $X \times K$ such that $\rk \F_K=\rk \F^{(n)}$ and $\deg \F_K=\deg \F^{(n)}$. Thus we obtain
	\[\ndeg_{\E_0} \F_K-p(\rk \F_K)=\ndeg_{\E^{M^{(n)}}_0} \F^{(n)}-p(\rk \F^{(n)})=T>0, \]
which contradicts the fact that $E$ belongs to $\Sht^{d,\leq p}_{r,\underline \lambda}(K)$.

The proof of Theorem \ref{thm: properness shtukas} a) is complete.


\section{Degenerations of shtukas: proof of the uniqueness part} \label{sec: uniqueness part}

This section is devoted to proving Thm. \ref{thm: properness shtukas} b), i.e., the uniqueness part of the valuative criterion for properness. The proof is inspired by \cite[\S 2, proof of Thm. 20 (ii), pp. 1034--1036]{Laf98}.

\subsection{Setup}
We suppose that $M \neq M'$. Suppose that $M$ and $M'$ are associated with the sequence of non-negative integers $(d_1,\dots,d_{r-1})$ and $(d_1',\dots,d_{r-1}')$, of type $\mathfrak r=(r_1,\dots,r_{k-1})$ and $\mathfrak r'=(r_1',\dots,r_{k'-1}')$, respectively. We define $M''=M+M'$. Then by \cite[\S 2, Lem. 22]{Laf98}, $M''$ is an iterated lattice.

We denote by $\widehat V_*(M)$ (resp. $\widehat V'_*(M')$, $\widehat V''_*(M'')$) the filtration associated to $M$ (resp. $M'$, $M''$). Let $(d_1'',\dots,d_{r-1}'')$ be the sequence of non-negative integers associated to $M''$ and $\mathfrak r''=(r_1'',\dots,r_{k''-1}'')$ the type of $M''$.

For every integer $d$, we define $s(d)$ (resp. $s'(d)$, $s''(d)$) the greatest integer $s \leq k$ (resp. $s \leq k'$, $s \leq k''$) such that $\sum_{i=1}^{s-1}d_{r_i}\leq d$ (resp. $\sum_{i=1}^{s-1}d'_{r_i'}\leq d$, $\sum_{i=1}^{s-1}d''_{r''_i}\leq d$). For $d<0$, we put $s(d)=s'(d)=s''(d)=0$. Then by \cite[\S 2, Lem. 22]{Laf98}, we have
\begin{equation}
\widehat V''_{s''(d)}=\widehat V_{s(d)}+\widehat V'_{s'(d)}. \label{eq: uniqueness0}
\end{equation}
In particular,
\begin{equation}
r_{s''(d)}'' \geq \max\{r_{s(d)},r_{s'(d)}'\}. \label{eq: uniqueness rank}
\end{equation}

For every integer $d$, we denote by $W^M_{s(d-1)} \subset V^M$ the subspace such that $(W^M_{s(d-1)})^{\sigma}=\overline{V}^M_{s(d-1)}$ and we put
$$F_d:=V^M_{s(d)} \cap W^M_{s(d-1)}.$$
Then $F_d \neq 0$ if and only if $s(d-1)<s(d)$. Further,
$$V^M=\oplus_{d \geq 0} F_d.$$
Similarly, we denote by $W^{M'}_{s'(d-1)} \subset V^{M'}$ the subspace such that $(W^{M'}_{s'(d-1)})^{\sigma}=\overline{V}^{M'}_{s'(d-1)}$ (resp. $W^{M''}_{s''(d-1)} \subset V^{M''}$ such that $(W^{M''}_{s''(d-1)})^{\sigma}=\overline{V}^{M''}_{s''(d-1)}$) and we put
$$F_d':=V^{M'}_{s'(d)} \cap W^{M'}_{s'(d-1)} \quad (\text{resp. } F_d'':=V^{M''}_{s''(d)} \cap W^{M''}_{s''(d-1)}).$$
Then
$$V^{M'}=\oplus_{d \geq 0} F_d' \quad (\text{resp. } V^{M''}=\oplus_{d \geq 0} F_d'').$$

\subsection{Induced maps}

The inclusions $M \subset M''$ and $M' \subset M''$ induce the maps $\E^M_0 \lra \E^{M''}_0$ and $\E^{M'}_0 \lra \E^{M''}_0$. We denote by $\psi: V^M \lra V^{M''}$ and  $\psi': V^{M'} \lra V^{M''}$ the induced maps on the generic fibers. For every integer $d$, we have $\psi(F_d) \subset F_d''$, $\psi'(F_d') \subset F_d''$ and $\psi(F_d)+\psi'(F_d') = F_d''$. We denote by $\psi_d:F_d \lra F_d''$ and $\psi_d':F_d' \lra F_d''$ the induced maps. It follows that $\psi=\oplus_{d \geq 0} \psi_d$ and $\psi'=\oplus_{d \geq 0} \psi_d'$.

For every integer $d$, we have two induced morphisms
\begin{align}
\E^M_{0,s(d)}/\E^M_{0,s(d-1)} & \lra \E^{M''}_{0,s''(d)}/\E^{M''}_{0,s''(d-1)} \label{eq: uniqueness1} \\
\E^{M'}_{0,s'(d)}/\E^{M'}_{0,s'(d-1)} & \lra \E^{M''}_{0,s''(d)}/\E^{M''}_{0,s''(d-1)} \notag 
\end{align}
whose images span $\E^{M''}_{0,s''(d)}/\E^{M''}_{0,s''(d-1)}$ at the generic point since $\psi(F_d)+\psi'(F_d')=F_d''$.

Letting $\E^M_{0, W(d)}/\E^M_{0,s(d-1)}$ be the kernel of the first morphism in \eqref{eq: uniqueness1}, we put $t(d):=\rk \E^M_{0,W(d)}$. Then we denote by $\E^{M''}_{0,W''(d)}/\E^{M''}_{0,s''(d-1)}$ the subbundle of $\E^{M''}_{0,s''(d)}/\E^{M''}_{0,s''(d-1)}$ spanned by the image of the first morphism in \eqref{eq: uniqueness1} with $t''(d):=\rk \E^{M''}_{0,W''(d)}$ and by $\E^{M'}_{0,W'(d)}/\E^{M'}_{0,s'(d-1)}$ the kernel of the composition $\E^{M'}_{0,s'(d)}/\E^{M'}_{0,s'(d-1)} \lra \E^{M''}_{0,s''(d)}/\E^{M''}_{0,s''(d-1)} \twoheadrightarrow \E^{M''}_{0,s''(d)}/\E^{M''}_{0,W''(d)}$ with $t'(d):=\rk \E^{M'}_{0,W'(d)}$. We denote by $W(d) \subset V^M$ (resp. $W'(d) \subset V^{M'}$, $W''(d) \subset V^{M''}$) the generic fiber of $\E^M_{0, W(d)}$ (resp. $\E^{M'}_{0,W'(d)}$, $\E^{M''}_{0,W''(d)}$). Then we have two injective morphisms
\begin{align}
\E^M_{0,s(d)}/\E^M_{0,W(d)} &\hookrightarrow \E^{M''}_{0,W''(d)}/\E^{M''}_{0,s''(d-1)} \label{eq: uniqueness3} \\
\E^{M'}_{0,s'(d)}/\E^{M'}_{0,W'(d)} &\hookrightarrow \E^{M''}_{0,s''(d)}/\E^{M''}_{0,W''(d)} \label{eq: uniqueness4}
\end{align}
of vector bundles of the same rank.

\begin{lemma} \label{lem: rank estimate}
We have $t(d) \leq r_{s''(d-1)}''$.
\end{lemma}

\begin{proof}
By the previous discussion, the map $\psi: V^M \lra V^{M''}$ can be decomposed as $\psi=\oplus_{d \geq 0} \psi_d$ where $\psi_d:F_d \lra F_d''$. If we put $n(d):=\dim \ker \psi_d$, then $t(d)=r_{s(d-1)}+n(d)$. We distinguish three cases:
\begin{enumerate}
\item If $s(d)=s(d-1)$, then $F_d=0$ which implies that $n(d)=0$. Thus $t(d)=r_{s(d-1)}+n(d)=r_{s(d-1)} \leq r_{s''(d-1)}''$ by Eq. \eqref{eq: uniqueness rank}.

\item If $s''(d)=s''(d-1)$, then $F_d''=0$ which implies $t(d) =r_{s(d)}$. Thus by Eq. \eqref{eq: uniqueness rank}, $t(d) =r_{s(d)} \leq r_{s''(d)}''=r_{s''(d-1)}''$.

\item If $s(d)>s(d-1)$ and $s''(d)>s''(d-1)$, then $F_d \neq 0$ and $F_d'' \neq 0$. We consider the $\widehat{K}_{A_X}$-linear map of vector spaces
$$f: \widehat V_{s(d)}/\widehat V_{s(d-1)} \lra \widehat V_{s''(d)}''/\widehat V_{s''(d-1)}''$$
The vector spaces $\widehat V_{s(d)}/\widehat V_{s(d-1)}, \widehat V_{s''(d)}''/\widehat V_{s''(d-1)}''$ are equipped with a semilinear map and contain non-degenerated lattices $\widehat M_{s(d)}$ and $\widehat M_{s''(d)}''$, respectively. It follows that $n(d)=\dim \ker f$. Therefore, $t(d)=r_{s(d-1)}+n(d)=r_{s(d-1)}+\dim \ker f=\dim \widehat V_{s(d)} \cap \widehat V_{s''(d-1)}'' \leq \dim \widehat V_{s''(d-1)}'' =r_{s''(d-1)}''$.
\end{enumerate}
The proof is finished.
\end{proof}

\begin{lemma} \label{lem: uniqueness}
Let $d$ be an integer.

1) We always have
\begin{align*}
& \deg \E^{M''}_{0,s''(d)}/\E^{M''}_{0,s''(d-1)} \\
&\geq  \frac{\rk \E^{M''}_{0,s''(d)}/\E^{M''}_{0,s''(d-1)}}{r} \deg \E^{M''}_0 + \Delta p(r_{s''(d-1)}''+1)+\dots+\Delta p(r_{s''(d)}'') - 2\|\underline \lambda\|.
\end{align*}

\noindent 2) If $r_{s''(d)}''>r_{s''(d-1)}''$ and $r_{s''(d)}''>\max\{r_{s(d)},r_{s'(d)}'\}$, then we have a stronger estimation:
\begin{align*}
& \deg \E^{M''}_{0,s''(d)}/\E^{M''}_{0,s''(d-1)} \\
&\geq  \frac{\rk \E^{M''}_{0,s''(d)}/\E^{M''}_{0,s''(d-1)}}{r} \deg \E^{M''}_0 + \Delta p(r_{s''(d-1)}''+1)+\dots+\Delta p(r_{s''(d)}'') + \mu_1-2\|\underline \lambda\|.
\end{align*}
\end{lemma}

\begin{proof}
Since $r_{s(d)}-t(d)=t''(d)-r_{s''(d-1)}''$ by \eqref{eq: uniqueness3}, $t(d) \leq r_{s''(d-1)}''$ by Lem. \ref{lem: rank estimate} and $p$ is $\mu_1$-convex, it implies that
\begin{align}
\Delta p(t(d)+1)+\dots+\Delta p(r_{s(d)}) \geq \Delta p(r_{s''(d-1)}''+1)+\dots+\Delta p(t''(d)). \label{eq3}
\end{align}
Further, if $r_{s(d)}-t(d)=t''(d)-r_{s''(d-1)}''>0$ and $t(d) < r_{s''(d-1)}''$, then we get a stronger inequality:
\begin{align}
\Delta p(t(d)+1)+\dots+\Delta p(r_{s(d)}) > \Delta p(r_{s''(d-1)}''+1)+\dots+\Delta p(t''(d))+\mu_1.  \label{eq4}
\end{align}
It follows from the injection $\E^M_{0,s(d)}/\E^M_{0,W(d)} \hookrightarrow \E^{M''}_{0,W''(d)}/\E^{M''}_{0,s''(d-1)}$ that
\begin{align*}
& \deg \E^{M''}_{0,W''(d)}/\E^{M''}_{0,s''(d-1)} \\
&\geq \deg \E^M_{0,s(d)}/\E^M_{0,W(d)} \\
& \geq \frac{r_{s(d)}-t(d)}{r} \deg \E^M_0 + \Delta p(t(d)+1)+\dots+\Delta p(r_{s(d)}) - \|\underline \lambda\| \\
& \geq \frac{t''(d)-r_{s''(d-1)}''}{r} \deg \E^{M''}_0 + \Delta p(r_{s''(d-1)}''+1)+\dots+\Delta p(t''(d)) - \|\underline \lambda\| \\
&= \frac{\rk \E^{M''}_{0,W''(d)}/\E^{M''}_{0,s''(d-1)}}{r} \deg \E^{M''}_0 + \Delta p(r_{s''(d-1)}''+1)+\dots+\Delta p(t''(d)) - \|\underline \lambda\|.
\end{align*}
Here the second inequality follows from Lemma \ref{estimation} as $E^M$ is bounded by $p$, and the third one follows from \eqref{eq3}.

Similarly, as $r_{s'(d)}'-t'(d)=r_{s''(d)}''-t''(d)$ by \eqref{eq: uniqueness4}, $r_{s'(d)}' \leq r_{s''(d)}''$ by \eqref{eq: uniqueness rank} and $p$ is $\mu_1$-convex, it implies that
\begin{align}
\Delta p(t'(d)+1)+\dots+\Delta p(r_{s'(d)}') \geq \Delta p(t''(d)+1)+\dots+\Delta p(r_{s''(d)}''). \label{eq5}
\end{align}
Further, if $r_{s'(d)}'-t'(d)=r_{s''(d)}''-t''(d)>0$ and $r_{s'(d)}' < r_{s''(d)}''$, then we get a stronger inequality:
\begin{align} \label{eq5b}
\Delta p(t'(d)+1)+\dots+\Delta p(r_{s'(d)}') > \Delta p(t''(d)+1)+\dots+\Delta p(r_{s''(d)}'')+\mu_1.
\end{align}
Combining \eqref{eq5} and the injection $\E^{M'}_{0,s'(d)}/\E^{M'}_{0,W'(d)} \hookrightarrow \E^{M''}_{0,s''(d)}/\E^{M''}_{0,W''(d)}$ yields
\begin{align*}
& \deg \E^{M''}_{0,s''(d)}/\E^{M''}_{0,W''(d)} \\
&\geq \frac{\rk \E^{M''}_{0,s''(d)}/\E^{M''}_{0,W''(d)}}{r} \deg \E^{M''}_0 + \Delta p(t''(d)+1)+\dots+\Delta p(r_{s''(d)}'') - \|\underline \lambda\|.
\end{align*}

Putting the previous inequalities together, we obtain
\begin{align*}
& \deg \E^{M''}_{0,s''(d)}/\E^{M''}_{0,s''(d-1)} \\
&=\deg \E^{M''}_{0,s''(d)}/\E^{M''}_{0,W''(d)} +\deg \E^{M''}_{0,W''(d)}/\E^{M''}_{0,s''(d-1)} \\
&\geq  \frac{\rk \E^{M''}_{0,s''(d)}/\E^{M''}_{0,s''(d-1)}}{r} \deg \E^{M''}_0 + \Delta p(r_{s''(d-1)}''+1)+\dots+\Delta p(r_{s''(d)}'') - 2\|\underline \lambda\|.
\end{align*}
Hence we get Part 1.

For Part 2, suppose that $r_{s''(d)}''>r_{s''(d-1)}''$ and $r_{s''(d)}''>\max\{r_{s(d)},r_{s'(d)}'\}$. We distinguish two cases:
\begin{enumerate}
\item If $t''(d)=r_{s''(d)}''$, then by \eqref{eq: uniqueness3}, $r_{s(d)}-t(d)=t''(d)-r_{s''(d-1)}''=r_{s''(d)}''-r_{s''(d-1)}''>0$. By \eqref{eq: uniqueness3} again, $r_{s''(d-1)}''-t(d)=t''(d)-r_{s(d)}=r_{s''(d)}''-r_{s(d)}>0$, thus $t(d)<r_{s''(d-1)}''$. Hence using \eqref{eq4}, we obtain the desired stronger estimation.

\item Otherwise, $t''(d)<r_{s''(d)}''$. Then $r_{s'(d)}'-t'(d)=r_{s''(d)}''-t''(d)>0$ and $r_{s'(d)}' < r_{s''(d)}''$. Using \eqref{eq5b} we obtain a stronger estimation:
\begin{align*}
& \deg \E^{M''}_{0,s''(d)}/\E^{M''}_{0,s''(d-1)} \\
&=\deg \E^{M''}_{0,s''(d)}/\E^{M''}_{0,W''(d)} +\deg \E^{M''}_{0,W''(d)}/\E^{M''}_{0,s''(d-1)} \\
&\geq  \frac{\rk \E^{M''}_{0,s''(d)}/\E^{M''}_{0,s''(d-1)}}{r} \deg \E^{M''}_0 + \Delta p(r_{s''(d-1)}''+1)+\dots+\Delta p(r_{s''(d)}'') + \mu_1-2\|\underline \lambda\|.
\end{align*}
\end{enumerate}
\end{proof}

\begin{lemma} \label{lem: uniqueness1 bis}
For every integer $d \geq 0$, we have either $r_{s''(d)}''=r_{s''(d-1)}''$ or $r_{s''(d)}''=\max\{r_{s(d)},r_{s'(d)}'\}$.
\end{lemma}

\begin{proof}
Suppose that for some integer $d$, we have $r_{s''(d)}''>r_{s''(d-1)}''$  and $r_{s''(d)}''>\max\{r_{s(d)},r_{s'(d)}'\}$. Then by Lem. \ref{lem: uniqueness}, Part 2, we obtain
\begin{align*}
& \deg \E^{M''}_{0,s''(d)}/\E^{M''}_{0,s''(d-1)} \\
&\geq  \frac{\rk \E^{M''}_{0,s''(d)}/\E^{M''}_{0,s''(d-1)}}{r} \deg \E^{M''}_0 + \Delta p(r_{s''(d-1)}''+1)+\dots+\Delta p(r_{s''(d)}'') + \mu_1-2\|\underline \lambda\|.
\end{align*}

Recall that $\mathfrak r''=(r_1'',\dots,r_{k''-1}'')$ is the type of $M''$. By Lem. \ref{lem: uniqueness}, Part 1, for all integers $1 \leq i \leq k''$ and $i \neq s''(d)$, we have
\begin{align*}
& \deg \E^{M''}_{0,i}/\E^{M''}_{0,i-1} \\
&\geq  \frac{\rk \E^{M''}_{0,i}/\E^{M''}_{0,i-1}}{r} \deg \E^{M''}_0 + \Delta p(r_{i-1}''+1)+\dots+\Delta p(r_i'')-2\|\underline \lambda\|.
\end{align*}
Putting all together, we deduce
\begin{align*}
&\deg \E^{M''}_0 =\sum_{i=1}^{k''} \deg \E^{M''}_{0,i}/\E^{M''}_{0,i-1} \\
&\geq \mu_1+ \sum_{i=1}^{k''} \left( \frac{\rk \E^{M''}_{0,i}/\E^{M''}_{0,i-1}}{r} \deg \E^{M''}_0 + \Delta p(r_{i-1}''+1)+\dots+\Delta p(r_i'')-2\|\underline \lambda\| \right) \\
&\geq \mu_1+\deg \E^{M''}_0-2r\|\underline \lambda\| .
\end{align*}
Thus $\mu_1-2r\|\underline \lambda\| \leq 0$, which is a contradiction by \eqref{definition mu1}.
\end{proof}

\begin{lemma} \label{lem: uniqueness2}
For every integer $d$, we have $r_{s''(d)}''=\max\{r_{s(d)},r_{s'(d)}'\}$.
\end{lemma}

\begin{proof}
Let $d \geq 0$. We denote by $d_0$ the biggest integer such that $r_{s''(d_0)}''>r_{s''(d_0-1)}''$ and $d_0 \leq d$. By Lemma \ref{lem: uniqueness1 bis}, $r_{s''(d_0)}''=\max\{r_{s(d_0)},r_{s'(d_0)}'\}$. We remark that $r_{s''(d)}''=r_{s''(d_0)}''$, $r_{s(d)} \geq r_{s(d_0)}$, $r_{s'(d)}' \geq r_{s'(d_0)}'$. Thus
$$r_{s''(d)}''=r_{s''(d_0)}''=\max\{r_{s(d_0)},r_{s'(d_0)}'\} \leq \max\{r_{s(d)},r_{s'(d)}'\} \leq r_{s''(d)}''.$$
Hence $r_{s''(d)}''=\max\{r_{s(d)},r_{s'(d)}'\}$.
\end{proof}

\subsection{End of the proof of Thm. \ref{thm: properness shtukas} b)}

We continue with the previous notation. Lem. \ref{lem: uniqueness2} implies that $M$ and $M'$ can be obtained from $M''$ by transformations by modified lattices. It follows that $\widehat V''_*(M'') \subset \widehat V_*(M) \cup \widehat V'_*(M')$, and for all $1 \leq i \leq r-1$, $d''_1+\ldots+d''_i=\min\{d_1+\dots+d_i,d_1'+\dots+d_i'\}$.

We suppose that $M \neq M''$. Recall the maps $\E^M_0 \lra \E^{M''}_0$ and $\E^{M'}_0 \lra \E^{M''}_0$ induced from the inclusions $M \subset M''$ and $M' \subset M''$. Then $\psi: V^M \lra V^{M''}$ and $\psi': V^{M'} \lra V^{M''}$ are the induced maps on the generic fibers. We note that $\psi+\psi'$ is surjective since $M''=M+M'$. We have seen that for every integer $d$, we have $\psi(F_d) \subset F_d''$, $\psi'(F_d') \subset F_d''$ and $\psi(F_d)+\psi'(F_d') = F_d''$. If $\psi_d:F_d \lra F_d''$ and $\psi_d':F_d' \lra F_d''$ denote the induced maps, then $\psi=\oplus_{d \geq 0} \psi_d$ and $\psi'=\oplus_{d \geq 0} \psi_d'$.

We consider the following bundles:
\begin{itemize}
\item We denote by $\E^M_{0,W} \subset \E^M_0$ the kernel of $\E^M_0 \lra \E^{M''}_0$ with generic fiber $0 \subsetneq W \subsetneq V^M$. Then $W=\oplus_{d \geq 0} \ker \psi_d$ and for every integer $d$, $W \cap F_d=W(d) \cap F_d=\ker \psi_d$.

\item Next, we define $\E^{M''}_{0,W''} \subset \E^{M''}_0$ to be the subbundle of $\E^{M''}_0$ with the generic fiber $W'' = \text{Im} \psi$. Then $W''=\oplus_{d \geq 0} \text{Im} \psi_d$ and for every integer $d$, $W'' \cap F_d''=W''(d) \cap F_d''=\text{Im} \psi_d$.

\item Finally, let $\E^{M'}_{0,W'} \subset \E^{M'}_0$ be the kernel of $\E^{M'}_0 \lra \E^{M''}_0/\E^{M''}_{0,W''}$ with generic fiber $W' \subset V^{M'}$. Then $W'=\oplus_{d \geq 0} (\psi_d')^{-1}(\text{Im} \psi_d)$ and for every integer $d$, $W' \cap F_d'=W'(d) \cap F_d'=(\psi_d')^{-1}(\text{Im} \psi_d)$.
\end{itemize}

Since $\psi+\psi'$ is surjective, we get two injections of subbundles with same ranks
\begin{align*}
\E^M_0/\E^M_{0,W} & \hookrightarrow \E^{M''}_{0,W''}, \\
\E^{M'}_0/\E^{M'}_{0,W'} & \hookrightarrow \E^{M''}_0/\E^{M''}_{0,W''}.
\end{align*}
We note that $0 \subsetneq W \subsetneq V^M$ and $0 \subsetneq W' \subsetneq V^{M'}$.

We see that
\begin{equation*}
\deg \E^M_0/\E^M_{0,W} + \deg \E^{M'}_0/\E^{M'}_{0,W'} \leq \deg \E^{M''}_{0,W''}+\deg \E^{M''}_0/\E^{M''}_{0,W''} = \deg \E^{M''}_0=d.
\end{equation*}
It follows that
\begin{equation}
\ndeg \E^M_0/\E^M_{0,W} + \ndeg \E^{M'}_0/\E^{M'}_{0,W'} \leq 0. \label{eq6}
\end{equation}

Since $E^M$ is bounded by $p$, inequality \eqref{numerical condition} (see Defn. \ref{def: deg shtuka HN}) applied to the proper subbundle $\E^M_{0,W}$ of $\E^M_0$ implies that
	\[\ndeg \E^M_{0,W} < \sum_{d \geq 0} (\Delta p(r_{s(d-1)}+1)+\dots+\Delta p(t(d))). \]
Here we use the fact that for every integer $d$, $W \cap F_d=W(d) \cap F_d=\ker \psi_d$ and $\dim \ker \psi_d=n(d)=t(d)-r_{s(d-1)}$. The inequality is strict since $p$ is $d$-generic. Thus we get
	\[\ndeg \E^M_0/\E^M_{0,W} >  \sum_{d \geq 0} (\Delta p(t(d)+1)+\dots+\Delta p(r_{s(d)})). \]

Similarly, since $E^{M'}$ is bounded by $p$, the inequality \eqref{numerical condition} (see Defn.  \ref{def: deg shtuka HN}) applied to the proper subbundle $\E^{M'}_{0,W'}$ of $\E^{M'}_0$ implies that
	\[\ndeg \E^{M'}_{0,W'} < \sum_{d \geq 0} (\Delta p(r_{s'(d-1)}'+1)+\dots+\Delta p(t'(d))). \]
It follows that
	\[\ndeg \E^{M'}_0/\E^{M'}_{0,W'} > \sum_{d \geq 0} (\Delta p(t'(d)+1)+\dots+\Delta p(r_{s'(d)}')). \]

We deduce that
\begin{align*}
& \ndeg \E^M_0/\E^M_{0,W} + \ndeg \E^{M'}_0/\E^{M'}_{0,W'} \\
> & \sum_{d \geq 0} (\Delta p(t(d)+1)+\dots+\Delta p(r_{s(d)})) + \sum_{d \geq 0} (\Delta p(t'(d)+1)+\dots+\Delta p(r_{s'(d)}')) \\
\geq & \sum_{d \geq 0} (\Delta p(r_{s''(d-1)}''+1)+\dots+\Delta p(t''(d))) + \sum_{d \geq 0} (\Delta p(t''(d)+1)+\dots+\Delta p(r_{s''(d)}'')) \\
=& 0.
\end{align*}

We conclude that $M=M''$. Similarly, we prove that $M'=M''$ so that $M=M'$. Thm. \ref{thm: properness shtukas} b) follows.


\section{Degenerations of degenerated shtukas} \label{sec: other strata}

In this section, we study degenerations of degenerated shtukas and finish the proof of Thm. \ref{thm: GLr}.

\subsection{Setup} \label{sec: setup degenerated shtukas}

We keep the notation of \S \ref{sec: iterated lattices}. Recall that $A$ is a discrete valuation ring (DVR) whose quotient field is denoted by $K$ and whose residue field is $\kappa$. We suppose that $\kappa$ is algebraically closed. Let $\pi$ be a uniformizer and $v$ be the valuation of $A$. We recall that $A_X$ is the local ring in $X \otimes A$ of the generic point of the special fiber $X \otimes \kappa$. It is also a DVR. The quotient field $K_{A_X}$ of $A_X$ is the function field of the generic fiber $X \otimes K$ and the residue field $\kappa_{A_X}$ of $A_X$ is the function field of the special fiber $X \otimes \kappa$. The element $\pi$ is still a uniformizer of $A_X$. Denote by $\widehat A_X$ (resp. $\widehat K_{A_X}$) the completion of $A_X$ (resp. $K_{A_X}$). The residue field of $\widehat A_X$ is $\kappa_{A_X}$.

Let $E=(x,\E,\varphi,\Lc,l,u)$ be a degenerated shtuka in $\DegSht^{d,\leq p}_r$ over $\Spec K$ and we want to extend it and get a degenerated shtuka in $\DegSht^{d,\leq p}_r$ over $\Spec A$.

Let $\mathfrak r=(r_1,\dots,r_{k-1})$ be the type associated to $E$. We put $r_0=0$. We choose a trivialization of line bundles $\Lc_{r_i}$ over $K$. Then by Prop. \ref{modular interpretation}, the pseudo-complete homomorphism $u:\E^{\sigma}_0 \Rightarrow \E_n$ over $(\Lc^{\otimes (q-1)},l^{q-1})$ gives rise to the data consisting of

i) a decreasing filtration $\overline \E_{0,*}=(\overline \E_{0,0}=\E^{\sigma}_0 \supsetneq \overline \E_{0,1} \supsetneq \dots \supsetneq \overline  \E_{0,k-1} \supsetneq \overline \E_{0,k}=0)$ by subbundles $\overline \E_{0,i}$ of $\E^{\sigma}_0$ of rank $r-r_i$,

ii) an increasing filtration $\E_{n,*}=(0=\E_{n,0} \subsetneq \E_{n,1} \subsetneq \dots \subsetneq \E_{n,k-1} \subsetneq \E_{n,k}=\E_n)$ by subbundles $\E_{n,i}$ of $\E_n$ of rank $r_i$,

iii) for every $1 \leq i \leq k$, a morphism
	\[v_i: \overline \E_{0,i-1}/\overline \E_{0,i} \to \E_{n,i}/\E_{n,i-1}, \]
which is an isomorphism over the generic point. Further, for all $i$, we have $\E_{0,i}^\sigma \cap \overline \E_{0,i}=0$.

We denote by $V$ the generic fiber of $\E_0$. It is a vector space of dimension $r$ over the field $K_{A_X}$. Thus we get

i) a decreasing filtration $\overline V=\overline V_0 \supsetneq \overline V_1 \supsetneq \dots \supsetneq \overline V_{k-1} \supsetneq \overline V_k=0$ by subspaces of $\overline V=V^\sigma$ of codimension $r_1$,...,$r_{k-1}$,

ii) an increasing filtration $0 \subsetneq V_1 \subsetneq \dots \subsetneq V_{k-1} \subsetneq V_k=V$ by subspaces of $V$ of dimension $r_1$,...,$r_{k-1}$,

iii) these filtrations are equipped with isomorphisms between successive quotients \[v_i:\overline V_{i-1}/\overline V_i \iso V_i/V_{i-1}. \]
Further, for all $i$, we have $V_i^\sigma \cap \overline V_i = 0$. It follows that
	\[\overline V=\bigoplus_{i=1}^k \left(\overline V_{i-1} \cap V_i^\sigma \right). \]
	
Each quotient $V_i/V_{i-1}$ is a $K_{A_X}$-vector space of finite dimension equipped with a semilinear map
	\[\varphi_i:V_i^\sigma/V_{i-1}^\sigma \iso \overline V_{i-1} \cap V_i^\sigma \iso \overline V_{i-1}/\overline V_i \overset{v_i}{\longrightarrow} V_i/V_{i-1}. \]
Here the first two isomorphisms follow from the above decomposition.

\begin{definition} \label{def: iterated lattice R}
Let $M$ be an $A_X$-lattice in $V$. We say that $M$ is an {\it $E$-iterated lattice} if the following conditions hold:

a) The lattice $M$ is compatible with the above decomposition
	\[M^\sigma=\bigoplus_{i=1}^k \left(M^\sigma \cap \overline V_{i-1} \cap V_i^\sigma\right). \]

b) There exist integers $d_1,\dots,d_{k-1}$ (and we put $d_0=0$) such that for all $i$, the lattice $\pi^{d_{i-1}} M \cap V_i/M \cap V_{i-1}$ is an iterated lattice in $V_i/V_{i-1}$ with respect to $\varphi_i$ (see Defn.  \ref{def: iterated lattice} c)).
\end{definition}

\begin{remark}
We have a choice of integers $d_i$ in Condition b) because we can vary the trivialization of $\Lc_{r_i}$ over $K$. We should mention that $d_i$ can be negative.
\end{remark}

As before, to extend the degenerated shtuka $E$ over $K$ to a degenerated shtuka over $A$ is equivalent to choosing an $E$-iterated lattice $M$ of $V$. By this correspondence, we will denote by $E(M)$ the corresponding object over $A$ and $E^M$ the induced object over $\kappa$.

\subsection{The valuative criterion for properness}

We are now ready to state the valuative criterion for properness for $E$.

\begin{theorem} \label{theorem: properness shtukas R}
We keep the previous notation. Let $d$ be an integer and $p$ be a HN polygon which is supposed to be $\mu_1$-convex and $d$-generic. Let $E=(x,\E,\varphi,\Lc,l,u)$ be a degenerated shtuka of type $\mathfrak r$ which belongs to $\DegSht^{d,\leq p}_{r,\underline \lambda}(K)$ as before.

a) Then there exist a finite extension $K'$ of $K$ and an $E$-iterated lattice $M$ in $V_{K'}$ such that the degenerated shtuka $E^M$ belongs to $\DegSht^{d,\leq p}_{r,\underline \lambda}(\kappa)$.

b) Suppose that there exist two $E$-iterated lattices $M$ and $M'$ such that the degenerated shtukas $E^M$ and $E^{M'}$ lie in $\DegSht^{d,\leq p}_{r,\underline \lambda}(\kappa)$. Then $M=M'$.
\end{theorem}

\begin{proof}
We will only give the sketch of the proof  of the above theorem since it follows the same lines of that of Thm. \ref{thm: properness shtukas}.

We begin with Part a). By Prop. \ref{existence lattice}, by replacing $K$ by a finite extension $K'$ of $K$, there exists an $E$-iterated lattice in $V_{K'}$. For every $E$-iterated lattice $M$ in $V_{K'}$, we look at the degenerated shtuka $E^M$ over $\kappa$ and define
	\[\deff M:=\max_\F \{ \deff \F \} \]
where $\F$ runs through the set of subbundles of $\E^M_0$ and that $\deff \F$ is the defect of $\F$ (see Defn.  \ref{def: defect}). We also define
	\[\deff E:=\inf_M \{ \deff M \} \]
where $M$ runs through the set of $E$-iterated lattices of $V_{K'}$ and $K'$ runs through the set of finite extensions of $K$.

We can replace $K$ by a finite extension so that there exists an $E$-iterated lattice $M$ of $V$ such that $\deff M$ equals $T:=\deff E$. If $T=0$, we are done by Lem. \ref{defect stability}. From now on we
assume that $T>0$.

Choose an $E$-iterated lattice $M$ of $V$ such that $\deff M=T$, and set
	\[\widehat{U}_*=\widehat{V}^{ext}_*(M)=\widehat{V}_*(M) \cup \{\widehat W_i\}. \]
Replacing $K$ by a finite extension, we may suppose that for every $E$-iterated lattice $M$ of $V_K$  such that

i) $\widehat{V}_*(M)$ is contained in $\widehat{U}_*$ and

ii) for every $i$ and $j$, we have an inequality
	\[\mu^+(\E^M_{0,i}/\E^M_{0,i-1})-\mu^-(\overline{\E}^M_{0,j})<\mu_0, \]
there exists an $E$-iterated lattice $\Mod^{-1}_{\widehat{W}}(M)$ for every $\widehat{W}$ in $\widehat{V}_*(M)$.

Let $\F$ be the unique subbundle of maximal defect of $\E^M_0$ and $W$ be the generic fiber of $\F$. By Prop. \ref{modified lattice2}, the lattice $M':=\Mod_W(M)$ is in fact an $E$-iterated lattice. By Prop. \ref{transform} a), we must have the equality
	\[\deff M' = \deff M. \]
Let $\F'$ be the unique subbundle of $\E^{M'}_0$ of maximal defect, then the morphism $\E^{M'}_0 \lra \E^M_0$ induces an isomorphism $\F' \iso \F$ and that we have
	\[\widehat{V}_*(M')=\widehat{V}^{ext}_*(M')=\widehat{V}^{ext}_*(M)=\widehat{U}_*. \]
It follows that the transformation $\Mod_W$ can be repeated indefinitely (without enlarging $K$).

For every integer $n \geq 0$, we define $M^{(n)}:=\Mod^n_W(M)$. Denote by $\F^{(n)}$ the unique subbundle of $\E^{M^{(n)}}_0$ of maximal defect and by $W^{(n)} \subset V^{M^{(n)}}$ its generic fiber. Let $\widehat W^{(n)}_*$ be the corresponding very good subspaces of $\widehat V$ for $M^{(n)}$.

By Lem. \ref{existence lemma1}, we know that for all $n \geq 1$,
\begin{enumerate}
\item $M^{(n)}$ is an $E$-iterated lattice,
\item $W$ is a compatible and good subspace of $V^{M^{(n)}}$,
\item $\deff \F^{(n)}=\deff M^{(n)}=T$,
\item $\widehat{V}_*(M^{(n)})=\widehat{U}_*$ and the very good subspaces $\widehat{W}_j$ belong to $\widehat{U}_*$ and do not depend on $n$.
\end{enumerate}

We get the analogue of Lem. \ref{existence lemma2} whose proof is omitted.
\begin{lemma} \label{existence lemma2 analogue}
Let $n \geq 1$ be an integer. Then for every subspace $\widehat V_j$ in $\widehat{U}_* =\widehat{V}_*(M^{(n)})$ which is not one of the subspaces $V_i \otimes \widehat K_{A_X}$ induced by the filtration of $E$, there exists at least one subspace $\widehat W_t$ in $\widehat W^{(n)}_*$ such that $\widehat W_t=\widehat V_j$.
\end{lemma}

By \cite[\S 2, Prop. 14]{Laf98} (see also \cite[Lem. 2]{Lan75}), there exists a subbundle $\F$ of $\E_0$ over the generic fiber $X \times K$ such that $\rk \F=\rk \F^{(n)}$, $\deg \F=\deg \F^{(n)}$ and $p_E(\F)=p_{M^{(n)}}(\F^{(n)})$. Thus we obtain
	\[\ndeg \F-p_E(\F)=\ndeg\F^{(n)}-p_{M^{(n)}}(\F^{(n)})=\deff \F^{(n)}=T>0, \]
which contradicts the fact that $E$ belongs to $\DegSht^{d,\leq p}_{r,\underline \lambda}(K)$. Part a) follows.

For Part b), the arguments are similar to those given in \S \ref{sec: uniqueness part}.
\end{proof}


\section{Compactifications of stacks of $\D$-shtukas} \label{sec: compactifications D}

We extend now our method to construct compactifications of stacks of $\D$-shtukas of rank 1, completing the work of L. Lafforgue \cite{Laf97}, E. Lau \cite{Lau04,Lau07} and Bao-Châu Ngô \cite{Ngo06}.

\subsection{Stacks of $\D$-shtukas}

We follow closely the presentations given by Lau \cite{Lau07} and by Bao-Châu Ngô \cite{Ngo06}. Let $r$ be a positive integer as before and let $D$ be a central division algebra over $F$ of dimension $r^2$. Let $\D$ be a locally free $\mathcal{O}_X$-algebra with generic fiber $D$ which is maximal for this property. Let $X'$ be the open scheme of $X$ where $\D$ is an Azumaya algebra. This means that for a closed point $x$ of $X$, $x$ belongs to $X'$ if and only if $\D_x$ is isomorphic to $\on{gl}_r(\mathcal{O}_x)$.  For any scheme $S$, denote by $\D_S$ the pull-back of $\D$ by the projection $X \times S \rightarrow X$.


Here we collect some results on $\D$-modules.

\begin{proposition}  \label{locally free}
a) Let $\kappa$ be an algebraically closed field containing $\Fq$ and let $\E$ be a $\D_\kappa$-module on $X \otimes \kappa$ which is a locally free $\mathcal{O}_{X \otimes \kappa}$-module. Suppose that $\E$ and $\E^\sigma$ are isomorphic over an open subset $U$ of $X \otimes \kappa$ such that $U \cup (X' \otimes \kappa)=X \otimes \kappa$. Then $\E$ is locally free over $\D_\kappa$.

\smallskip

b) Let $S$ be a scheme over $\Fq$. Then a $\D_S$-module that is a locally free $\mathcal{O}_{X \times S}$-module of finite rank is locally in $X \times S$ projective over $\D_S$.
\end{proposition}

\begin{proof}
See \cite[Chapitre 1, Section 4, Proposition 7]{Laf97} for Part a) and \cite[Lemma 1.15]{Lau07} for Part b).
\end{proof}

Let $\Bun_\D$ be the stack classifying locally free right $\D$-modules of rank 1 over $X$. Then we define the Hecke stack $\Hecke_\D$ to be the stack over the category of schemes which, for every scheme $S$, classifies the data $E=(x,\E,\E',\varphi)$ where

i) $x \in X'(S)$,

\smallskip

ii) $\E$ and $\E'$ are locally free right $\D_S$-modules of rank 1,

\smallskip

iii) $\varphi:\E_{|X \times S - \Gamma_x} \iso \E_{|X \times S - \Gamma_x}'$ is an isomorphism of these $\D_S$-modules outside the graph $\Gamma_x$ of $x$.

Let $\kappa$ be a field extension of $\Fq$ and $E=(x,\E,\E',\varphi)$ be a $\kappa$-point of $\Hecke_\D$. Since $x$ lies in $X'$, $\D_x$ is isomorphic to $\on{gl}_r(\mathcal{O}_x)$. Then we can define the invariant $\inv(E) \in (\Zb^r)_+$ of $E$ as in Section \ref{sec: shtukas}.

As a consequence, for any dominant coweight $\lambda \in (\Zb^r)_+$ of $\GL_r$, there is a closed substack $\Hecke_{\D,\lambda}$ of $\Hecke_\D$ such that for every algebraically closed field $\kappa$, $\Hecke_{\D,\lambda}(\kappa)$ consists of $E=(x,\E,\E',\varphi) \in \Hecke_\D(\kappa)$ such that $\inv(E) \leq \lambda$.

More generally, for any collection of dominant coweights $\underline \lambda=(\lambda_1,\dots,\lambda_n)$ of $\GL_r$, we define the Hecke stack of iterated modifications $\Hecke_{\D, \underline \lambda}$ which, to every scheme $S$ classifies the data $((x_i)_{i \in I}, \E_0, \dots, \E_n,(\varphi_i)_{i \in I})$ (or $(x,\E,\varphi)$ for short) where, for every $i=1,2,\dots,n$, $(x_i,\E_{i-1},\E_i,\varphi_i) \in \Hecke_{\D,\lambda_i}$.

We recall that $I$ denotes the set $\{1,2,\dots,n\}$ and $\underline \lambda$ is a collection of dominant coweights $\underline \lambda=(\lambda_1,\dots,\lambda_n) \in ((\mathbb Z^r)_+)^n$ of $\GL_r$ with $\deg \underline \lambda:=\sum^n_{i=1} \deg \lambda_i=0$. We are ready to introduce the stack of $\D$-shtukas.

\begin{definition}
a) For every scheme $S$, the stack $\Sht_{\D,\underline \lambda}$ of $\D$-shtukas of rank 1 with modifications bounded by $\underline \lambda$ classifies the data $E=((x_i)_{i \in I}, \E_0, \dots, \E_n,(\varphi_i)_{i \in I}, \psi)$ (or $(x,\E,\varphi,\psi)$ for short) such that

i) $(x,\E,\varphi) \in \Hecke_{\D, \underline \lambda}(S)$,

\smallskip

ii) $\psi:\E^\sigma_0 \iso \E_n$ is an isomorphism of right $\D_S$-modules.

\smallskip

b) For every integer $d$, we define $\Sht^d_{\D,\underline \lambda}$ to be the substack of $\Sht_{\D,\underline \lambda}$ classifying the data $(x_*,\E_*,\varphi_*,\psi)$ with $\deg \E_0=d$.
\end{definition}

One can show that $\Sht^d_{\D,\underline \lambda}$ is a Deligne-Mumford stack of finite type equipped with a morphism $s_{\underline \lambda}:\Sht^d_{\D,\underline \lambda} \lra (X')^n$ (see \cite[Proposition 1.11]{Lau07}). However, $s_{\underline \lambda}$ is not always proper. Several sufficient conditions for the properness of $s_{\underline \lambda}$ were given by Lafforgue \cite[Chapitre 4, Section 1, Théorème 1]{Laf97}, Lau \cite{Lau04} and Bao-Châu Ngô \cite[Proposition 2]{Ngo06}. Several years later, Lau \cite{Lau07} gave a precise criterion for $s_{\underline \lambda}$ to be proper (see \cite[Theorem 1.13]{Lau07}, and also \cite{CKP25} for further discussion):
\begin{theorem}[Lau]
For $1 \leq i \leq n$, we recall $\lambda_i=(\lambda_i^1,\dots,\lambda_i^r) \in (\mathbb Z^r)_+$. Then the morphism $s_{\underline \lambda}:\Sht^d_{\D,\underline \lambda} \lra (X')^n$ is proper if and only if for all $0<m<r$ we have
\begin{align*}
\sum_{x \in X} \, [ m \on{inv}_x(D) ] > \sum_{i=1}^n \sum_{j=1}^{r-m} \lambda_i^j.
\end{align*}
Here for any $\alpha \in \mathbb R$, we denote by $[\alpha]$ the unique number in $[0,1)$ such that $\alpha-[\alpha] \in \mathbb Z$.
\end{theorem}

In {\it loc. cit.}, Lau raised the question of constructing compactifications of the stacks $\Sht^d_{\D,\underline \lambda}$ (see \cite[last paragraph, page 353]{Lau07}).


\subsection{Stacks of degenerated $\D$-shtukas} \label{sec: degenerated shtukas D}

We recall the work of Lau \cite[Section 5]{Lau07} and define twisted pseudo-complete homomorphisms.

We begin with Azumaya algebras. Let $Y$ be a scheme and $\A$ be an Azumaya algebra of rank $r^2$ on $Y$. For any $i$ with $1 \leq i \leq r$, we set $r(i):={r \choose i}$ and define an Azumaya algebra
	\[\A^{(i)}:=\Isom(\gl_r,\A) \times^{\PGL_r} \gl_{r(i)} \]
where $\Isom(\gl_r,\A)$ is the étale $\PGL_r$-torsor of local trivialisations of $\A$ and $\PGL_r$ acts on $\gl_{r(i)}$ by conjugation with the $i$th exterior power. Every isomorphism of Azumaya algebras $\A \iso \gl_r(\Oc_Y)$ induces isomorphisms of Azumaya algebras $\A^{(i)} \iso \End(\bigwedge^i \Oc^r_Y)$ for all $1 \leq i \leq r$. We then define the Vinberg semigroup $V_\A$ (resp. $V^0_\A$) to be the subscheme of $\A \times \cdots \times \A^{(r)} \times \mathbb A_Y^{r-1}$ which étale locally in $Y$ maps to $V_{\on{GL}_r} \times Y$ (resp. $V^0_{\on{GL}_r} \times Y$) by these isomorphisms. There is a natural action of $\A^{* \on{op}} \times \A^* \times \Gm^{r-1}$ on $V_\A$ (resp. $V^0_\A$) and a $\Gm^{r-1}$-equivariant morphism $V_\A \lra \mathbb A_Y^{r-1}$. Further, the restriction map $V_\A^0 \lra \mathbb A_Y^{r-1}$ is smooth.

Let $\E$ be a locally free right $\A$-module of rank 1. We denote by $\bigwedge^{(i)} \E:=\Isom_\A(\A,\E) \times^{\A^*} \A^{(i)}$. Then $\bigwedge^{(i)} \E$ is a locally free right $\A^{(i)}$-module of rank 1.

By definition, a pseudo-complete homomorphism $u:\E \Rightarrow \E'$ between two locally free right $\A$-modules of rank 1 consists of

i) line bundles $\Lc_i$ ($1 \leq i \leq r-1$) equipped with a global section $l_i$,

\smallskip

ii) for any $i$ with $1 \leq i \leq r$, homomorphisms
	\[u_i: \bigwedge^{(i)} \E \otimes \bigotimes_{1 \leq j <i} \Lc^{i-j}_j \lra  \bigwedge^{(i)} \E' \]
such that locally the family $(u_1,\dots,u_r,l_1,\dots,l_{r-1})$ lies in $V_\A$.

Recall that $X'$ is the open subscheme of $X$ where $\mathcal{D}$ is an Azumaya algebra. We denote by $\overline{\mathcal{D}}$ the base change of $\mathcal{D}$ to $\overline{X} = X \otimes_{\Fq} \Fqb$, which need not be a maximal order in its generic fibre $\overline{D}=D \otimes_{\Fq} \Fqb$ . There are finitely many maximal orders $\widetilde{\mathcal{D}}$ in $\overline{D}$ which contain $\mathcal{D}$ and all these $\widetilde{\mathcal{D}}$ are Azumaya algebras.

Inspired by Lau \cite[Definition 5.1]{Lau07}, we first extend the notion of pseudo-complete homomorphisms.

\begin{definition} \label{def: complete homomorphism D}
Let $S$ be a scheme. Let $\E$ and $\E'$ be two locally free right $\D_S$-modules of rank 1. A pseudo-complete homomorphism $u:\E \Rightarrow \E'$ consists of

i) line bundles $\Lc_i$ over $S$ ($1 \leq i \leq r-1$) equipped with a global section $l_i$,

\smallskip

ii) a pseudo-complete homomorphism
	\[ u:\E \rvert_{X' \times S} \Rightarrow \E' \rvert_{X' \times S} \]
over $(\Lc_i,l_i)$ for the Azumaya algebra $\D$ over $X'$ such that, for every maximal order $\widetilde{\D}$ in $\overline D$ containing $\overline{\D}$, the pull-back of $u$ to $\overline X' \times S$ extends to a pseudo-complete homomorphism $\E \otimes_{\overline{\D}_S} \widetilde{\D}_S \Rightarrow \E' \otimes_{\overline{\D}_S} \widetilde{\D}_S$ on $\overline{X} \times S$.
\end{definition}

We then introduce the stack of degenerated $\D$-shtukas as follows.

\begin{definition} \label{def: deg shtuka D}
We define the stack of degenerated $\D$-shtukas $\DegSht_{\D,\underline \lambda}$ (resp. $\DegSht^d_{\D,\underline \lambda}$) which for every scheme $S$, classifies the data
	\[(x_1,\dots,x_n, \E_0,\dots, \E_n, \varphi_1,\dots,\varphi_n, \Lc_1,\dots,\Lc_{r-1},l_1,\dots,l_{r-1},u_1,\dots,u_r) \]
(or $(x,\E,\varphi,\Lc,l,u)$ for short) where

i) $(x,\E,\varphi)$ belongs to $\Hecke_{\D, \underline \lambda}(S)$, with $\deg\E_0=d$ on each geometric fiber in the fixed-degree case,

\smallskip

ii) for all $1 \leq i \leq r-1$, $\Lc_i$ is a line bundle over $S$ equipped with a global section $l_i$,

\smallskip

iii) $u:\E^\sigma_0 \Rightarrow \E_n$ is a pseudo-complete homomorphism over $(\Lc^{\otimes (q-1)}, l^{\otimes (q-1)})$ such that, for every $1 \leq i \leq r$, none of the $u_i$ is nilpotent at any geometric point of $S$.
\end{definition}

Let $\mathfrak r=(r_1,\dots,r_{k-1})$ be a strictly increasing sequence of integers between $0$ and $r$. Let $\kappa$ be an algebraically closed field. Let $(x,\E,\varphi,\Lc,l,u)$ be a $\kappa$-point of $\DegSht_{\D,\underline \lambda}$ of type $\mathfrak r$. We choose a trivialization of line bundles $\Lc_{r_i}$ over $\kappa$. Then by Proposition \ref{modular interpretation} and \cite[Proposition 5.4]{Lau07}, the pseudo-complete homomorphism $u:\E^{\sigma}_0 \Rightarrow \E_n$ over $(\Lc^{\otimes (q-1)},l^{q-1})$ gives rise to the data consisting of

i) $\overline \E_{0,*}$ consists of a strictly decreasing filtration $\overline \E_{0,0}=\E^{\sigma}_0 \supsetneq \overline \E_{0,1} \supsetneq \dots \supsetneq \overline  \E_{0,k-1} \supsetneq \overline \E_{0,k}=0$ by right $\D_\kappa$-modules such that $\overline \E_{0,i-1}/\overline \E_{0,i}$ is a locally projective $\D_\kappa$-module of rank $r(r_i-r_{i-1})$ over $\mathcal{O}_{X \times \kappa}$,

\smallskip

ii) $\E_{n,*}$ consists of a strictly increasing filtration $\E_{n,0} \subsetneq \E_{n,1} \subsetneq \dots \subsetneq \E_{n,k-1} \subsetneq \E_{n,k}=\E_n$ by right $\D_\kappa$-modules such that $\E_{n,i}/\E_{n,i-1}$ is a locally projective $\D_\kappa$-module of rank $r(r_i-r_{i-1})$ over $\mathcal{O}_{X \times \kappa}$,

\smallskip

iii) for every $1 \leq i \leq k$, an isomorphism of right $\D_\kappa$-modules over the generic point
	\[v_i: \overline \E_{0,i-1}/\overline \E_{0,i} \iso \E_{n,i}/\E_{n,i-1}. \]

Since $\E_n$ is obtained from $\E_0$ by a chain of modifications, the strictly increasing filtration $\E_{n,*}$ induces a strictly increasing filtration $\E_{0,*}=(0=\E_{0,0} \subsetneq \E_{0,1} \subsetneq \dots \subsetneq \E_{0,k-1} \subsetneq \E_{0,k}=\E_0)$ by right $\D_\kappa$-modules such that $\E_{0,i}/\E_{0,i-1}$ is a locally projective $\D_\kappa$-module of rank $r(r_i-r_{i-1})$ over $\mathcal{O}_{X \times \kappa}$. Then the non-nilpotence conditions of $u_i$ in Definition \ref{def: deg shtuka D} are equivalent to the fact that for every $i$, we have $\overline \E_{0,i} \cap \E^\sigma_{0,i}=0$ (see also \cite[page 382, lines -6 to -3]{Lau07}).

\subsection{Compactifications}

We will complete the work of Lau by constructing compactifications of $\Sht_{\D,\underline \lambda}$ in $\DegSht_{\D,\underline \lambda}$.

\begin{definition} \label{def: polygon shtuka D}
Let $p$ be a HN polygon. With the above notation, for every sub-$\D_\kappa$-module $\F$ of $\E_0$, we define
	\[p_E(\F):=\sum^k_{i=1} \big(\Delta p(r_{i-1}+1)+\dots+\Delta p(r_{i-1} + \rk(\F^\sigma \cap \overline \E_{0,i-1}/\F^\sigma \cap \overline \E_{0,i})/r)\big). \]
\end{definition}	

\begin{definition} \label{def: truncation GenSht D}
Let $p$ be a HN polygon.

a) We define $\DegSht^{\leq p}_{\D,\underline \lambda,\mathfrak r}$ to be the substack of $\DegSht_{\D,\underline \lambda,\mathfrak r}$ such that a $\kappa$-point $E=(x,\E,\varphi,\Lc,l,u)$ of $\DegSht_{\D,\underline \lambda,\mathfrak r}$ lies in $\DegSht^{\leq p}_{\D,\underline \lambda,\mathfrak r}$ if and only if for every $\D_\kappa$-submodule $\F$ of $\E_0$, we have
\begin{equation} \label{numerical condition D}
\ndeg_{\E_0} \F \leq p_E(\F)
\end{equation}
where we recall that $\ndeg_{\E_0} \F=\deg \F - \frac{\rk \F}{r^2} \deg \E_0$ (see Definition \ref{def: HN truncation}). In this case, we will say that the degenerated $\D$-shtuka $(x,\E,\varphi,\Lc,l,u)$ is bounded by $p$.

\smallskip

b) We denote by $\DegSht^{\leq p}_{\D,\underline \lambda}$ (resp. $\DegSht^{d,\leq p}_{\D,\underline \lambda}$) the substack of $\DegSht_{\D,\underline \lambda}$ (resp. $\DegSht^d_{\D,\underline \lambda}$) whose intersection with each stratum $\DegSht_{\D,\underline \lambda,\mathfrak r}$ is $\DegSht^{\leq p}_{\D,\underline \lambda,\mathfrak r}$ (resp. $\DegSht^{\leq p}_{\D,\underline \lambda,\mathfrak r} \cap \DegSht^d_{\D,\underline \lambda}$).
\end{definition}

We are now ready to state the $\D$-version of Theorem \ref{thm: GLr}.

\begin{theorem} \label{thm: compactification D}
Let $d$ be an integer and $p$ be a $d$-generic, sufficiently convex HN polygon. Then the morphism $\DegSht^{d,\leq p}_{\D,\underline \lambda} \lra (X')^n$ is proper.
\end{theorem}

The proof of the above theorem is an immediate extension of that of Theorem \ref{thm: GLr}. We will outline the proof for the convenience of the reader.

\subsection{Degenerations of $\D$-shtukas}

We will use the valuative criterion for properness to prove Theorem \ref{thm: compactification D}. Let $A$ be a DVR whose quotient field is denoted by $K$ and whose residue field is denoted by $\kappa$. We suppose that $\kappa$ is algebraically closed. Let $\pi$ be a uniformizer and $v$ be the valuation. Denote by $A_X$ the local ring in $X \otimes A$ of the generic point of the special fiber $X \otimes \kappa$. It is a DVR. The quotient field $K_{A_X}$ of $A_X$ is the function field of the generic fiber $X \otimes K$ and the residue field $\kappa_{A_X}$ of $A_X$ is the function field of the special fiber $X \otimes \kappa$. The element $\pi$ is still a uniformizer of $A_X$.

We suppose further that the degenerated $\D$-shtuka $E=(x,\E,\varphi,\Lc,l,u)$ on the generic fiber is a $\D$-shtuka which is bounded by $p$. We want to show that after replacing $K$ by a finite extension, the $\D$-shtuka $E$ extends to a degenerated $\D$-shtuka over $A$ which is still bounded by $p$. Moreover, this extension is unique.

Let $V$ be the generic fiber of $\E_0$. It is a vector space of dimension $r^2$ over the field $K_{A_X}$ equipped with a semilinear map $\varphi:V \lra V$. The pair $(V,\varphi)$ is equipped with an action of $D \otimes_F K_{A_X}$, i.e., a $(D,\varphi)$-space in the sense of \cite[Appendix]{LRS93} (see also \cite[Chapitre III]{Laf97} or \cite[Section 2]{Lau07}).

We extend Definition \ref{def: iterated lattice} to include the action of $D \otimes_F A_X$.

\begin{definition} \label{def: iterated lattice D}
Let $M$ be an $A_X$-lattice in $V$ which is stable by $\varphi$.

a) We say that $M$ is a {\it $D$-lattice} if it is stable by the action of $D \otimes_F A_X$.

\smallskip

b) We say that $M$ is a {\it non-degenerated $D$-lattice} (resp. a {\it degenerated $D$-lattice}) if it is a $D$-lattice and non-degenerated (resp. degenerated) as an $A_X$-lattice in $V$.

\smallskip

c) We say that $M$ is an {\it admissible $D$-lattice} if it is a $D$-lattice and admissible as an $A_X$-lattice in $V$.

\smallskip

d) We say that $M$ is an {\it iterated $D$-lattice} if it is a $D$-lattice and an iterated lattice as an $A_X$-lattice in $V$.
\end{definition}

\begin{proposition} \label{existence lattice D}
a) If there exists a non-degenerated lattice $M$ in $V$, then $M$ is stable by the action of $D \otimes_F A_X$.

\smallskip

b) After some finite extension of $K$, there exists an iterated $D$-lattice $M$ in $V$.

\smallskip

c) There do not exist two iterated $D$-lattices $M$ and $M'$ in $V$ such that $M$ is non-degenerated and $M'$ is degenerated.
\end{proposition}

\begin{proof}
Parts a) and b) follow from Proposition \ref{existence lattice}. By \cite[Section 2, Part a, Lemme 3]{Laf98}, it suffices to show that after some finite extension of $K$, there exists an admissible lattice which is stable by $D \otimes_F A_X$. In fact, among the set of lattices which are stable by $\varphi$, there is a unique maximal one. We observe that this maximal lattice is stable by the action of $D \otimes_F A_X$. Further, if a lattice is non-degenerated, then it is maximal. By \cite{Dri89} (see also \cite[Section 2, Part a]{Laf98}), after some finite extension of $K$, the new maximal lattice is admissible. Thus this lattice is an admissible $D$-lattice. By the same arguments as in \cite[Section 2, Proposition 4]{Laf98}, we deduce that after some finite extension of $K$, there exists an iterated $D$-lattice in $V$.

For Part c), see \cite[Lemma 3.3]{Lau07}.
\end{proof}

There is a bijection between the set of extensions of $E$ on $K$ to a degenerated $\D$-shtuka on $A$ and the set of iterated $D$-lattices of $V$. By this bijection, for an iterated $D$-lattice $M$ of $V$, we denote by $E(M)$ the corresponding $\D$-shtuka on $A$ and by $E^M$ its restriction on the residue field $\kappa$.

By Proposition \ref{existence lattice D}, after replacing $K$ by a finite extension $K'$ of $K$, there exists an iterated $D$-lattice in $V_{K'}$. For every iterated $D$-lattice $M$ in $V_{K'}$, we look at the degenerated $\D$-shtuka $E^M$ over $\kappa$ and define
	\[\deff M:=\max_\F \{ \deff \F \} \]
where $\F$ runs through the set of $\D_\kappa$-submodules $\F$ of $\E^M_0$ and that $\deff \F$ is the $p$-defect of $\F$ (see Definition \ref{def: defect}).

We can assume that $T:=\deff M$ is the minimal possible. Suppose that $T>0$. Then an immediate extension of Proposition \ref{maximal defect} implies that there exists a unique $\D_\kappa$-submodule $\F$ of $\E^M_0$ of maximal $p$-defect. It follows that the modified lattice $M':=\Mod_W(M)$ is an iterated $D$-lattice. Thus the arguments of Section \ref{sec: proof existence} extend immediately to $D$-lattices and imply that $\deff M'=\deff M$. We deduce that the transformations $\Mod_W$ can be repeated indefinitely.

For every integer $n \geq 0$, we define $M^{(n)}=\Mod_W^n(M)$ and denote by $\F^{(n)}$ the unique $\D_\kappa$-submodule of $\E^{M^{(n)}}_0$ of maximal $p$-defect. As in \S \ref{sec: proof existence}, the morphism $\E^{M^{(n)}}_0 \lra \E^{M^{(n-1)}}_0$ induces an isomorphism $\F^{(n)} \iso \F^{(n-1)}$ and $p_{M^{(n)}}(\F^{(n)})=p(r')$ where $r':=\rk \F^{(n)}/r$. By \cite[\S 2, Prop. 14]{Laf98} (see also \cite[Lem. 2]{Lan75}), the lattice $N:=\cap_n M^{(n)}$ gives the generic fiber $N \otimes K_{A_X}$ of a subbundle $\F$ of $\E_0$ over $X \times K$ such that $\rk \F=\rk \F^{(n)}$ and $\deg \F=\deg \F^{(n)}$. Since $M^{(n)}$ is stable by $D \otimes A_X$ for every $n \geq 0$, $N$ is also stable by $D \otimes A_X$. Thus $\F$ is a $\D_K$-submodule of $\E_0$ and $p_E(\F)=p(r')$ where we recall $r'=\rk \F^{(n)}/r$. Hence
	\[\ndeg \F-p_E(\F)=\ndeg \F^{(n)}-p_{M^{(n)}}(\F^{(n)})=T>0, \]
which is a contradiction. We conclude that $\deff M=0$. Thus there exists an extension of $E$ to a degenerated $\D$-shtuka on $A$ which is bounded by $p$.

Next, we suppose that $E$ is a degenerated $\D$-shtuka of type $\mathfrak r$ and bounded by $p$ on the generic fiber. We say that a lattice $M$ of $V$ is an $E$-iterated $D$-lattice if it is an $E$-iterated lattice for the underlying degenerated shtuka of rank $r^2$ and is stable by the action of $D \otimes A_X$. As before, the extensions of $E$ to a degenerated $\D$-shtuka on $A$ correspond to the $E$-iterated $D$-lattices of $V$ and we define $\deff M$ and $T$ as above. The filtrations $V_*, \overline V_*$ and the maps $v_i$ of \S \ref{sec: setup degenerated shtukas} are $D$-linear, and the $\D_\kappa$-submodule of maximal defect is unique. Hence all the constructions in the proof of Thm. \ref{theorem: properness shtukas R}  preserve the stability under $D \otimes A_X$ and that proof applies.

Similarly, the arguments of Section \ref{sec: uniqueness part} extend to $D$-lattices and give the uniqueness of the above extension of $E$.


\end{document}